\documentclass[11pt]{article}
\usepackage[utf8]{inputenc}
\usepackage[T1]{fontenc}
\usepackage{amsmath,amssymb,amsfonts,amsthm}
\usepackage{mathtools,lmodern}
\usepackage{geometry}
\usepackage{microtype}
\allowdisplaybreaks[4]
\usepackage[hidelinks,
pdftitle={Normalized solutions and multiplicity for critically coupled Caffarelli--Kohn--Nirenberg systems in the infinite-mass regime},
pdfauthor={Shengbing Deng and Yifan Zhao},
pdfkeywords={Caffarelli-Kohn-Nirenberg inequality; normalized solutions; critically coupled systems; Pohozaev manifold; infinite-mass extremals}]{hyperref}
\newtheorem{theorem}{Theorem}[section]
\newtheorem{proposition}{Proposition}[section]
\newtheorem{lemma}{Lemma}[section]
\newtheorem{corollary}{Corollary}[section]

\numberwithin{equation}{section}

\title{Normalized solutions and multiplicity for critically coupled Caffarelli--Kohn--Nirenberg systems in the infinite-mass regime}
\author{Shengbing Deng\footnote{Corresponding author. E-mail address:\, {\tt shbdeng@swu.edu.cn}.}\ \ and Yifan Zhao\footnote{E-mail address:\, {\tt yfzhaomath@163.com}.}\\
School of Mathematics and Statistics, Southwest University\\
Chongqing, 400715, P.R. China}
\date{}

\begin{document}
	
	\maketitle
	\begin{abstract}
		We study positive radial solutions with independently prescribed weighted masses for
		\[
		\left\{
		\begin{aligned}
			-\operatorname{div}(|x|^{-2a}\nabla u)
			&=\lambda_1|x|^{-2a}u+\mu_1|x|^{-bq}|u|^{q-2}u
			+\frac{\alpha\nu}{p}|x|^{-bp}|u|^{\alpha-2}u|v|^\gamma,\\
			-\operatorname{div}(|x|^{-2a}\nabla v)
			&=\lambda_2|x|^{-2a}v+\mu_2|x|^{-bq}|v|^{q-2}v
			+\frac{\gamma\nu}{p}|x|^{-bp}|u|^\alpha|v|^{\gamma-2}v,\\
			\int_{\mathbb R^N}|x|^{-2a}u^2\,dx&=\rho_1^2,\qquad
			\int_{\mathbb R^N}|x|^{-2a}v^2\,dx=\rho_2^2.
		\end{aligned}
		\right.
		\]
		Here $N\geq3$, $\max\{0,(N-4)/2\}\leq a<(N-2)/2$,
		$a<b<a+1$, $2<q<p=2N/[N-2(1+a-b)]$, $\alpha,\gamma>1$,
		$\alpha+\gamma=p$, and $\mu_i,\rho_i,\nu>0$.
		The critical Caffarelli--Kohn--Nirenberg extremals have infinite weighted mass.
		We use constrained minimax methods, truncated extremals, and separate mass
		normalizations. In the mass-subcritical case, small positive coupling gives a
		negative-energy radial ground state and a positive-energy radial mountain pass solution.
		In the mass-critical case, we obtain a positive-energy radial ground state for every
		$\nu>0$ under explicit weight and mass conditions. In the mass-supercritical case,
		the conclusion holds under an exponent condition and a mass--coupling comparison.
		Both Lagrange multipliers are negative.
		
		\noindent\textbf{Keywords.} Caffarelli--Kohn--Nirenberg inequality; normalized solutions;
		critical coupling; Pohozaev manifold; infinite-mass extremals.
		
		\medskip
		\noindent\textbf{2020 Mathematics Subject Classification.} 35J20; 35J47; 35B33; 35B38; 49J35.
		
	\end{abstract}
	
\section{Introduction}\label{sec:framework}
	
	We study the system
	\begin{equation}\label{eq:main}
		\left\{
		\begin{aligned}
			-\operatorname{div}(|x|^{-2a}\nabla u)
			&=\lambda_1|x|^{-2a}u+\mu_1|x|^{-bq}|u|^{q-2}u
			+\frac{\alpha\nu}{p}|x|^{-bp}|u|^{\alpha-2}u|v|^\gamma,
			&&\text{in }\mathbb R^N,\\
			-\operatorname{div}(|x|^{-2a}\nabla v)
			&=\lambda_2|x|^{-2a}v+\mu_2|x|^{-bq}|v|^{q-2}v
			+\frac{\gamma\nu}{p}|x|^{-bp}|u|^\alpha|v|^{\gamma-2}v,
			&&\text{in }\mathbb R^N,\\
			\int_{\mathbb R^N}|x|^{-2a}u^2\,dx&=\rho_1^2,\qquad
			\int_{\mathbb R^N}|x|^{-2a}v^2\,dx=\rho_2^2.
		\end{aligned}
		\right.
	\end{equation}
	Throughout the paper, we assume
	\begin{equation}\label{eq:assumptions}
		\begin{gathered}
			N\geq3,\qquad \max\left\{0,\frac{N-4}{2}\right\}\leq a<\frac{N-2}{2},
			\qquad a<b<a+1,\qquad \mu_1,\mu_2,\nu,\rho_1,\rho_2>0,\\
			d=1+a-b\in(0,1),\qquad p=\frac{2N}{N-2d},\qquad
			\alpha,\gamma>1,\qquad \alpha+\gamma=p,\qquad 2<q<p.
		\end{gathered}
	\end{equation}
	The two masses are prescribed independently. The real numbers $\lambda_1$ and
	$\lambda_2$ are unknown Lagrange multipliers. The self-interactions are subcritical
	for the Caffarelli--Kohn--Nirenberg (CKN) embedding, whereas the mixed interaction
	has critical growth.
	
	Schr\"odinger equations with spatially varying coefficients occur in nonlinear
	optics and Bose--Einstein condensates
	\cite{BelmonteBeitiaPerezGarciaTorres2009,CarreteroGonzalez2008,PerezGarciaPardo2009}.
	Prescribed masses lead to constrained critical points of the energy.
	Cazenave and Lions \cite{CazenaveLions1982} used constrained minimization
	for mass-subcritical equations. When the energy is unbounded below, the scaling
	method of Jeanjean \cite{Jeanjean1997} yields constrained mountain pass sequences.
	For combined nonlinearities with critical growth, the energy of a concentrating
	Sobolev extremal determines the compactness threshold
	\cite{JeanjeanLe2022,Soave2020JFA,WeiWu2022}.
	
	For systems, one must recover each prescribed mass. The sum of the two Euler
	identities does not determine the signs of the two multipliers separately.
	Constrained variational methods for normalized systems were developed in
	\cite{BartschJeanjean2018,BartschJeanjeanSoave2016,BartschSoave2017,GouJeanjean2018,
		Ikoma2014,JeanjeanZhangZhong2024,Schino2022}.
	Mederski and Schino \cite{MederskiSchino2022} used individual mass upper bounds
	and studied conditions under which both bounds are attained.
	Critical growth creates an additional difficulty: when it occurs in the
	self-interactions, a semitrivial limit can retain critical energy
	\cite{BartschLiZou2023,LiZou2021,ZhangZhongZhou2025}.
	
	For a critical mixed interaction, the coupling term vanishes whenever either component is zero. Li, Liu and Zou \cite{LiLiuZou2024} studied the corresponding unweighted system in the three mass regimes, using comparisons with scalar energy levels under suitable parameter conditions. In dimensions three and four, Meng, He and Winkert \cite{MengHeWinkert2025} obtained positive normalized ground states in all three regimes. In a related setting with two possibly different self-interaction exponents, Guo, He, Shuai and Zhong \cite{GuoHeShuaiZhong2026} established the existence of two positive solutions for small coupling and mass-subcritical self-interactions in every dimension $N\geq3$. Their construction uses separately normalized critical bubbles to obtain a mountain pass level below the local minimum plus the critical concentration energy.
	
	For weighted diffusion, the CKN inequalities \cite{CKN1984} provide the energy
	estimates. The sharp constants and extremals
	\cite{CatrinaWang2001,ChouChu1993,FelliSchneider2003,Horiuchi1997}
	determine the concentration levels in singular critical equations
	\cite{AbdellaouiFelliPeral2005,CatrinaWang2001BoundStates,FelliSchneider2005,Xuan2005}.
	Although the weights remove translation invariance, critical dilations still
	allow concentration \cite{Lions1985}.
	For the normalized scalar equation with a lower-order focusing term
	and CKN-critical growth, Rai and Goel \cite{GoelRai2026} obtained two positive radial
	solutions when the coefficient of the lower-order term is small and positive
	in the mass-subcritical regime. In the mass-critical and mass-supercritical regimes, they identified the parameter conditions under which a strictly positive threshold for the lower-order coefficient arises. Their parameter multiplies the lower-order scalar term, whereas our parameter $\nu$ multiplies the critical mixed interaction.
	
	Rai and Goel \cite{RaiGoel2026System} also studied systems with CKN-critical
	self-interactions and a subcritical mixed term, prescribing each mass independently.
	They obtained radial normalized ground states and studied coupling
	thresholds and limiting profiles. For \eqref{eq:main}, concentration involves the
	vector CKN constant, whereas a semitrivial limit solves a subcritical scalar
	equation. The energy comparisons therefore involve both the vector
	concentration level and the scalar energy levels.
	
	In \cite{DengZhaoSynchronized}, we studied critical self-interactions and critical
	coupling in the finite-mass range $N\geq5$, $0\leq a<(N-4)/2$.
	Algebraic compatibility between the masses and coefficients reduces that system
	to one scalar equation through $u=\rho_1w$, $v=\rho_2w$.
	That paper also compares the synchronized and full vector Pohozaev levels
	for symmetric mass-critical data. In the range \eqref{eq:assumptions}, the critical
	extremals have infinite weighted mass. We prescribe the two masses independently,
	without algebraic compatibility conditions, and seek solutions on the product
	of the two mass spheres.
	
	All functions are real-valued. We write
	\[
	\|w\|_{s,b}=\left(\int_{\mathbb R^N}|x|^{-bs}|w|^s\,dx\right)^{1/s},
	\qquad
	\|w\|_{2,a}=\left(\int_{\mathbb R^N}|x|^{-2a}w^2\,dx\right)^{1/2}.
	\]
	Let $D_a^{1,2}(\mathbb R^N)$ be the completion of $C_c^\infty(\mathbb R^N)$ with respect to the norm $\left\|\nabla w\right\|_{2,a}$, and define
	\[
	X_a=D_a^{1,2}(\mathbb R^N)\cap L^2(\mathbb R^N;|x|^{-2a}),\qquad
	X_{a,r}=\{w\in X_a:w\text{ is radial}\},
	\]
	where $\|w\|_{X_a}^2=\left\|\nabla w\right\|_{2,a}^2+\left\|w\right\|_{2,a}^2$.
	
	The interpolation exponent and the mass-critical exponent are
	\[
	\delta_q=b-a+\frac{N(q-2)}{2q},\qquad
	q_c=\frac{2N+4}{N-2a+2b}.
	\]
	Thus $0<\delta_q<1$, and $q\delta_q$ is less than, equal to, or greater than $2$
	according as $q<q_c$, $q=q_c$, or $q>q_c$.
	Let $C_{a,b,q}$ denote the optimal constant in
	\begin{equation}\label{eq:GN}
		\|w\|_{q,b}^q\leq C_{a,b,q}\|\nabla w\|_{2,a}^{q\delta_q}
		\|w\|_{2,a}^{q(1-\delta_q)},\qquad w\in X_a.
	\end{equation}
	This is the CKN interpolation inequality \cite{CKN1984}.
	The critical constant is
	\[
	S(a,b)=\inf_{w\in D_a^{1,2}(\mathbb R^N)\setminus\{0\}}
	\frac{\|\nabla w\|_{2,a}^2}{\|w\|_{p,b}^2},
	\]
	so that
	\begin{equation}\label{eq:CKN-sharp}
		S(a,b)\|w\|_{p,b}^2\leq\|\nabla w\|_{2,a}^2.
	\end{equation}
	For the mixed term, set
	\begin{equation}\label{eq:bestC}
		S_{a,b}^{\alpha,\gamma}=
		\inf_{\substack{u,v\in D_a^{1,2}(\mathbb R^N)\\
				\int_{\mathbb R^N}|x|^{-bp}|u|^\alpha|v|^\gamma\,dx>0}}
		\frac{\|\nabla u\|_{2,a}^2+\|\nabla v\|_{2,a}^2}
		{\left(\int_{\mathbb R^N}|x|^{-bp}|u|^\alpha|v|^\gamma\,dx\right)^{2/p}}.
	\end{equation}
	The scalar and vector constants satisfy
	\begin{equation}\label{eq:Ssystem}
		S_{a,b}^{\alpha,\gamma}
		=\left[\left(\frac{\alpha}{\gamma}\right)^{\gamma/p}
		+\left(\frac{\gamma}{\alpha}\right)^{\alpha/p}\right]S(a,b).
	\end{equation}
	
	For $\rho>0$, define
	\[
	S_a(\rho)=\{w\in X_{a,r}:\|w\|_{2,a}=\rho\},
	\qquad
	\mathcal T_r(\rho_1,\rho_2)=S_a(\rho_1)\times S_a(\rho_2).
	\]
	The energy is
	\[
	I_\nu(u,v)=\frac12\bigl(\|\nabla u\|_{2,a}^2+\|\nabla v\|_{2,a}^2\bigr)
	-\frac1q\bigl(\mu_1\|u\|_{q,b}^q+\mu_2\|v\|_{q,b}^q\bigr)
	-\frac\nu p\int_{\mathbb R^N}|x|^{-bp}|u|^\alpha|v|^\gamma\,dx.
	\]
	By \eqref{eq:GN}, \eqref{eq:CKN-sharp}, and $\alpha,\gamma>1$,
	$I_\nu\in C^1(X_a\times X_a,\mathbb R)$.
	A constrained critical point on $\mathcal T_r(\rho_1,\rho_2)$ is a weak solution
	of \eqref{eq:main} in the full space. Indeed, rotation averaging preserves the mass
	tangent spaces and leaves the differential of the energy unchanged; equivalently,
	one may apply Palais' principle of symmetric criticality \cite{Palais1979}.
	A positive solution has both components strictly positive on
	$\mathbb R^N\setminus\{0\}$. A radial normalized ground state minimizes the energy
	among all radial normalized solutions with the same masses.
	
	For $t\in\mathbb R$, put
	\[
	(t\star w)(x)=e^{(N-2a)t/2}w(e^t x),\qquad
	t\star(u,v)=(t\star u,t\star v).
	\]
	A change of variables gives
	\begin{equation}\label{eq:scaling-norms}
		\begin{gathered}
			\|t\star w\|_{2,a}^2=\|w\|_{2,a}^2,\qquad
			\|\nabla(t\star w)\|_{2,a}^2=e^{2t}\|\nabla w\|_{2,a}^2,\qquad
			\|t\star w\|_{q,b}^q=e^{q\delta_qt}\|w\|_{q,b}^q,\\
			\int_{\mathbb R^N}|x|^{-bp}|t\star u|^\alpha|t\star v|^\gamma\,dx
			=e^{pt}\int_{\mathbb R^N}|x|^{-bp}|u|^\alpha|v|^\gamma\,dx.
		\end{gathered}
	\end{equation}
	The fiber map and its derivative at zero are
	\begin{equation}\label{eq:fiber}
		\begin{aligned}
			\Phi_{(u,v)}(t)=I_\nu(t\star(u,v))
			={}&\frac{e^{2t}}2\bigl(\|\nabla u\|_{2,a}^2+\|\nabla v\|_{2,a}^2\bigr)
			-\frac{e^{q\delta_qt}}q\bigl(\mu_1\|u\|_{q,b}^q+\mu_2\|v\|_{q,b}^q\bigr)\\
			&-\frac{\nu e^{pt}}p\int_{\mathbb R^N}|x|^{-bp}|u|^\alpha|v|^\gamma\,dx,
		\end{aligned}
	\end{equation}
	\[
	P_\nu(u,v)=\Phi_{(u,v)}'(0)
	=\|\nabla u\|_{2,a}^2+\|\nabla v\|_{2,a}^2
	-\delta_q\bigl(\mu_1\|u\|_{q,b}^q+\mu_2\|v\|_{q,b}^q\bigr)
	-\nu\int_{\mathbb R^N}|x|^{-bp}|u|^\alpha|v|^\gamma\,dx.
	\]
	Define
	\[
	\mathcal P(\rho_1,\rho_2)=
	\{(u,v)\in\mathcal T_r(\rho_1,\rho_2):P_\nu(u,v)=0\}.
	\]
	Its subsets $\mathcal P^+$, $\mathcal P^0$, and $\mathcal P^-$ are determined by
	$\Phi_{(u,v)}''(0)>0$, $=0$, and $<0$, respectively. On $\mathcal P$,
	\[
	\Phi_{(u,v)}''(0)
	=(2-q\delta_q)\bigl(\|\nabla u\|_{2,a}^2+\|\nabla v\|_{2,a}^2\bigr)
	-(p-q\delta_q)\nu\int_{\mathbb R^N}|x|^{-bp}|u|^\alpha|v|^\gamma\,dx.
	\]
	For $0<\sigma_i\leq\rho_i$, the relevant levels are
	\[
	\begin{aligned}
		m_\nu(\sigma_1,\sigma_2)&=\inf_{\mathcal P^+(\sigma_1,\sigma_2)}I_\nu,
		\quad l_\nu(\rho_1,\rho_2)=\inf_{\mathcal P^-(\rho_1,\rho_2)}I_\nu
		\quad (q<q_c),\\
		M_\nu(\sigma_1,\sigma_2)&=\inf_{\mathcal P(\sigma_1,\sigma_2)}I_\nu
		\quad (q\geq q_c).
	\end{aligned}
	\]
	For the semitrivial comparisons, let
	\[
	E_i(w)=\frac12\|\nabla w\|_{2,a}^2-\frac{\mu_i}{q}\|w\|_{q,b}^q,
	\qquad i=1,2,
	\]
	and set
	\[
	e_i(\rho)=\inf_{w\in S_a(\rho)}E_i(w)
	\quad(q<q_c),\qquad
	\mathfrak e_i(\rho)=\inf_{w\in S_a(\rho)}\max_{t\in\mathbb R}E_i(t\star w)
	\quad(q>q_c).
	\]
	Set
	\[
	K=\frac dN\bigl(S_{a,b}^{\alpha,\gamma}\bigr)^{N/(2d)}.
	\]
	The critical concentration threshold is
	\[
	\Lambda_\nu=K\nu^{-2/(p-2)}.
	\]
	For $q>q_c$, define
	\begin{equation*}
		L_i(\rho)=\frac{q\delta_q-2}{2q\delta_q}
		(\mu_i\delta_q C_{a,b,q})^{-2/(q\delta_q-2)}
		\rho^{-2q(1-\delta_q)/(q\delta_q-2)},\qquad i=1,2.
	\end{equation*}
	The scalar levels are attained and satisfy $\mathfrak e_i(\rho)=L_i(\rho)$.
	For $2<q<q_c$, define
	\[
	\nu_*=
	\frac{p(2-q\delta_q)\bigl(S_{a,b}^{\alpha,\gamma}\bigr)^{p/2}}
	{2(p-q\delta_q)}
	\left[
	\frac{q(p-2)}{2C_{a,b,q}(p-q\delta_q)
		(\mu_1\rho_1^{q(1-\delta_q)}+\mu_2\rho_2^{q(1-\delta_q)})}
	\right]^{(p-2)/(2-q\delta_q)}.
	\]
	For $q=q_c$, the mass condition is
	\begin{equation}\label{eq:critical-mass}
		\max_{i=1,2}\left\{\frac{2\mu_i}{q}C_{a,b,q}\rho_i^{q-2}\right\}<1.
	\end{equation}
	
	Our main results are the following.
	
	\begin{theorem}\label{thm:subcritical}
		Assume that $2<q<q_c$ and $0<\nu<\nu_*$. Then system \eqref{eq:main} admits two positive radial normalized solutions
		$(u_+,v_+,\lambda_{1,+},\lambda_{2,+})$ and
		$(u_-,v_-,\lambda_{1,-},\lambda_{2,-})$. Their multipliers satisfy
		\[
		\lambda_{1,+},\lambda_{2,+},\lambda_{1,-},\lambda_{2,-}<0,
		\]
		and
		\[
		I_\nu(u_+,v_+)=m_\nu(\rho_1,\rho_2)
		<\min\{e_1(\rho_1),e_2(\rho_2)\}<0,
		\]
		\[
		0<I_\nu(u_-,v_-)=l_\nu(\rho_1,\rho_2)
		<m_\nu(\rho_1,\rho_2)+\Lambda_\nu.
		\]
		Moreover, $(u_+,v_+)$ is a local minimizer under the radial mass constraints and a radial normalized ground state,
		whereas $(u_-,v_-)$ is a radial mountain pass critical point.
	\end{theorem}
	
	\begin{theorem}\label{thm:critical}
		Assume that $q=q_c$, that \eqref{eq:critical-mass} holds, and that
		\begin{equation}\label{eq:bubble-critical-condition}
			2(N+4)a\leq N^2-8+4b.
		\end{equation}
		Then \eqref{eq:main} admits a positive radial normalized ground state $(u,v,\lambda_1,\lambda_2)$ satisfying
		\[
		\lambda_1,\lambda_2<0,\qquad 0<I_\nu(u,v)=M_\nu(\rho_1,\rho_2)<\Lambda_\nu.
		\]
		This solution is a mountain pass critical point under the radial mass constraints.
	\end{theorem}
	
	\begin{theorem}\label{thm:supercritical}
		Assume that $q_c<q<p$ and
		\begin{equation}\label{eq:bubble-super-condition}
			q(1-\delta_q)(4+2a-N)<2(N-2-2a).
		\end{equation}
		If the masses and the coupling parameter satisfy
		\begin{equation}\label{eq:scalar-comparison-condition}
			\Lambda_\nu\leq\min_{i=1,2}L_i(\rho_i),
			\qquad\text{equivalently}\qquad
			\nu\geq\max_{i=1,2}
			\left(\frac{K}{L_i(\rho_i)}\right)^{(p-2)/2},
		\end{equation}
		then \eqref{eq:main} admits a positive radial normalized ground state $(u,v,\lambda_1,\lambda_2)$ satisfying
		\[
		\lambda_1,\lambda_2<0,\qquad
		0<I_\nu(u,v)=M_\nu(\rho_1,\rho_2)
		<\min\{\Lambda_\nu,\mathfrak e_1(\rho_1),\mathfrak e_2(\rho_2)\}.
		\]
		This solution also lies at the radial mountain pass level.
	\end{theorem}

	The exponent restrictions can be written in a simpler form. Set
	\[
	k=N-2-2a\in(0,2],\qquad
	\eta=q(1-\delta_q)=N-\frac{N-2d}{2}q>0.
	\]
	Then \eqref{eq:bubble-critical-condition} is equivalent to
	\[
	k\geq\frac{4d}{N+2},
	\qquad\text{or equivalently}\qquad q_c\geq\frac{N}{b+k},
	\]
	and \eqref{eq:bubble-super-condition} is equivalent to
	\[
	\eta(2-k)<2k,\qquad\text{or equivalently}\qquad
	k>\frac{2\eta}{2+\eta}.
	\]
	At $q=q_c$, put $\eta_c=q_c-2$. Then
	\[
	\frac{2\eta_c}{2+\eta_c}=\frac{4d}{N+2}.
	\]
	Since $\eta$ decreases strictly with $q$, the critical restriction implies
	the supercritical restriction for every $q_c<q<p$.
	For $k<2$, we also have
	\[
	\eta(2-k)<2k
	\quad\text{if and only if}\quad
	q>p-\frac{4k}{(N-2d)(2-k)}.
	\]
	These exponent balances occur in the scalar weighted problem
	\cite[Theorem~2.4 and Lemma~5.2]{GoelRai2026}.
	Here they give sufficient conditions for the system with critical mixed growth.
	They hold automatically when $k=2$.
	For every fixed admissible pair $(a,b)$, the supercritical condition holds for
	$q<p$ sufficiently close to $p$, since $\eta\to0$ as $q\to p$.
	Condition \eqref{eq:scalar-comparison-condition} holds for sufficiently small masses
	at fixed $\nu$, or for sufficiently large $\nu$ at fixed masses.
	
	The critical equality case is included. For example,
	\[
	N=3,\qquad a=\frac3{10},\qquad b=\frac45
	\]
	give $d=1/2$, $k=2/5$, $p=3$, and
	$q_c=5/2=N/(b+k)$. Thus equality holds in
	\eqref{eq:bubble-critical-condition}. With the same weights, $q=11/4$ gives
	$\eta=1/4$ and $\eta(2-k)=2/5<4/5=2k$.
	
	The infinite-mass obstruction is already present for unweighted Sobolev-critical bubbles in dimensions three and four. Under \eqref{eq:assumptions}, it persists in every
	dimension, and the decay exponent $k$ varies throughout $(0,2]$.
	The weighted radial Liouville property gives $\lambda_1<0$ and $\lambda_2<0$
	separately. These signs are needed to recover both prescribed masses.
	In the compactness argument, the scalar energy comparisons exclude semitrivial
	limits. The vector CKN inequality gives the lower bound $\Lambda_\nu$ for a
	nonzero concentration remainder.
	
	To obtain the second solution, we adapt the separately normalized bubble path
	of \cite{GuoHeShuaiZhong2026}. With concentration parameter $\varepsilon$,
	the mixed interaction lowers the energy by order $\varepsilon^{k/2}$.
	The gradient truncation error is $O(\varepsilon^k)$.
	The Euler identities cancel the first-order terms from the two mass
	normalizations, leaving an $o(\varepsilon^{k/2})$ remainder at the path maximum.
	For $k=2$, a radial integral estimate removes the logarithmic factor that a
	direct mass estimate would produce. This gives
	$l_\nu<m_\nu+\Lambda_\nu$ for the whole range $0<k\leq2$.

	\section{Preliminaries}\label{sec:preliminaries}
	
	\begin{proposition}\label{prop:embedding}
		For every $2<s<p$, the embedding
		$X_a\hookrightarrow L^s(\mathbb R^N;|x|^{-bs})$ is compact.
		In particular, the same holds for $X_{a,r}$.
	\end{proposition}
	
	\begin{proof}
		Let $w_n\rightharpoonup w$ in $X_a$ and put $z_n=w_n-w$.
		The sequence is bounded in $X_a$ and, by \eqref{eq:CKN-sharp}, in
		$L^p(\mathbb R^N;|x|^{-bp})$.
		Fix $0<r<R$. On the annulus $\{r<|x|<R\}$, the weights are bounded above and below
		by positive constants. Thus $z_n\rightharpoonup0$ in $H^1$ on that annulus.
		Since $s<p<2N/(N-2)$, the Rellich theorem gives
		\[
		\int_{r<|x|<R}|x|^{-bs}|z_n|^s\,dx\longrightarrow0.
		\]
		At the origin, the H\"older inequality gives
		\[
		\int_{|x|<r}|x|^{-bs}|z_n|^s\,dx
		\leq |B_r|^{1-s/p}\|z_n\|_{p,b}^s
		\leq C r^{N(1-s/p)}.
		\]
		Choose $\vartheta\in(0,1)$ such that
		$1/s=\vartheta/2+(1-\vartheta)/p$. For $R>1$,
		\[
		\begin{aligned}
			\int_{|x|>R}|x|^{-bs}|z_n|^s\,dx
			&=\int_{|x|>R}|x|^{-\vartheta s(b-a)}
			\bigl(|x|^{-2a}|z_n|^2\bigr)^{\vartheta s/2}
			\bigl(|x|^{-bp}|z_n|^p\bigr)^{(1-\vartheta)s/p}\,dx\\
			&\leq R^{-\vartheta s(b-a)}
			\|z_n\|_{2,a}^{\vartheta s}\|z_n\|_{p,b}^{(1-\vartheta)s}
			\leq C R^{-\vartheta s(b-a)}.
		\end{aligned}
		\]
		The last two bounds are uniform in $n$. Hence
		\[
		\limsup_{n\to\infty}\|z_n\|_{s,b}^s
		\leq C r^{N(1-s/p)}+C R^{-\vartheta s(b-a)}.
		\]
		We let $r\to 0^+$ and $R\to +\infty$ and obtain strong convergence.
	\end{proof}
	
	\begin{lemma}\label{lem:GN-attainment}
		The optimal constant $C_{a,b,q}$ in \eqref{eq:GN} is attained by a
		nonnegative radial function $W\in X_{a,r}$ satisfying
		\begin{equation}\label{eq:GN-normalized-optimizer}
			\|\nabla W\|_{2,a}^2=\|W\|_{2,a}^2=1,
			\qquad \|W\|_{q,b}^q=C_{a,b,q}.
		\end{equation}
	\end{lemma}
	\begin{proof}
		We put $k=N-2-2a>0$ and $h=a(N-2-a)\geq0$.
		For smooth compactly supported real $w$, integration by parts gives
		\[
		0\leq\int_{\mathbb R^N}|x|^{-2a}
		\left|\nabla w+\frac{kx}{2|x|^2}w\right|^2dx
		=\|\nabla w\|_{2,a}^2
		-\frac{k^2}{4}\int_{\mathbb R^N}|x|^{-2a-2}w^2\,dx.
		\]
		The boundary term at radius $\varepsilon$ tends to zero because $k>0$.
		By completion, this weighted Hardy inequality holds in $D_a^{1,2}$.
		An inner cutoff has gradient error bounded by
		\[
		C\int_{\varepsilon<|x|<2\varepsilon}|x|^{-2a-2}w^2\,dx
		\longrightarrow0.
		\]
		An outer cutoff has gradient error bounded by
		$CR^{-2}\|w\|_{2,a}^2\to0$. The remaining gradient and mass errors
		are tails of integrable functions. Mollification on fixed annuli
		therefore proves that $C_c^\infty(\mathbb R^N\setminus\{0\})$
		is dense in $X_a$.
		
		For $w$ in this dense class, we set $f=|x|^{-a}w$.
		Integration by parts gives
		\begin{equation}\label{eq:GN-ground-transform}
			\begin{aligned}
				\|w\|_{2,a}^2&=\|f\|_2^2,\\
				\|\nabla w\|_{2,a}^2
				&=\|\nabla f\|_2^2-h\int_{\mathbb R^N}|x|^{-2}f^2\,dx,\\
				\|w\|_{q,b}^q&=\int_{\mathbb R^N}|x|^{-q(b-a)}|f|^q\,dx.
			\end{aligned}
		\end{equation}
		The ordinary Hardy inequality and
		$1-4h/(N-2)^2=k^2/(N-2)^2$ give
		\[
		\frac{k^2}{(N-2)^2}\|\nabla f\|_2^2
		\leq\|\nabla w\|_{2,a}^2\leq\|\nabla f\|_2^2.
		\]
		We extend the transform by density. The preceding bounds give an isomorphism
		from $X_a$ onto $H^1(\mathbb R^N)$, with inverse $w=|x|^af$.
		For the inverse, we approximate $f$ in $H^1$ by functions supported
		away from zero and use the same bounds. Thus
		\eqref{eq:GN-ground-transform} holds on the full spaces.
		
		We replace $w$ by $|w|$. Let $f^*$ be the Schwarz
		rearrangement of $f=|x|^{-a}|w|$, and put $w^*=|x|^af^*$.
		The P\'olya--Szeg\H{o} and Hardy--Littlewood inequalities give
		\[
		\begin{gathered}
			\|f^*\|_2=\|f\|_2,\qquad
			\|\nabla f^*\|_2\leq\|\nabla f\|_2,\qquad
			\int |x|^{-2}(f^*)^2\,dx\geq\int |x|^{-2}f^2\,dx,\\
			\int |x|^{-q(b-a)}(f^*)^q\,dx
			\geq\int |x|^{-q(b-a)}f^q\,dx.
		\end{gathered}
		\]
		Since $h\geq0$, it follows that
		\[
		\|w^*\|_{2,a}=\|w\|_{2,a},\qquad
		\|\nabla w^*\|_{2,a}\leq\|\nabla w\|_{2,a},\qquad
		\|w^*\|_{q,b}\geq\|w\|_{q,b}.
		\]
		Hence the optimal GN constant is unchanged when we restrict to
		nonnegative radial functions.
		
		We write $Q=q\delta_q\in(0,q)$ and choose a nonnegative radial
		maximizing sequence. For any nonzero member $w$, put
		\[
		A=\|\nabla w\|_{2,a}^2,
		\qquad M=\|w\|_{2,a}^2,
		\qquad t=\frac12\log\frac{M}{A}.
		\]
		The function $t\star(M^{-1/2}w)$ has both squared norms equal to one.
		Its $q$-power integral is
		$\|w\|_{q,b}^q/(A^{Q/2}M^{(q-Q)/2})$.
		Thus we may normalize the sequence so that
		\[
		\|\nabla W_n\|_{2,a}^2=\|W_n\|_{2,a}^2=1,
		\qquad \|W_n\|_{q,b}^q\longrightarrow C_{a,b,q}.
		\]
		After a subsequence, $W_n\rightharpoonup W$ in $X_{a,r}$ and
		$W_n\to W$ in the weighted $L^q$ space by
		Proposition~\ref{prop:embedding}. In particular, $W\geq0$ and
		$\|W\|_{q,b}^q=C_{a,b,q}>0$.
		Weak lower semicontinuity and \eqref{eq:GN} give
		\[
		1\leq
		\bigl(\|\nabla W\|_{2,a}^2\bigr)^{Q/2}
		\bigl(\|W\|_{2,a}^2\bigr)^{(q-Q)/2}
		\leq1.
		\]
		Both exponents are positive, so both squared norms equal one.
		Thus \eqref{eq:GN-normalized-optimizer} holds and $W_n\to W$ in $X_a$.
	\end{proof}
	
	For $a\geq0$ and $a<b<a+1$, the sharp constant $S(a,b)$ is attained by positive
	radial functions \cite{ChouChu1993,CatrinaWang2001}.
	With $k=N-2-2a$, choose
	\begin{equation}\label{eq:extremal-family}
		\begin{gathered}
			U_\varepsilon(x)=\varepsilon^{-k/2}U(x/\varepsilon),\qquad \varepsilon>0,\\
			U(x)=\left(\frac{pk^2}{2}\right)^{1/(p-2)}
			\left(1+|x|^{k(p-2)/2}\right)^{-2/(p-2)}.
		\end{gathered}
	\end{equation}
	We put
	\[
	s=\frac{k(p-2)}2=2+2a-bp,\qquad m=\frac2{p-2},\qquad
	C=\left(\frac{pk^2}{2}\right)^{1/(p-2)}.
	\]
	Then $ms=k$ and
	\[
	\begin{aligned}
		U'(r)&=-Ckr^{s-1}(1+r^s)^{-m-1},\\
		-\bigl(r^{k+1}U'(r)\bigr)'
		&=Ck(k+s)r^{k+s-1}(1+r^s)^{-m-2}.
	\end{aligned}
	\]
	Since
	\[
	k+s=N-bp,\qquad C^{p-2}=k(k+s),\qquad m(p-1)=m+2,
	\]
	we obtain $-\operatorname{div}(|x|^{-2a}\nabla U)=|x|^{-bp}U^{p-1}$.
	Moreover,
	\[
	\lim_{r\to0^+}r^{k+1}U(r)U'(r)
	=\lim_{r\to +\infty}r^{k+1}U(r)U'(r)=0.
	\]
	We multiply the radial equation by $U$ and integrate on $(\varepsilon,R)$.
	Letting $\varepsilon\to 0^+$ and $R\to +\infty$, we obtain
	$\|\nabla U\|_{2,a}^2=\|U\|_{p,b}^p$.
	Since $U$ is an extremal,
	\[
	\|\nabla U\|_{2,a}^2=S(a,b)\|U\|_{p,b}^2
	=\|U\|_{p,b}^p,
	\qquad
	\|\nabla U\|_{2,a}^2=\|U\|_{p,b}^p=S(a,b)^{N/(2d)}.
	\]
	A change of variables in \eqref{eq:extremal-family} gives
	\[
	-\operatorname{div}(|x|^{-2a}\nabla U_\varepsilon)
	=|x|^{-bp}U_\varepsilon^{p-1},\qquad
	\|\nabla U_\varepsilon\|_{2,a}^2
	=\|U_\varepsilon\|_{p,b}^p=S(a,b)^{N/(2d)}.
	\]
	The profile is bounded at zero and satisfies $U_\varepsilon(r)\asymp r^{-k}$ at
	infinity. Since $N-1-2a=k+1$, its mass density satisfies
	\[
	r^{N-1-2a}U_\varepsilon(r)^2\asymp r^{1-k}\qquad(r\to\infty).
	\]
	For $0<k<2$, the mass integral diverges as a power. For $k=2$, it diverges
	logarithmically. Thus $U_\varepsilon\in D_a^{1,2}(\mathbb R^N)\setminus X_a$
	throughout \eqref{eq:assumptions}.
	
	\begin{lemma}\label{lem:mixed-sharp}
		The constant defined in \eqref{eq:bestC} satisfies \eqref{eq:Ssystem}.
	\end{lemma}
	
	\begin{proof}
		Let $u,v\in D_a^{1,2}(\mathbb R^N)$ have positive mixed integral.
		Put $s=\|u\|_{p,b}>0$ and $t=\|v\|_{p,b}>0$.
		By the H\"older inequality and \eqref{eq:CKN-sharp},
		\[
		\frac{\|\nabla u\|_{2,a}^2+\|\nabla v\|_{2,a}^2}
		{\left(\int_{\mathbb R^N}|x|^{-bp}|u|^\alpha|v|^\gamma\,dx\right)^{2/p}}
		\geq S(a,b)\frac{s^2+t^2}{(s^\alpha t^\gamma)^{2/p}}
		=S(a,b)\left[\left(\frac{s}{t}\right)^{2\gamma/p}
		+\left(\frac{s}{t}\right)^{-2\alpha/p}\right].
		\]
		For $r>0$, set $f(r)=r^{2\gamma/p}+r^{-2\alpha/p}$. Then
		\[
		f'(r)=\frac2p r^{-2\alpha/p-1}(\gamma r^2-\alpha).
		\]
		Thus $f$ decreases on $(0,\sqrt{\alpha/\gamma})$ and increases on
		$(\sqrt{\alpha/\gamma},\infty)$. Its minimum is
		\[
		f\left(\sqrt{\frac\alpha\gamma}\right)
		=\left(\frac\alpha\gamma\right)^{\gamma/p}
		+\left(\frac\gamma\alpha\right)^{\alpha/p}.
		\]
		This gives the lower bound in \eqref{eq:Ssystem}.
		For the reverse bound, we take $(u,v)=(\sqrt\alpha U,\sqrt\gamma U)$, with $U$ from
		\eqref{eq:extremal-family}. Equality holds in the H\"older inequality and in both
		scalar CKN inequalities, and $\|u\|_{p,b}/\|v\|_{p,b}=\sqrt{\alpha/\gamma}$.
		The quotient in \eqref{eq:bestC} therefore equals the right-hand side of
		\eqref{eq:Ssystem}.
	\end{proof}

	\section{Compactness analysis}\label{sec:compactness}
	\begin{lemma}\label{lem:liouville}
		Assume that the conditions in \eqref{eq:assumptions} hold. Let $w\in X_{a,r}$ be
		nonnegative and satisfy
		\[
		-\operatorname{div}(|x|^{-2a}\nabla w)\geq0
		\quad\hbox{in the sense of distributions.}
		\]
		Then $w=0$.
	\end{lemma}
	
	\begin{proof}
		We put $k=N-2-2a\in(0,2]$.
		On each compact interval in $(0,\infty)$, the radial profile
		of $w$ belongs to $H^1$ and has an absolutely continuous
		representative. We test with nonnegative radial functions and obtain
		\[
		\int_0^\infty r^{k+1}w'(r)\varphi'(r)\,dr\geq0
		\qquad
		(0\leq\varphi\in C_c^\infty(0,\infty)).
		\]
		Thus $F(r)=r^{k+1}w'(r)$ has a nonincreasing representative.
		If $F(r_0)>0$ at a Lebesgue point $r_0$, then
		$F(r)\geq F(r_0)$ for almost every $0<r<r_0$. Hence
		\[
		\int_0^{r_0}r^{k+1}|w'(r)|^2\,dr
		=\int_0^{r_0}r^{-k-1}|F(r)|^2\,dr
		\geq F(r_0)^2\int_0^{r_0}r^{-k-1}\,dr=+\infty,
		\]
		contrary to $w\in D_a^{1,2}$. Therefore $F\leq0$.
		If $F\not\equiv0$, we choose a Lebesgue point $r_0$ with
		$F(r_0)=-c<0$. For $R>r\geq r_0$, monotonicity and
		$w(R)\geq0$ imply
		\[
		w(r)=w(R)-\int_r^R s^{-k-1}F(s)\,ds
		\geq\frac{c}{k}(r^{-k}-R^{-k}).
		\]
		Letting $R\to\infty$, we obtain $w(r)\geq(c/k)r^{-k}$.
		Since $k\leq2$, this gives
		\[
		\int_{r_0}^\infty r^{N-1-2a}w(r)^2\,dr
		\geq\frac{c^2}{k^2}\int_{r_0}^\infty r^{1-k}\,dr
		=+\infty.
		\]
		This contradicts $w\in L^2(\mathbb R^N;|x|^{-2a}dx)$.
		Thus $F=0$ and $w$ is constant. Since $w$ has finite weighted
		mass, we obtain $w=0$.
	\end{proof}
	
	\begin{lemma}\label{lem:vector-BL}
		Let $d\mu=|x|^{-bp}\,dx$, let $\alpha,\gamma>1$ with
		$\alpha+\gamma=p$, and suppose that $(u_n,v_n)$ is bounded
		in $L^p(d\mu)\times L^p(d\mu)$ and converges almost everywhere
		to $(u,v)$. Set $\bar u_n=u_n-u$ and $\bar v_n=v_n-v$.
		Then
		\begin{equation*}
			\int_{\mathbb R^N}|u_n|^\alpha|v_n|^\gamma\,d\mu
			=\int_{\mathbb R^N}|u|^\alpha|v|^\gamma\,d\mu
			+\int_{\mathbb R^N}|\bar u_n|^\alpha|\bar v_n|^\gamma\,d\mu+o(1).
		\end{equation*}
		Moreover, as $n\to\infty$,
		\[
		\begin{aligned}
			|u_n|^{\alpha-2}u_n|v_n|^\gamma
			&\rightharpoonup |u|^{\alpha-2}u|v|^\gamma,\quad\text{in }L^{\frac{p}{p-1}}(d\mu),\\
			|u_n|^\alpha|v_n|^{\gamma-2}v_n
			&\rightharpoonup |u|^\alpha|v|^{\gamma-2}v,\quad\text{in }L^{\frac{p}{p-1}}(d\mu).
		\end{aligned}
		\]
	\end{lemma}
	
	\begin{proof}
		By Fatou's lemma, $u,v\in L^p(d\mu)$, and hence
		$(\bar u_n,\bar v_n)$ is bounded in
		$L^p(d\mu)\times L^p(d\mu)$.
		
		We set $z_n=(u_n,v_n)$, $z=(u,v)$, $w_n=z_n-z$, and
		$F(s,t)=|s|^\alpha|t|^\gamma$. Since $F\in C^1(\mathbb R^2)$
		is homogeneous of degree $p$, we have
		$
		|F(\xi)|\leq C|\xi|^p,
		|\nabla F(\xi)|\leq C|\xi|^{p-1}.
		$
		By the mean value theorem and the Young inequality, for every
		$\varepsilon>0$ we can choose $C_\varepsilon>0$ such that
		\[
		|F(\xi+\eta)-F(\xi)-F(\eta)|
		\leq \varepsilon|\xi|^p+C_\varepsilon|\eta|^p.
		\]
		We apply this estimate with $\xi=w_n$, $\eta=z$ and write
		$R_n=F(z_n)-F(w_n)-F(z)$. Then
		\[
		\bigl(|R_n|-\varepsilon|w_n|^p\bigr)^+
		\leq C_\varepsilon|z|^p.
		\]
		Since $w_n\to0$ almost everywhere and $F$ is continuous,
		we have $R_n\to0$ almost everywhere. By the dominated
		convergence theorem,
		\[
		\int_{\mathbb R^N}
		\bigl(|R_n|-\varepsilon|w_n|^p\bigr)^+\,d\mu
		\longrightarrow0.
		\]
		Consequently,
		\[
		\limsup_{n\to\infty}\int_{\mathbb R^N}|R_n|\,d\mu
		\leq\varepsilon\sup_n
		\int_{\mathbb R^N}|w_n|^p\,d\mu.
		\]
		We let $\varepsilon\to0^+$ and obtain the splitting formula.
		
		For the first derivative term, the H\"older inequality gives
		\[
		\bigl\||u_n|^{\alpha-2}u_n|v_n|^\gamma\bigr\|_{L^{p/(p-1)}(d\mu)}
		\leq\|u_n\|_{L^p(d\mu)}^{\alpha-1}
		\|v_n\|_{L^p(d\mu)}^\gamma.
		\]
		We obtain the same bound for the second term, with exponents
		$\alpha$ and $\gamma-1$. Both sequences converge almost everywhere.
		Since $p/(p-1)>1$, their boundedness gives the asserted weak convergence.
	\end{proof}
	
	\begin{lemma}\label{lem:regularity-pohozaev}
		Let $(u,v)\in X_{a,r}\times X_{a,r}$ be a real-valued weak
		solution of the differential equations in \eqref{eq:main},
		satisfying $\|u\|_{2,a}\leq\rho_1$ and
		$\|v\|_{2,a}\leq\rho_2$.
		Then $u,v\in C^1_{\rm loc}(\mathbb R^N\setminus\{0\})$,
		and the following Pohozaev identity holds:
		\begin{equation}\label{eq:pohozaev-rhs}
			\begin{aligned}
				\frac{N-2-2a}{2}
				\bigl(\|\nabla u\|_{2,a}^2+\|\nabla v\|_{2,a}^2\bigr)
				={}&\frac{N-2a}{2}\lambda_1\|u\|_{2,a}^2
				+\frac{N-2a}{2}\lambda_2\|v\|_{2,a}^2\\
				&+\frac{N-bq}{q}
				\bigl(\mu_1\|u\|_{q,b}^q+\mu_2\|v\|_{q,b}^q\bigr)\\
				&+\frac{\nu(N-bp)}{p}
				\int_{\mathbb R^N}|x|^{-bp}|u|^\alpha|v|^\gamma\,dx.
			\end{aligned}
		\end{equation}
		In particular, $P_\nu(u,v)=0$.
		If $u,v\geq0$, each nontrivial component is strictly positive
		in $\mathbb R^N\setminus\{0\}$.
	\end{lemma}
	
	\begin{proof}
		We set $\Omega=\mathbb R^N\setminus\{0\}$ and write
		$w_1=u$, $w_2=v$. Since $u,v\in X_{a,r}$ and the weight
		$s^{N-1-2a}$ is bounded above and below by positive constants
		on every interval $(r,R)$ with $0<r<R<\infty$, their radial
		profiles belong to $H^1((r,R))$. The one-dimensional Sobolev
		embedding yields $u,v\in L^\infty_{\mathrm{loc}}(\Omega)$.
		Hence the right-hand sides of \eqref{eq:main} are locally
		bounded. Since $|x|^{-2a}$ is smooth and uniformly positive
		on each annulus, interior elliptic regularity gives
		$u,v\in W^{2,s}_{\mathrm{loc}}(\Omega)$ for every
		$1<s<\infty$. Taking $s>N$ and applying the
		Sobolev--Morrey embedding, we obtain
		$u,v\in C^1_{\mathrm{loc}}(\Omega)$.
		
		If $u,v\geq0$, the positivity of $\mu_1,\mu_2,\nu$ implies
		\[
		-\operatorname{div}(|x|^{-2a}\nabla w_i)
		+\max\{-\lambda_i,0\}|x|^{-2a}w_i\geq0
		\qquad\text{in }\Omega,\quad i=1,2.
		\]
		The strong maximum principle on annuli and the
		connectedness of $\Omega$ therefore imply that every
		nontrivial component is strictly positive in $\Omega$.
		
		We fix $0<2\varepsilon<R$
		and choose a radial cutoff
		$\chi=\chi_{\varepsilon,R}\in C_c^\infty(\Omega)$ such that
		$0\leq\chi\leq1$ and
		\begin{equation*}
			\chi=
			\begin{cases}
				1, & \text{if } 2\varepsilon\leq |x|\leq R,\\
				0, & \text{if } |x|\leq\varepsilon
				\text{ or } |x|\geq2R,
			\end{cases}
			\qquad
			|x|\,|\nabla\chi|\leq C,
		\end{equation*}
		where $C$ is independent of $\varepsilon$ and $R$.
		Since $u,v\in W^{2,2}_{\rm loc}(\Omega)$ and
		$\chi\in C_c^\infty(\Omega)$, the functions
		$\chi(x\cdot\nabla u)$ and $\chi(x\cdot\nabla v)$
		are admissible test functions in the first and second
		differential equations of \eqref{eq:main}, respectively.
		We sum the two identities and integrate by parts. Using
		$\operatorname{div}(|x|^{-\sigma}x)
		=(N-\sigma)|x|^{-\sigma}$ and the chain rule for
		$|u|^\alpha|v|^\gamma$, we obtain
		\[
		\begin{aligned}
			\frac{N-2-2a}{2}\sum_{i=1}^2
			\int_{\mathbb R^N}\chi|x|^{-2a}|\nabla w_i|^2\,dx
			={}&
			\frac{N-2a}{2}\sum_{i=1}^2\lambda_i
			\int_{\mathbb R^N}\chi|x|^{-2a}w_i^2\,dx\\
			&+\frac{N-bq}{q}\sum_{i=1}^2\mu_i
			\int_{\mathbb R^N}\chi|x|^{-bq}|w_i|^q\,dx\\
			&+\frac{\nu(N-bp)}{p}
			\int_{\mathbb R^N}\chi|x|^{-bp}
			|u|^\alpha|v|^\gamma\,dx
			+\mathcal R_{\varepsilon,R},
		\end{aligned}
		\]
		where
		\[
		\begin{aligned}
			\mathcal R_{\varepsilon,R}
			={}&\sum_{i=1}^2\int_{\mathbb R^N}|x|^{-2a}
			\left[(x\cdot\nabla w_i)(\nabla\chi\cdot\nabla w_i)
			-\frac{x\cdot\nabla\chi}{2}|\nabla w_i|^2\right]dx\\
			&+\sum_{i=1}^2\int_{\mathbb R^N}(x\cdot\nabla\chi)
			\left[\frac{\lambda_i}{2}|x|^{-2a}w_i^2
			+\frac{\mu_i}{q}|x|^{-bq}|w_i|^q\right]dx\\
			&+\frac{\nu}{p}\int_{\mathbb R^N}
			(x\cdot\nabla\chi)|x|^{-bp}|u|^\alpha|v|^\gamma\,dx.
		\end{aligned}
		\]
		These integrals are supported in
		\[
		\mathcal A_{\varepsilon,R}
		=\{\varepsilon<|x|<2\varepsilon\}
		\cup\{R<|x|<2R\}.
		\]
		The bound $|x||\nabla\chi|\leq C$ and the
		Cauchy--Schwarz inequality give
		\[
		\begin{aligned}
			|\mathcal R_{\varepsilon,R}|
			\leq C\int_{\mathcal A_{\varepsilon,R}}
			\biggl[&
			|x|^{-2a}\sum_{i=1}^2
			\bigl(|\nabla w_i|^2+w_i^2\bigr)\\
			&+|x|^{-bq}\sum_{i=1}^2|w_i|^q
			+|x|^{-bp}|u|^\alpha|v|^\gamma
			\biggr]\,dx.
		\end{aligned}
		\]
		The integrand belongs to $L^1(\mathbb R^N)$ by
		$u,v\in X_a$, \eqref{eq:GN}, \eqref{eq:CKN-sharp},
		and the H\"older inequality.
		Hence $\mathcal R_{\varepsilon,R}\to0$ as
		$\varepsilon\to 0^+$ and $R\to +\infty$.
		We pass to the limit in the remaining terms by dominated
		convergence and obtain \eqref{eq:pohozaev-rhs}.
		
		We test the first and second differential equations
		in \eqref{eq:main} with $u$ and $v$, respectively.
		Summing the resulting identities and using $\alpha+\gamma=p$,
		we obtain
		\begin{equation*}
			\sum_{i=1}^2\|\nabla w_i\|_{2,a}^2
			={}
			\sum_{i=1}^2\lambda_i\|w_i\|_{2,a}^2
			+\sum_{i=1}^2\mu_i\|w_i\|_{q,b}^q
			+\nu\int_{\mathbb R^N}|x|^{-bp}
			|u|^\alpha|v|^\gamma\,dx.
		\end{equation*}
		Since
		\[
		\frac{N-2a}{2}-\frac{N-bq}{q}=\delta_q,
		\qquad
		\frac{N-2a}{2}-\frac{N-bp}{p}=1,
		\]
		subtracting \eqref{eq:pohozaev-rhs} from
		$(N-2a)/2$ times this identity yields $P_\nu(u,v)=0$.
	\end{proof}

	\begin{proposition}\label{prop:compactness}
		Let $\{(u_n,v_n)\}\subset\mathcal T_r(\rho_1,\rho_2)$,
		and suppose that there exist real sequences
		$\{\lambda_{1,n}\}$ and $\{\lambda_{2,n}\}$ such that,
		for some $c\in\mathbb R$,
		\begin{equation}\label{eq:PS}
			\begin{gathered}
				I_\nu'(u_n,v_n)
				-\lambda_{1,n}(|x|^{-2a}u_n,0)
				-\lambda_{2,n}(0,|x|^{-2a}v_n)\to0
				\quad\text{in }(X_{a,r}\times X_{a,r})^*,\\
				I_\nu(u_n,v_n)\to c,
				\qquad P_\nu(u_n,v_n)\to0,\\
				u_n^-,v_n^-\to0
				\quad\text{a.e. in }\mathbb R^N.
			\end{gathered}
		\end{equation}
		Assume further that one of the following alternatives holds.
		\begin{enumerate}
			\item[(i)]
			$2<q<q_c$ and $0<\nu<\nu_*$.
			For every
			$(\sigma_1,\sigma_2)\in(0,\rho_1]\times(0,\rho_2]$,
			\[
			m_\nu(\sigma_1,\sigma_2)
			\geq m_\nu(\rho_1,\rho_2),
			\qquad
			e_i(\sigma_i)\geq e_i(\rho_i),
			\quad i=1,2.
			\]
			Moreover,
			\[
			m_\nu(\rho_1,\rho_2)
			<\min\{e_1(\rho_1),e_2(\rho_2)\}<0.
			\]
			The energy level satisfies
			\[
			c<m_\nu(\rho_1,\rho_2)+\Lambda_\nu,
			\]
			together with either $c>0$ or
			$c<\min\{e_1(\rho_1),e_2(\rho_2)\}$.
			
			\item[(ii)]
			$q=q_c$, condition \eqref{eq:critical-mass} holds,
			and $0<c<\Lambda_\nu$.
			
			\item[(iii)]
			$q_c<q<p$, and
			$
			0<c<
			\min\{\Lambda_\nu,\mathfrak e_1(\rho_1),
			\mathfrak e_2(\rho_2)\}.
			$
		\end{enumerate}
		Then, after passing to a subsequence,
		\[
		\begin{gathered}
			(u_n,v_n)\to(u,v)
			\quad\text{strongly in }X_{a,r}\times X_{a,r},\\
			(\lambda_{1,n},\lambda_{2,n})
			\to(\lambda_1,\lambda_2)
			\quad\text{in }\mathbb R^2,
		\end{gathered}
		\]
		where $(u,v,\lambda_1,\lambda_2)$ is a positive radial
		normalized solution of \eqref{eq:main} satisfying
		\[
		\lambda_1,\lambda_2<0,
		\qquad I_\nu(u,v)=c.
		\]
	\end{proposition}
	
	\begin{proof}
		If $2<q<q_c$, then $q\delta_q<2$ and
		\begin{equation}\label{eq:bounded-sub}
			\begin{aligned}
				I_\nu(u_n,v_n)-\frac1{p}P_\nu(u_n,v_n)
				={}\frac dN\bigl(\left\|\nabla u_n\right\|_{2,a}^2+\left\|\nabla v_n\right\|_{2,a}^2\bigr)-\frac{p-q\delta_q}{pq}
				\bigl(\mu_1\left\|u_n\right\|_{q,b}^q+\mu_2\left\|v_n\right\|_{q,b}^q\bigr).
			\end{aligned}
		\end{equation}
		By \eqref{eq:GN}, for all sufficiently large $n$,
		\begin{align*}
			c+1\geq{}& \frac dN(\left\|\nabla u_n\right\|_{2,a}^2+\left\|\nabla v_n\right\|_{2,a}^2)\\
			&- \frac{(p-q\delta_q)C_{a,b,q}}{pq}
			\bigl(\mu_1\rho_1^{q(1-\delta_q)}+\mu_2\rho_2^{q(1-\delta_q)}\bigr)
			(\left\|\nabla u_n\right\|_{2,a}^2+\left\|\nabla v_n\right\|_{2,a}^2)^{q\delta_q/2}.
		\end{align*}
		Since $q\delta_q/2<1$, the sequence $\{(u_n,v_n)\}$ is bounded.
		If $q\delta_q=2$, condition \eqref{eq:critical-mass} gives
		\[
		\delta_q(\mu_1\left\|u_n\right\|_{q,b}^q+\mu_2\left\|v_n\right\|_{q,b}^q)
		\leq\max_i\left\{\frac{2\mu_i}{q}C_{a,b,q}\rho_i^{q-2}\right\}
		(\left\|\nabla u_n\right\|_{2,a}^2+\left\|\nabla v_n\right\|_{2,a}^2).
		\]
		We substitute this bound into \eqref{eq:bounded-sub} and obtain boundedness.
		If $q\delta_q>2$, we use
		\begin{align*}
			I_\nu(u_n,v_n)-\frac1{q\delta_q}P_\nu(u_n,v_n)
			={}&\frac{q\delta_q-2}{2q\delta_q}
			(\left\|\nabla u_n\right\|_{2,a}^2+\left\|\nabla v_n\right\|_{2,a}^2)\\
			&+\nu\left(\frac1{q\delta_q}-\frac1{p}\right)
			\int_{\mathbb R^N}|x|^{-bp}|u_n|^\alpha|v_n|^\gamma\,dx.
		\end{align*}
		The right-hand side bounds a positive multiple of the sum of the squared gradient norms.
		Since $I_\nu(u_n,v_n)\to c$ and $P_\nu(u_n,v_n)\to0$, we again obtain boundedness.
		We test \eqref{eq:PS} with $(u_n,0)$ and $(0,v_n)$ and obtain
		\begin{align*}
			\lambda_{1,n}\rho_1^2
			&=\left\|\nabla u_n\right\|_{2,a}^2-\mu_1\left\|u_n\right\|_{q,b}^q-\frac{\alpha\nu}{p}
			\int_{\mathbb R^N}|x|^{-bp}|u_n|^\alpha|v_n|^\gamma\,dx+o(1),\\
			\lambda_{2,n}\rho_2^2
			&=\left\|\nabla v_n\right\|_{2,a}^2-\mu_2\left\|v_n\right\|_{q,b}^q-\frac{\gamma\nu}{p}
			\int_{\mathbb R^N}|x|^{-bp}|u_n|^\alpha|v_n|^\gamma\,dx+o(1).
		\end{align*}
		Since $\rho_1,\rho_2>0$ are fixed, both sequences of multipliers are bounded.
		By weak compactness and Proposition~\ref{prop:embedding}, after passing to a subsequence,
		there exist $(u,v)\in X_{a,r}\times X_{a,r}$ and $\lambda_1,\lambda_2\in\mathbb R$ such that
		\begin{gather*}
			(u_n, v_n) \rightharpoonup (u, v) \quad \text{in } X_{a,r}\times X_{a,r}, \\
			(u_n, v_n) \rightarrow (u, v) \quad \text{in } L^s(\mathbb R^N;|x|^{-bs}) \times L^s(\mathbb R^N;|x|^{-bs})
			\quad\text{for every }2<s<p, \\
			(u_n, v_n) \rightarrow (u, v) \quad \text{a.e. in } \mathbb R^N, \\
			(\lambda_{1,n}, \lambda_{2,n}) \rightarrow (\lambda_1, \lambda_2) \quad \text{in } \mathbb R^2.
		\end{gather*}
		By Lemma~\ref{lem:vector-BL}, the first condition in
		\eqref{eq:PS}, and the preceding convergences, we may pass
		to the limit against radial test functions. Since the
		functional
		\[
		I_\nu-\frac{\lambda_1}{2}\|u\|_{2,a}^2
		-\frac{\lambda_2}{2}\|v\|_{2,a}^2
		\]
		is invariant under the orthogonal group, Palais' principle
		of symmetric criticality \cite{Palais1979} yields
		\[
		I_\nu'(u,v)-\lambda_1(|x|^{-2a}u,0)
		-\lambda_2(0,|x|^{-2a}v)=0
		\quad\text{in }(X_a\times X_a)^*.
		\]
		The last condition in \eqref{eq:PS}, together with the
		almost-everywhere convergence of $(u_n,v_n)$ to $(u,v)$,
		implies $u,v\geq0$. Moreover, weak lower semicontinuity gives
		$\|u\|_{2,a}\leq\rho_1$ and $\|v\|_{2,a}\leq\rho_2$.
		Hence Lemma~\ref{lem:regularity-pohozaev} yields
		\begin{equation}\label{eq:limit-P}
			P_\nu(u,v)=0.
		\end{equation}
		
		Thus $(u,v)$ satisfies
		\begin{equation}\label{eq:compact-limit-system}
			\left\{
			\begin{aligned}
				-\operatorname{div}(|x|^{-2a}\nabla u)
				&=\lambda_1|x|^{-2a}u+\mu_1|x|^{-bq}u^{q-1}
				+\frac{\alpha\nu}{p}|x|^{-bp}u^{\alpha-1}v^\gamma,\\
				-\operatorname{div}(|x|^{-2a}\nabla v)
				&=\lambda_2|x|^{-2a}v+\mu_2|x|^{-bq}v^{q-1}
				+\frac{\gamma\nu}{p}|x|^{-bp}u^\alpha v^{\gamma-1}.
			\end{aligned}\right.
		\end{equation}
		Each of \textnormal{(i)}--\textnormal{(iii)} implies
		$c\ne0$ and $c<\Lambda_\nu$; in case \textnormal{(i)},
		we use $m_\nu(\rho_1,\rho_2)<0$.
		Suppose that one component vanishes. By interchanging the
		components, we may assume $u=0$.
		
		If $v=0$, the lower-order terms converge strongly to zero.
		From $P_\nu(u_n,v_n)=o(1)$ and \eqref{eq:bestC}, we obtain
		\begin{align*}
			\left\|\nabla u_n\right\|_{2,a}^2+\left\|\nabla v_n\right\|_{2,a}^2
			&=\nu\int_{\mathbb R^N}|x|^{-bp}|u_n|^\alpha|v_n|^\gamma\,dx+o(1)\\
			&\leq\nu(S_{a,b}^{\alpha,\gamma})^{-p/2}
			\bigl(\left\|\nabla u_n\right\|_{2,a}^2+\left\|\nabla v_n\right\|_{2,a}^2\bigr)^{p/2}+o(1).
		\end{align*}
		After a further subsequence, the sum of the squared gradient norms converges to some $\ell\geq0$. Then
		\[
		\ell\leq\nu(S_{a,b}^{\alpha,\gamma})^{-p/2}\ell^{p/2}.
		\]
		Thus either $\ell=0$ or $\ell\geq\nu^{-(N-2d)/(2d)}(S_{a,b}^{\alpha,\gamma})^{N/(2d)}$.
		Since the lower-order terms tend to zero, we have
		\[
		c=\lim_{n\to\infty}\left[I_\nu(u_n,v_n)-\frac1{p}P_\nu(u_n,v_n)\right]
		=\frac dN\ell.
		\]
		Hence $c=0$ or $c\geq\Lambda_\nu$, contrary to the assumptions.
		
		If $v\ne0$, then \eqref{eq:compact-limit-system} gives
		\[
		-\operatorname{div}(|x|^{-2a}\nabla v)
		=\lambda_2|x|^{-2a}v+\mu_2|x|^{-bq}v^{q-1},\qquad v\geq0.
		\]
		The strong maximum principle implies that $v>0$.
		If $\lambda_2\geq0$, then $-\operatorname{div}(|x|^{-2a}\nabla v)\geq0$,
		and Lemma \ref{lem:liouville} would imply $v=0$, a contradiction. Hence $\lambda_2<0$.
		Equation \eqref{eq:limit-P} also gives the scalar identity
		\begin{equation}\label{eq:compact-scalar-P}
			\left\|\nabla v\right\|_{2,a}^2=\mu_2\delta_q\left\|v\right\|_{q,b}^q,
			\qquad E_2(v)=\left(\frac12-\frac1{q\delta_q}\right)\left\|\nabla v\right\|_{2,a}^2.
		\end{equation}
		
		We set $\bar v_n=v_n-v$. By weak convergence in $X_a$ and strong convergence in weighted $L^q$,
		\[
		\left\|\nabla v_n\right\|_{2,a}^2=\left\|\nabla v\right\|_{2,a}^2+\left\|\nabla \bar v_n\right\|_{2,a}^2+o(1),
		\qquad \left\|u_n\right\|_{q,b}^q=o(1),\quad\left\|v_n\right\|_{q,b}^q=\left\|v\right\|_{q,b}^q+o(1).
		\]
		We apply Lemma~\ref{lem:vector-BL} to $(u_n,v_n)$ and its limit $(0,v)$:
		\[
		\int_{\mathbb R^N}|x|^{-bp}|u_n|^\alpha|v_n|^\gamma\,dx
		=\int_{\mathbb R^N}|x|^{-bp}|u_n|^\alpha|\bar v_n|^\gamma\,dx+o(1).
		\]
		We substitute these identities into $P_\nu(u_n,v_n)=o(1)$ and use \eqref{eq:compact-scalar-P}. This gives
		\[
		\left\|\nabla u_n\right\|_{2,a}^2+\left\|\nabla \bar v_n\right\|_{2,a}^2
		-\nu\int_{\mathbb R^N}|x|^{-bp}|u_n|^\alpha|\bar v_n|^\gamma\,dx=o(1).
		\]
		Using the preceding splittings, \eqref{eq:bestC}, and $I_\nu(u_n,v_n)\to c$,
		we obtain, after passing to a subsequence,
		\begin{equation}\label{eq:compact-semitrivial-split}
			\left\|\nabla u_n\right\|_{2,a}^2+\left\|\nabla \bar v_n\right\|_{2,a}^2\to\ell,\qquad
			c=E_2(v)+\frac dN\ell,
		\end{equation}
		where $\ell=0$ or $\ell\geq\nu^{-\frac{N-2d}{2d}}(S_{a,b}^{\alpha,\gamma})^{\frac{N}{2d}}$.
		
		If $\ell=0$, then $
		\left\|\nabla u_n\right\|_{2,a}+\left\|\nabla \bar v_n\right\|_{2,a}\to0$.
		We test the difference between \eqref{eq:PS} and \eqref{eq:compact-limit-system} with $(0,\bar v_n)$:
		\begin{equation}\label{eq:mass-recovery-test}
			\begin{aligned}
				\left\|\nabla \bar v_n\right\|_{2,a}^2-\lambda_2\left\|\bar v_n\right\|_{2,a}^2
				&=\mu_2\int_{\mathbb R^N}|x|^{-bq}
				(|v_n|^{q-2}v_n-v^{q-1})\bar v_n\,dx\\
				&\qquad+\frac{\gamma\nu}{p}\int_{\mathbb R^N}|x|^{-bp}
				|u_n|^\alpha|v_n|^{\gamma-2}v_n\bar v_n\,dx\\
				&\qquad+(\lambda_{2,n}-\lambda_2)
				\int_{\mathbb R^N}|x|^{-2a}v_n\bar v_n\,dx+o(1)=o(1).
			\end{aligned}
		\end{equation}
		The lower-order term tends to zero by strong convergence in weighted $L^q$.
		For the critical term, \eqref{eq:CKN-sharp} and the H\"older inequality give
		\[
		\begin{aligned}
			\left|\int_{\mathbb R^N}|x|^{-bp}|u_n|^\alpha
			|v_n|^{\gamma-2}v_n\bar v_n\,dx\right|
			&\leq\|u_n\|_{p,b}^\alpha\|v_n\|_{p,b}^{\gamma-1}
			\|\bar v_n\|_{p,b}=o(1).
		\end{aligned}
		\]
		The multiplier term is bounded by
		$2\rho_2^2|\lambda_{2,n}-\lambda_2|=o(1)$.
		Since $\lambda_2<0$, \eqref{eq:mass-recovery-test} gives $v_n\to v$ in $X_{a,r}$.
		Hence $\left\|v\right\|_{2,a}=\rho_2$, and \eqref{eq:compact-semitrivial-split} gives $c=E_2(v)$.
		In case \textnormal{(i)}, \eqref{eq:compact-scalar-P} yields
		\[
		c=E_2(v)<0,\qquad c=E_2(v)\geq e_2(\rho_2).
		\]
		The first inequality excludes $c>0$, while the second excludes $c<\min\{e_1(\rho_1),e_2(\rho_2)\}$.
		In case \textnormal{(ii)}, \eqref{eq:compact-scalar-P}, \eqref{eq:GN}, and \eqref{eq:critical-mass} give
		\[
		0<\left\|\nabla v\right\|_{2,a}^2
		=\mu_2\delta_q\left\|v\right\|_{q,b}^q
		\leq\frac{2\mu_2}{q}C_{a,b,q}\rho_2^{q-2}\left\|\nabla v\right\|_{2,a}^2
		<\left\|\nabla v\right\|_{2,a}^2,
		\]
		a contradiction. In case \textnormal{(iii)}, $q\delta_q>2$ and
		\[
		\frac{d}{dt}E_2(t\star v)
		=e^{2t}\left\|\nabla v\right\|_{2,a}^2-\mu_2\delta_q e^{q\delta_q t}\left\|v\right\|_{q,b}^q
		=\left\|\nabla v\right\|_{2,a}^2\bigl(e^{2t}-e^{q\delta_q t}\bigr).
		\]
		This derivative is positive for $t<0$ and negative for $t>0$. Hence
		\[
		c=E_2(v)=\max_{t\in\mathbb R}E_2(t\star v)
		\geq\mathfrak e_2(\rho_2)>c,
		\]
		again a contradiction.
		
		If $\ell>0$, then in case \textnormal{(i)}, the definition and mass monotonicity of $e_2$ give
		\[
		E_2(v)\geq e_2(\left\|v\right\|_{2,a})\geq e_2(\rho_2)>m_\nu(\rho_1,\rho_2).
		\]
		Therefore \eqref{eq:compact-semitrivial-split} yields
		$c>m_\nu(\rho_1,\rho_2)+\Lambda_\nu$, a contradiction.
		In cases \textnormal{(ii)} and \textnormal{(iii)}, we have $q\delta_q\geq2$.
		Equation \eqref{eq:compact-scalar-P} gives $E_2(v)\geq0$, so $c\geq\Lambda_\nu$, again a contradiction.
		
		We exclude the case $v=0$ by interchanging the components. Thus $u\ne0$ and $v\ne0$.
		
		We set $\bar u_n=u_n-u$ and $\bar v_n=v_n-v$. Weak convergence gives
		\[
		\begin{aligned}
			\left\|\nabla u_n\right\|_{2,a}^2&=\left\|\nabla u\right\|_{2,a}^2+\left\|\nabla \bar u_n\right\|_{2,a}^2+o(1),\\
			\left\|\nabla v_n\right\|_{2,a}^2&=\left\|\nabla v\right\|_{2,a}^2+\left\|\nabla \bar v_n\right\|_{2,a}^2+o(1).
		\end{aligned}
		\]
		By Lemma~\ref{lem:vector-BL},
		\[
		\begin{aligned}
			\int_{\mathbb R^N}|x|^{-bp}|u_n|^\alpha|v_n|^\gamma\,dx
			={}\int_{\mathbb R^N}|x|^{-bp}|u|^\alpha|v|^\gamma\,dx+\int_{\mathbb R^N}|x|^{-bp}|\bar u_n|^\alpha|\bar v_n|^\gamma\,dx+o(1).
		\end{aligned}
		\]
		Strong convergence of the lower-order terms and \eqref{eq:limit-P} yield
		\begin{equation}\label{eq:remainder}
			\left\|\nabla \bar u_n\right\|_{2,a}^2+\left\|\nabla \bar v_n\right\|_{2,a}^2
			-\nu\int_{\mathbb R^N}|x|^{-bp}|\bar u_n|^\alpha|\bar v_n|^\gamma\,dx=o(1).
		\end{equation}
		By \eqref{eq:bestC}, equation \eqref{eq:remainder} gives
		\[
		\left\|\nabla \bar u_n\right\|_{2,a}^2+\left\|\nabla \bar v_n\right\|_{2,a}^2
		\leq\nu(S_{a,b}^{\alpha,\gamma})^{-p/2}
		\bigl(\left\|\nabla \bar u_n\right\|_{2,a}^2+\left\|\nabla \bar v_n\right\|_{2,a}^2\bigr)^{p/2}+o(1).
		\]
		After a subsequence, the left-hand side converges to some $\ell\geq0$.
		We also split the energy and obtain
		\begin{equation}\label{eq:dichotomy}
			\begin{gathered}
				\ell=0\quad\text{or}\quad
				\ell\geq\nu^{-(N-2d)/(2d)}(S_{a,b}^{\alpha,\gamma})^{N/(2d)},\quad c=I_\nu(u,v)+\frac dN\ell.
			\end{gathered}
		\end{equation}
		Suppose $\ell>0$. In case \textnormal{(i)}, since $u,v\ne0$ and \eqref{eq:limit-P} holds,
		$(u,v)\in\mathcal P(\sigma_1,\sigma_2)$, where
		$\sigma_1=\left\|u\right\|_{2,a}>0$ and $\sigma_2=\left\|v\right\|_{2,a}>0$.
		Denote by $\nu_*(\sigma_1,\sigma_2)$ the number in the definition of $\nu_*$ with $\rho_i$ replaced
		by $\sigma_i$.  Since $\sigma_i\leq\rho_i$, we have
		\[
		\nu<\nu_*(\rho_1,\rho_2)\leq\nu_*(\sigma_1,\sigma_2).
		\]
		We put $Q=q\delta_q$, write
		$T=C_{a,b,q}(\mu_1\sigma_1^{q-Q}+\mu_2\sigma_2^{q-Q})$, and set
		\begin{equation*}
			A=\left\|\nabla u\right\|_{2,a}^2+\left\|\nabla v\right\|_{2,a}^2,\quad
			B=\mu_1\left\|u\right\|_{q,b}^q+\mu_2\left\|v\right\|_{q,b}^q,\quad
			C=\int_{\mathbb R^N}|x|^{-bp}u^\alpha v^\gamma\,dx.
		\end{equation*}
		If $(u,v)$ belonged to the zero branch, then
		$P_\nu(u,v)=\Phi_{(u,v)}''(0)=0$ would give
		\[
		\delta_q B=\frac{p-2}{p-Q}A,\qquad
		\nu C=\frac{2-Q}{p-Q}A.
		\]
		By \eqref{eq:GN} and \eqref{eq:bestC},
		\[
		A^{(2-Q)/2}\leq\frac{\delta_q(p-Q)T}{p-2},\qquad
		C\leq(S_{a,b}^{\alpha,\gamma})^{-p/2}A^{p/2}.
		\]
		We therefore obtain
		\[
		\begin{aligned}
			\nu&\geq\frac{(2-Q)(S_{a,b}^{\alpha,\gamma})^{p/2}}{p-Q}
			\left[\frac{p-2}{\delta_q(p-Q)T}\right]^{(p-2)/(2-Q)}\\
			&=\frac2p\left(\frac2Q\right)^{(p-2)/(2-Q)}
			\nu_*(\sigma_1,\sigma_2).
		\end{aligned}
		\]
		Since $0<Q<2<p$,
		\[
		\frac{\log(2/Q)}{2-Q}>\frac12>
		\frac{\log(p/2)}{p-2},\qquad
		\frac2p\left(\frac2Q\right)^{(p-2)/(2-Q)}>1.
		\]
		This contradicts $\nu<\nu_*(\sigma_1,\sigma_2)$.
		
		On the positive branch, the definition of $m_\nu$ gives
		$I_\nu(u,v)\geq m_\nu(\sigma_1,\sigma_2)$.
		On the negative branch, Lemma~\ref{lem:regularity-pohozaev} gives $u,v>0$, so $C>0$. For
		$\Phi(t)=I_\nu(t\star(u,v))$, the zeros of $\Phi'$ are the zeros of
		\[
		F(t)=e^{-Qt}\Phi'(t)
		=Ae^{(2-Q)t}-\delta_qB-\nu Ce^{(p-Q)t}.
		\]
		The derivative of $F$ changes sign exactly once. Since
		$\lim_{t\to-\infty}F(t)=-\delta_qB<0$, $F(0)=0$, and
		$F'(0)=\Phi''(0)<0$, the function $F$ has exactly one further zero
		$t^+<0$, and its sign is negative on $(-\infty,t^+)$, positive on
		$(t^+,0)$, and negative on $(0,\infty)$.
		Moreover, \eqref{eq:GN} and \eqref{eq:bestC} give, with
		\[
		g_\sigma(r)=\frac12r^2-\frac{C_{a,b,q}}q
		\bigl(\mu_1\sigma_1^{q(1-\delta_q)}+\mu_2\sigma_2^{q(1-\delta_q)}\bigr)r^Q
		-\frac\nu p(S_{a,b}^{\alpha,\gamma})^{-p/2}r^p,
		\]
		that $\Phi(t)\geq g_\sigma(e^tA^{1/2})$. The definition of
		$\nu_*(\sigma_1,\sigma_2)$ implies $\max_{r>0}g_\sigma(r)>0$.
		Since $\Phi(t)\to0$ from below as $t\to-\infty$, the signs of $\Phi'$
		show that $t=0$ is the global maximum of $\Phi$ and
		\[
		I_\nu(u,v)=\max_{t\in\mathbb R}\Phi(t)>0>
		m_\nu(\sigma_1,\sigma_2).
		\]
		On either branch,
		\[
		I_\nu(u,v)\geq
		m_\nu(\|u\|_{2,a},\|v\|_{2,a})
		\geq m_\nu(\rho_1,\rho_2).
		\]
		Equation \eqref{eq:dichotomy} then gives $c\geq m_\nu(\rho_1,\rho_2)+\Lambda_\nu$, a contradiction.
		In cases \textnormal{(ii)} and \textnormal{(iii)}, $q\delta_q\geq2$ and \eqref{eq:limit-P} give
		\begin{align*}
			I_\nu(u,v)
			&=I_\nu(u,v)-\frac12P_\nu(u,v)\\
			&=\frac{q\delta_q-2}{2q}
			\bigl(\mu_1\left\|u\right\|_{q,b}^q+\mu_2\left\|v\right\|_{q,b}^q\bigr)
			+\frac{d\nu}{N}\int_{\mathbb R^N}|x|^{-bp}u^\alpha v^\gamma\,dx\geq0.
		\end{align*}
		Thus \eqref{eq:dichotomy} yields $c\geq\Lambda_\nu$, again a contradiction.
		Consequently, $\ell=0$, and \eqref{eq:CKN-sharp} implies
		\[
		\left\|\nabla \bar u_n\right\|_{2,a}+\left\|\nabla \bar v_n\right\|_{2,a}\to0,
		\qquad\left\|\bar u_n\right\|_{p,b}+\left\|\bar v_n\right\|_{p,b}\to0.
		\]
		
		Lemma~\ref{lem:regularity-pohozaev} gives $u,v>0$ away from
		the origin. Put $w_1=u$ and $w_2=v$. If $\lambda_i\geq0$
		for either $i\in\{1,2\}$, its equation in
		\eqref{eq:compact-limit-system} yields
		\[
		-\operatorname{div}(|x|^{-2a}\nabla w_i)\geq0
		\quad\hbox{in }\mathbb R^N.
		\]
		Lemma~\ref{lem:liouville} would give $w_i=0$, a
		contradiction. Thus $\lambda_1<0$ and $\lambda_2<0$.
		
		We test the difference between \eqref{eq:PS} and \eqref{eq:compact-limit-system}
		with $(\bar u_n,0)$ and $(0,\bar v_n)$. We obtain the two identities
		\[
		\begin{aligned}
			\left\|\nabla \bar u_n\right\|_{2,a}^2-\lambda_1\left\|\bar u_n\right\|_{2,a}^2
			={}&\mu_1\int_{\mathbb R^N}|x|^{-bq}(|u_n|^{q-2}u_n-u^{q-1})\bar u_n\,dx\\
			&+\frac{\alpha\nu}{p}\int_{\mathbb R^N}|x|^{-bp}
			\bigl(|u_n|^{\alpha-2}u_n|v_n|^\gamma-u^{\alpha-1}v^\gamma\bigr)\bar u_n\,dx\\
			&+(\lambda_{1,n}-\lambda_1)\int_{\mathbb R^N}|x|^{-2a}u_n\bar u_n\,dx+o(1),
		\end{aligned}
		\]
		and
		\[
		\begin{aligned}
			\left\|\nabla \bar v_n\right\|_{2,a}^2-\lambda_2\left\|\bar v_n\right\|_{2,a}^2
			={}&\mu_2\int_{\mathbb R^N}|x|^{-bq}(|v_n|^{q-2}v_n-v^{q-1})\bar v_n\,dx\\
			&+\frac{\gamma\nu}{p}\int_{\mathbb R^N}|x|^{-bp}
			\bigl(|u_n|^\alpha|v_n|^{\gamma-2}v_n-u^\alpha v^{\gamma-1}\bigr)\bar v_n\,dx\\
			&+(\lambda_{2,n}-\lambda_2)\int_{\mathbb R^N}|x|^{-2a}v_n\bar v_n\,dx+o(1).
		\end{aligned}
		\]
		The lower-order integrals tend to zero by strong convergence in weighted $L^q$.
		The H\"older inequality and strong convergence in the weighted critical space give
		\[
		\begin{aligned}
			&\left|\int_{\mathbb R^N}|x|^{-bp}
			\bigl(|u_n|^{\alpha-2}u_n|v_n|^\gamma-u^{\alpha-1}v^\gamma\bigr)\bar u_n\,dx\right|\\
			&\quad\leq
			\bigl(\left\|u_n\right\|_{p,b}^{\alpha-1}\left\|v_n\right\|_{p,b}^\gamma
			+\left\|u\right\|_{p,b}^{\alpha-1}\left\|v\right\|_{p,b}^\gamma\bigr)\left\|\bar u_n\right\|_{p,b}=o(1),
		\end{aligned}
		\]
		and
		\[
		\begin{aligned}
			&\left|\int_{\mathbb R^N}|x|^{-bp}
			\bigl(|u_n|^\alpha|v_n|^{\gamma-2}v_n
			-u^\alpha v^{\gamma-1}\bigr)\bar v_n\,dx\right|\\
			&\quad\leq
			\bigl(\|u_n\|_{p,b}^\alpha\|v_n\|_{p,b}^{\gamma-1}
			+\|u\|_{p,b}^\alpha\|v\|_{p,b}^{\gamma-1}\bigr)
			\|\bar v_n\|_{p,b}=o(1).
		\end{aligned}
		\]
		Each multiplier error is bounded by
		$2\rho_i^2|\lambda_{i,n}-\lambda_i|=o(1)$.
		Consequently, the two identities reduce to
		\[
		\left\|\nabla \bar u_n\right\|_{2,a}^2-\lambda_1\left\|\bar u_n\right\|_{2,a}^2
		=o(1),\qquad
		\left\|\nabla \bar v_n\right\|_{2,a}^2-\lambda_2\left\|\bar v_n\right\|_{2,a}^2=o(1).
		\]
		Since $\lambda_1,\lambda_2<0$, we obtain strong convergence of each component in $X_{a,r}$.
		Hence $\left\|u\right\|_{2,a}=\rho_1$, $\left\|v\right\|_{2,a}=\rho_2$, and $I_\nu(u,v)=c$.
	\end{proof}
	
	\section{The first normalized solution in the mass-subcritical case}\label{sec:first}
	Throughout this section, we assume that $2<q<q_c$ and $0<\nu<\nu_*$.
	We set
	\begin{equation*}
		h_\nu(r)={}\frac12r^2
		-\frac{C_{a,b,q}}q
		\bigl(\mu_1\rho_1^{q(1-\delta_q)}+\mu_2\rho_2^{q(1-\delta_q)}\bigr)r^{q\delta_q}-\frac\nu{p}(S_{a,b}^{\alpha,\gamma})^{-p/2}r^{p}.
	\end{equation*}
	By \eqref{eq:GN} and \eqref{eq:bestC},
	\[
	I_\nu(u,v)\geq h_\nu\left((\left\|\nabla u\right\|_{2,a}^2+\left\|\nabla v\right\|_{2,a}^2)^{1/2}\right)
	\quad\text{on }\mathcal T_r(\rho_1,\rho_2).
	\]
	\begin{lemma}\label{lem:geometry}
		The function $h_\nu$ has exactly two critical points in $(0,+\infty)$: a strict local minimum of negative energy
		and a strict global maximum of positive energy. Moreover, there exist unique numbers
		\begin{equation*}
			0<R_0<R_1
		\end{equation*}
		such that $h_\nu(R_0)=h_\nu(R_1)=0$, and
		$h_\nu(r)>0$ if and only if $r\in(R_0,R_1)$.
	\end{lemma}
	
	\begin{proof}
		We divide by $r^{q\delta_q}$ and differentiate:
		\[
		\begin{aligned}
			\frac{h_\nu(r)}{r^{q\delta_q}}
			={}&\frac12r^{2-q\delta_q}
			-\frac\nu{p}(S_{a,b}^{\alpha,\gamma})^{-p/2}r^{p-q\delta_q}-\frac{C_{a,b,q}}q
			(\mu_1\rho_1^{q(1-\delta_q)}+\mu_2\rho_2^{q(1-\delta_q)}),\\
			\frac{d}{dr}\left(\frac{h_\nu(r)}{r^{q\delta_q}}\right)
			={}&r^{1-q\delta_q}\left[
			\frac{2-q\delta_q}{2}
			-\frac{\nu(p-q\delta_q)}{p}
			(S_{a,b}^{\alpha,\gamma})^{-p/2}r^{p-2}\right].
		\end{aligned}
		\]
		The expression in brackets is strictly decreasing for $r>0$ and vanishes precisely at
		\begin{equation}\label{eq:rhat}
			\widehat r_\nu=
			\left[\frac{p(2-q\delta_q)(S_{a,b}^{\alpha,\gamma})^{p/2}}
			{2\nu(p-q\delta_q)}\right]^{1/(p-2)}.
		\end{equation}
		Thus $h_\nu(r)/r^{q\delta_q}$ attains its unique maximum at this point, with value
		\[
		\frac{p-2}{2(p-q\delta_q)}\widehat r_\nu^{2-q\delta_q}
		-\frac{C_{a,b,q}}q
		(\mu_1\rho_1^{q(1-\delta_q)}+\mu_2\rho_2^{q(1-\delta_q)}).
		\]
		Substituting \eqref{eq:rhat} and using $\nu<\nu_*$, we obtain
		$h_\nu(\widehat r_\nu)/\widehat r_\nu^{q\delta_q}>0$.
		The quotient $h_\nu(r)/r^{q\delta_q}$ tends to a negative
		constant as $r\to0^+$ and to $-\infty$ as $r\to\infty$.
		Its strict monotonicity on each side of $\widehat r_\nu$ gives exactly
		two positive zeros $R_0<\widehat r_\nu<R_1$.
		Hence $h_\nu(r)>0$ precisely for $r\in(R_0,R_1)$.
		Furthermore,
		\[
		\frac{h_\nu'(r)}{r^{q\delta_q-1}}
		={}r^{2-q\delta_q}-\nu(S_{a,b}^{\alpha,\gamma})^{-p/2}r^{p-q\delta_q}-\delta_q C_{a,b,q}
		(\mu_1\rho_1^{q(1-\delta_q)}+\mu_2\rho_2^{q(1-\delta_q)}).
		\]
		This expression first increases and then decreases. It is negative at both ends.
		Since $h_\nu$ takes positive values, $h_\nu'$ is positive somewhere.
		Thus $h_\nu'$ has exactly two zeros, with successive signs $-,+,-$.
		These zeros give the stated minimum and maximum.
	\end{proof}
	
	\begin{lemma}\label{lem:P-manifold}
		We have $\mathcal P^0(\rho_1,\rho_2)=\varnothing$.
		Moreover, $\mathcal P(\rho_1,\rho_2)$ is
		a $C^1$ submanifold of $X_{a,r}\times X_{a,r}$ of codimension $3$.
	\end{lemma}
	
	\begin{proof}
		If $(u,v)\in\mathcal P^0$, combining $P_\nu(u,v)=0$ with $\Phi_{(u,v)}''(0)=0$ gives
		\[
		\begin{aligned}
			\delta_q(\mu_1\left\|u\right\|_{q,b}^q+\mu_2\left\|v\right\|_{q,b}^q)
			&=\frac{p-2}{p-q\delta_q}
			(\left\|\nabla u\right\|_{2,a}^2+\left\|\nabla v\right\|_{2,a}^2),\\
			\nu\int_{\mathbb R^N}|x|^{-bp}|u|^\alpha|v|^\gamma\,dx
			&=\frac{2-q\delta_q}{p-q\delta_q}
			(\left\|\nabla u\right\|_{2,a}^2+\left\|\nabla v\right\|_{2,a}^2).
		\end{aligned}
		\]
		Applying \eqref{eq:GN} and \eqref{eq:bestC} to the first
		and second identities, respectively, and dividing by the
		positive quantity $\|\nabla u\|_{2,a}^2+\|\nabla v\|_{2,a}^2$,
		we obtain
		\[
		\begin{aligned}
			(\left\|\nabla u\right\|_{2,a}^2+\left\|\nabla v\right\|_{2,a}^2)^{(2-q\delta_q)/2}
			&\leq\frac{\delta_q(p-q\delta_q)C_{a,b,q}}{p-2}
			(\mu_1\rho_1^{q(1-\delta_q)}+\mu_2\rho_2^{q(1-\delta_q)}),\\
			(\left\|\nabla u\right\|_{2,a}^2+\left\|\nabla v\right\|_{2,a}^2)^{(p-2)/2}
			&\geq\frac{(2-q\delta_q)(S_{a,b}^{\alpha,\gamma})^{p/2}}
			{\nu(p-q\delta_q)}.
		\end{aligned}
		\]
		Raising the first inequality to the power $\frac{p-2}{2-q\delta_q}$ and comparing it with the second yields
		\[
		\nu\geq\frac2{p}    \left(\frac2{q\delta_q}\right)^{(p-2)/(2-q\delta_q)}\nu_* >\nu_*,
		\]
		a contradiction. The last strict inequality follows from
		$\log(p/2)<(p-2)/2$ and
		$\log(2/(q\delta_q))>(2-q\delta_q)/2$.
		
		We define
		\[
		G_1(u,v)=\frac12\bigl(\left\|u\right\|_{2,a}^2-\rho_1^2\bigr),
		\qquad G_2(u,v)=\frac12\bigl(\left\|v\right\|_{2,a}^2-\rho_2^2\bigr),
		\]
		and consider the map
		\[
		\mathcal F:X_{a,r}\times X_{a,r}\longrightarrow\mathbb R^3,
		\qquad \mathcal F(u,v)=\bigl(G_1(u,v),G_2(u,v),P_\nu(u,v)\bigr).
		\]
		Since $\alpha,\gamma>1$, the functionals $G_1,G_2,P_\nu$ are all $C^1$, and $
		\mathcal P(\rho_1,\rho_2)=\mathcal F^{-1}(0,0,0).$
		We fix $(u,v)\in\mathcal P(\rho_1,\rho_2)$.
		There exists $(\varphi,\psi)\in T_{(u,v)}\mathcal T_r(\rho_1,\rho_2)$ such that
		\begin{equation}\label{eq:P-tangent-nonzero}
			P_\nu'(u,v)[\varphi,\psi]\ne0.
		\end{equation}
		Suppose instead that
		$P_\nu'(u,v)[\varphi,\psi]=0$ for every
		$(\varphi,\psi)\in T_{(u,v)}\mathcal T_r(\rho_1,\rho_2)$. The Lagrange multiplier rule gives
		$\ell_1,\ell_2\in\mathbb R$ such that
		\begin{equation}\label{eq:P-constrained-multiplier}
			P_\nu'(u,v)+\ell_1G_1'(u,v)+\ell_2G_2'(u,v)=0
			\quad\text{in }(X_{a,r}\times X_{a,r})^*.
		\end{equation}
		Equivalently, $(u,v)$ is a real-valued weak solution of
		\[
		\left\{
		\begin{aligned}
			-2\operatorname{div}(|x|^{-2a}\nabla u)+\ell_1|x|^{-2a}u
			&=q\delta_q\mu_1|x|^{-bq}|u|^{q-2}u
			+\alpha\nu|x|^{-bp}|u|^{\alpha-2}u|v|^\gamma,\\
			-2\operatorname{div}(|x|^{-2a}\nabla v)+\ell_2|x|^{-2a}v
			&=q\delta_q\mu_2|x|^{-bq}|v|^{q-2}v
			+\gamma\nu|x|^{-bp}|u|^\alpha|v|^{\gamma-2}v.
		\end{aligned}
		\right.
		\]
		We test \eqref{eq:P-constrained-multiplier} with $(u,0)$ and $(0,v)$.
		Adding gives
		\begin{equation}\label{eq:P-manifold-testing}
			\begin{aligned}
				&2\bigl(\left\|\nabla u\right\|_{2,a}^2+\left\|\nabla v\right\|_{2,a}^2\bigr)
				-q\delta_q\bigl(\mu_1\left\|u\right\|_{q,b}^q+\mu_2\left\|v\right\|_{q,b}^q\bigr)\\
				&\qquad-p\nu\int_{\mathbb R^N}|x|^{-bp}|u|^\alpha|v|^\gamma\,dx
				+\ell_1\rho_1^2+\ell_2\rho_2^2=0.
			\end{aligned}
		\end{equation}
		The cutoff calculation in Lemma~\ref{lem:regularity-pohozaev}
		gives the Pohozaev identity for this auxiliary system:
		\[
		\begin{aligned}
			&(N-2-2a)(\left\|\nabla u\right\|_{2,a}^2+\left\|\nabla v\right\|_{2,a}^2)
			+\frac{N-2a}{2}(\ell_1\rho_1^2+\ell_2\rho_2^2)\\
			=&\delta_q(N-bq)(\mu_1\left\|u\right\|_{q,b}^q+\mu_2\left\|v\right\|_{q,b}^q)
			+\nu(N-bp)
			\int_{\mathbb R^N}|x|^{-bp}|u|^\alpha|v|^\gamma\,dx.
		\end{aligned}
		\]
		We multiply \eqref{eq:P-manifold-testing} by $(N-2a)/2$ and subtract
		the Pohozaev identity. The multipliers cancel, and we obtain
		\[
		\begin{aligned}
			0=&2\bigl(\left\|\nabla u\right\|_{2,a}^2+\left\|\nabla v\right\|_{2,a}^2\bigr)
			-q\delta_q^2\bigl(\mu_1\left\|u\right\|_{q,b}^q+\mu_2\left\|v\right\|_{q,b}^q\bigr)\\
			&-p\nu\int_{\mathbb R^N}|x|^{-bp}|u|^\alpha|v|^\gamma\,dx
			=\Phi_{(u,v)}''(0).
		\end{aligned}
		\]
		Since $P_\nu(u,v)=0$, we obtain $(u,v)\in\mathcal P^0$, a contradiction.
		Thus \eqref{eq:P-tangent-nonzero} holds.
		
		For every $(u,v)\in\mathcal P(\rho_1,\rho_2)$, we have
		\[
		\begin{pmatrix}
			G_1'(u,v)[u,0] & G_1'(u,v)[0,v]\\
			G_2'(u,v)[u,0] & G_2'(u,v)[0,v]
		\end{pmatrix}
		=
		\begin{pmatrix}
			\rho_1^2 & 0\\
			0 & \rho_2^2
		\end{pmatrix},
		\qquad \rho_1^2\rho_2^2>0.
		\]
		Hence $G_1'(u,v)$ and $G_2'(u,v)$ are linearly independent. By
		\eqref{eq:P-tangent-nonzero},
		\[
		P_\nu'(u,v)\notin
		\operatorname{span}\{G_1'(u,v),G_2'(u,v)\}.
		\]
		Therefore
		\[
		\operatorname{rank}D\mathcal F(u,v)=3,
		\qquad
		D\mathcal F(u,v)(X_{a,r}\times X_{a,r})=\mathbb R^3.
		\]
		By the regular value theorem, $\mathcal P(\rho_1,\rho_2)$ is
		a $C^1$ submanifold of $X_{a,r}\times X_{a,r}$ of codimension $3$.
	\end{proof}
	
	\begin{lemma}\label{lem:fiber-sub}
		For every $(u,v)\in\mathcal T_r(\rho_1,\rho_2)$ such that
		\[
		\int_{\mathbb R^N}|x|^{-bp}|u|^\alpha|v|^\gamma\,dx>0,
		\]
		the map $\Phi_{(u,v)}$ has exactly two critical points
		$t^+(u,v)<t^-(u,v)$ and two zeros $c(u,v)<d(u,v)$, with
		\[
		t^+(u,v)<c(u,v)<t^-(u,v)<d(u,v).
		\]
		Moreover, the following properties hold.
		\begin{enumerate}
			\item[(a)] $t\star(u,v)\in\mathcal P^+$ if and only if $t=t^+(u,v)$;
			$t\star(u,v)\in\mathcal P^-$ if and only if $t=t^-(u,v)$.
			\item[(b)] For every $t\leq c(u,v)$, we have
			$\bigl(\left\|\nabla (t\star u)\right\|_{2,a}^2+\left\|\nabla (t\star v)\right\|_{2,a}^2\bigr)^{1/2}\leq R_0,$
			and
			\[
			I_\nu\bigl(t^+(u,v)\star(u,v)\bigr)
			=\min_{\substack{t\in\mathbb R\\
					e^t(\left\|\nabla u\right\|_{2,a}^2+\left\|\nabla v\right\|_{2,a}^2)^{1/2}\leq R_0}}
			I_\nu\bigl(t\star(u,v)\bigr)<0.
			\]
			\item[(c)] $\Phi_{(u,v)}$ is strictly decreasing and strictly concave on $(t^-(u,v),+\infty)$, and
			\[
			\Phi_{(u,v)}\bigl(t^-(u,v)\bigr)=\max_{t\in\mathbb R}\Phi_{(u,v)}(t)>0.
			\]
			\item[(d)] The maps $(u,v)\mapsto t^+(u,v)$ and $(u,v)\mapsto t^-(u,v)$
			are $C^1$ on the open subset of $\mathcal T_r(\rho_1,\rho_2)$ determined by this positivity condition.
		\end{enumerate}
	\end{lemma}
	
	\begin{proof}
		We fix such a pair $(u,v)$ and write
		\[
		\begin{gathered}
			A=\|\nabla u\|_{2,a}^2+\|\nabla v\|_{2,a}^2,\qquad
			B=\mu_1\|u\|_{q,b}^q+\mu_2\|v\|_{q,b}^q,\\
			C=\int_{\mathbb R^N}|x|^{-bp}|u|^\alpha|v|^\gamma\,dx>0,
		\end{gathered}
		\]
		and put $Q=q\delta_q\in(0,2)$ and $\Phi=\Phi_{(u,v)}$.
		By \eqref{eq:fiber},
		\[
		\Phi(t)=\frac12Ae^{2t}-\frac1qBe^{Qt}-\frac\nu pCe^{pt}
		\geq h_\nu(e^t\sqrt A).
		\]
		Set $r_j=\log(R_j/\sqrt A)$ for $j=0,1$.
		Lemma~\ref{lem:geometry} gives $\Phi>0$ on $(r_0,r_1)$.
		Moreover,
		\[
		\lim_{t\to-\infty}\Phi(t)=0^-,\qquad
		\lim_{t\to+\infty}\Phi(t)=-\infty.
		\]
		Thus $\Phi$ has a negative local minimum and a positive global maximum.
		We set
		\[
		g(t)=e^{-Qt}\Phi'(t)=Ae^{(2-Q)t}-\nu Ce^{(p-Q)t}-\delta_qB.
		\]
		Then $\Phi'(t)=0$ is equivalent to
		\begin{equation*}
			Ae^{(2-Q)t}-\nu Ce^{(p-Q)t}=\delta_qB,
		\end{equation*}
		and
		\[
		g'(t)=e^{(2-Q)t}\bigl[(2-Q)A-\nu(p-Q)Ce^{(p-2)t}\bigr].
		\]
		The bracket strictly decreases from $(2-Q)A$ to $-\infty$.
		Hence $g$ first increases and then decreases. Since
		\[
		\lim_{t\to-\infty}g(t)=-\delta_qB<0,\qquad
		\lim_{t\to+\infty}g(t)=-\infty,
		\]
		$g$ has at most two zeros.
		The negative minimum and positive maximum give exactly two zeros
		$t^+<t^-$, with successive signs $-,+,-$.
		By Lemma~\ref{lem:P-manifold},
		\[
		\Phi''(t^+)>0,\qquad\Phi''(t^-)<0.
		\]
		Since $\Phi'(t)=P_\nu(t\star(u,v))$, this proves (a).
		The signs of $\Phi'$ and the limits of $\Phi$ give exactly two zeros
		$c<d$, ordered by
		\[
		t^+<c<t^-<d.
		\]
		Since $\Phi>0$ on $(r_0,r_1)$, we also have
		$c\leq r_0<r_1\leq d$.
		For $t\leq c$,
		\[
		\bigl(\|\nabla(t\star u)\|_{2,a}^2+
		\|\nabla(t\star v)\|_{2,a}^2\bigr)^{1/2}=e^t\sqrt A\leq R_0.
		\]
		On $(-\infty,c]$, $\Phi$ has its unique minimum at $t^+$;
		on $[c,r_0]$, $\Phi\geq0$. Therefore
		\[
		\min_{e^t\sqrt A\leq R_0}\Phi(t)=\Phi(t^+)<0,
		\]
		which proves (b).
		
		For $t>t^-$, we have $g(t)<0$ and $g'(t)<0$. Consequently,
		\[
		\Phi'(t)=e^{Qt}g(t)<0,\qquad
		\Phi''(t)=e^{Qt}\bigl(Qg(t)+g'(t)\bigr)<0.
		\]
		Together with the sign changes of $\Phi'$, this gives
		$\Phi(t^-)=\max_{\mathbb R}\Phi>0$ and proves (c).
		
		The explicit formula for $P_\nu(t\star(u,v))$ is $C^1$
		in $(t,u,v)$. At each $t=t^\pm(u,v)$,
		\[
		P_\nu(t^\pm(u,v)\star(u,v))=0,\qquad
		\left.\frac{\partial}{\partial t}P_\nu(t\star(u,v))
		\right|_{t=t^\pm(u,v)}=\Phi''(t^\pm(u,v))\ne0.
		\]
		The implicit function theorem proves (d).
	\end{proof}
	
	For $R>0$, set
	\[
	\mathcal A_R(\sigma_1,\sigma_2)=\{(u,v)\in\mathcal T_r(\sigma_1,\sigma_2):
	(\left\|\nabla u\right\|_{2,a}^2+\left\|\nabla v\right\|_{2,a}^2)^{1/2}<R\}.
	\]
	\begin{corollary}\label{cor:subcritical-branches}
		Under the assumptions of this section, we have
		\[
		\mathcal P^+(\rho_1,\rho_2)
		\subset \mathcal A_{R_0}(\rho_1,\rho_2),
		\]
		and
		\[
		\sup_{(u,v)\in\mathcal P^+(\rho_1,\rho_2)} I_\nu(u,v)
		\leq 0
		\leq
		\inf_{(u,v)\in\mathcal P^-(\rho_1,\rho_2)} I_\nu(u,v).
		\]
	\end{corollary}
	
	\begin{proof}
		We write $A=\|\nabla u\|_{2,a}^2+\|\nabla v\|_{2,a}^2$.
		Let $(u,v)\in\mathcal P^+(\rho_1,\rho_2)$.
		If the coupling integral is positive, Lemma~\ref{lem:fiber-sub}(a), (b) gives
		\[
		t^+(u,v)=0<c(u,v),\qquad
		e^{c(u,v)}\sqrt A\leq R_0,\qquad I_\nu(u,v)<0.
		\]
		Hence $\sqrt A<R_0$.
		If the coupling integral is zero, $P_\nu(u,v)=0$ and \eqref{eq:GN} give
		\[
		\begin{aligned}
			A^{(2-q\delta_q)/2}
			&\leq\delta_q C_{a,b,q}
			\bigl(\mu_1\rho_1^{q(1-\delta_q)}+\mu_2\rho_2^{q(1-\delta_q)}\bigr)\\
			&<\frac{q\delta_q}{2}R_0^{2-q\delta_q}<R_0^{2-q\delta_q}.
		\end{aligned}
		\]
		Here the first strict inequality follows from $h_\nu(R_0)=0$.
		Thus
		\[
		\sqrt A<R_0,\qquad
		I_\nu(u,v)=\left(\frac12-\frac1{q\delta_q}\right)A<0.
		\]
		Both cases yield $\mathcal P^+\subset\mathcal A_{R_0}$ and
		$\sup_{\mathcal P^+}I_\nu\leq0$.
		
		Let $(u,v)\in\mathcal P^-(\rho_1,\rho_2)$.
		Since $P_\nu(u,v)=0$,
		\[
		0>\Phi_{(u,v)}''(0)
		=(2-q\delta_q)A-(p-q\delta_q)\nu
		\int_{\mathbb R^N}|x|^{-bp}|u|^\alpha|v|^\gamma\,dx.
		\]
		Since $2-q\delta_q>0$, the coupling integral is positive.
		Lemma~\ref{lem:fiber-sub}(a), (c) gives
		\[
		t^-(u,v)=0,\qquad
		I_\nu(u,v)=\max_{t\in\mathbb R}\Phi_{(u,v)}(t)>0.
		\]
		Taking the infimum proves the second inequality.
	\end{proof}
	
	\begin{lemma}\label{lem:local-level}
		For $0<\sigma_i\leq\rho_i$, we have
		\begin{equation*}
			m_\nu(\sigma_1,\sigma_2)
			=\inf_{\mathcal P(\sigma_1,\sigma_2)}I_\nu
			=\inf_{\mathcal A_{R_0}(\sigma_1,\sigma_2)}I_\nu<0.
		\end{equation*}
		If $0<\sigma_i\leq\tau_i\leq\rho_i$, then
		$m_\nu(\tau_1,\tau_2)\leq m_\nu(\sigma_1,\sigma_2)$.
		Moreover, there exists $\eta>0$ such that
		\begin{equation}\label{eq:boundary-gap}
			m_\nu(\rho_1,\rho_2)
			<\inf_{\mathcal A_{R_0}(\rho_1,\rho_2)\setminus\mathcal A_{R_0-\eta}(\rho_1,\rho_2)}I_\nu.
		\end{equation}
	\end{lemma}
	
	\begin{proof}
		Here $R_0$ is defined using the upper masses $(\rho_1,\rho_2)$.
		For $0<\sigma_i\leq\rho_i$, we have
		\[
		\nu_*(\sigma_1,\sigma_2)\geq\nu_*(\rho_1,\rho_2),\qquad
		I_\nu(u,v)\geq h_\nu\bigl((\|\nabla u\|_{2,a}^2+
		\|\nabla v\|_{2,a}^2)^{1/2}\bigr).
		\]
		Thus the fiber estimates and the branch signs hold for these smaller masses,
		with the same upper bound $R_0$ on the lower branch.
		Corollary~\ref{cor:subcritical-branches} gives
		\[
		\inf_{\mathcal A_{R_0}(\sigma_1,\sigma_2)}I_\nu
		\leq m_\nu(\sigma_1,\sigma_2)<0.
		\]
		For $(u,v)\in\mathcal A_{R_0}(\sigma_1,\sigma_2)$ with positive coupling integral,
		Lemma~\ref{lem:fiber-sub}(b) gives
		\[
		m_\nu(\sigma_1,\sigma_2)
		\leq I_\nu(t^+(u,v)\star(u,v))\leq I_\nu(u,v).
		\]
		If the coupling integral is zero, choose a nonzero nonnegative radial
		$\varphi\in C_c^\infty(\mathbb R^N)$ and put
		\[
		u_n=\frac{\sigma_1(|u|+n^{-1}\varphi)}
		{\||u|+n^{-1}\varphi\|_{2,a}},\qquad
		v_n=\frac{\sigma_2(|v|+n^{-1}\varphi)}
		{\||v|+n^{-1}\varphi\|_{2,a}}.
		\]
		The coupling integral of $(u_n,v_n)$ is positive. Moreover,
		\[
		(u_n,v_n)\to(|u|,|v|)\quad\text{in }X_{a,r}\times X_{a,r},\qquad
		I_\nu(|u|,|v|)=I_\nu(u,v).
		\]
		For large $n$, the pair remains in $\mathcal A_{R_0}(\sigma_1,\sigma_2)$.
		We pass to the limit in the preceding inequality. Hence
		\[
		m_\nu(\sigma_1,\sigma_2)=\inf_{\mathcal A_{R_0}(\sigma_1,\sigma_2)}I_\nu.
		\]
		Since $\mathcal P^0=\varnothing$, $I_\nu<0$ on $\mathcal P^+$,
		and $I_\nu>0$ on $\mathcal P^-$, this also equals
		$\inf_{\mathcal P(\sigma_1,\sigma_2)}I_\nu$.
		
		Since $h_\nu(R_0)=0$ and $m_\nu(\rho_1,\rho_2)<0$,
		we can choose $\eta\in(0,R_0)$ such that
		\[
		h_\nu(r)\geq\frac12m_\nu(\rho_1,\rho_2)
		\quad(R_0-\eta\leq r\leq R_0).
		\]
		Therefore
		\[
		\inf_{\mathcal A_{R_0}(\rho_1,\rho_2)\setminus
			\mathcal A_{R_0-\eta}(\rho_1,\rho_2)}I_\nu
		\geq\frac12m_\nu(\rho_1,\rho_2)>m_\nu(\rho_1,\rho_2).
		\]
		
		For a pair $z=(z_1,z_2)$, write
		\[
		\begin{gathered}
			A(z)=\sum_{i=1}^2\|\nabla z_i\|_{2,a}^2,\qquad
			B(z)=\sum_{i=1}^2\mu_i\|z_i\|_{q,b}^q,\\
			C(z)=\int_{\mathbb R^N}|x|^{-bp}|z_1|^\alpha|z_2|^\gamma\,dx.
		\end{gathered}
		\]
		Fix $0<\sigma_i\leq\tau_i\leq\rho_i$ and $\varepsilon>0$.
		Since $h_\nu\geq0$ on $[R_0,\widehat r_\nu]$,
		\[
		m_\nu(\sigma_1,\sigma_2)=
		\inf_{\mathcal A_{\widehat r_\nu}(\sigma_1,\sigma_2)}I_\nu,
		\qquad
		m_\nu(\tau_1,\tau_2)=
		\inf_{\mathcal A_{\widehat r_\nu}(\tau_1,\tau_2)}I_\nu.
		\]
		Choose $f=(f_1,f_2)\in\mathcal A_{\widehat r_\nu}(\sigma_1,\sigma_2)$ with
		\[
		I_\nu(f)\leq m_\nu(\sigma_1,\sigma_2)+\frac\varepsilon2.
		\]
		Take a radial $\varphi\in C_c^\infty(\mathbb R^N)$ such that
		$0\leq\varphi\leq1$, $\varphi=1$ on $B_1$, and $\varphi=0$ outside $B_2$.
		Put $f_{i,\delta}(x)=f_i(x)\varphi(\delta x)$ and
		$z_\delta=(f_{1,\delta},f_{2,\delta})$.
		The cutoff error satisfies
		\[
		\int |x|^{-2a}|f_i|^2|\nabla\varphi(\delta x)|^2\delta^2\,dx
		\leq C\delta^2\|f_i\|_{2,a}^2\to0.
		\]
		The remaining errors are tails of integrable functions. Thus
		$z_\delta\to f$ in $X_{a,r}\times X_{a,r}$.
		We fix $\delta>0$ and $\eta_1>0$ so that
		\[
		I_\nu(z_\delta)\leq I_\nu(f)+\frac\varepsilon4,\qquad
		A(z_\delta)^{1/2}<\widehat r_\nu-\eta_1,\qquad
		\|f_{i,\delta}\|_{2,a}\leq\sigma_i\leq\tau_i.
		\]
		Choose a nonzero radial $\psi\in C_c^\infty(B_{1+4/\delta}
		\setminus\overline{B_{4/\delta}})$ and set
		\[
		w_i=\frac{(\tau_i^2-\|f_{i,\delta}\|_{2,a}^2)^{1/2}}
		{\|\psi\|_{2,a}}\psi,\qquad
		w=(w_1,w_2),\qquad Z_s=z_\delta+s\star w\quad(s<0).
		\]
		The supports of $z_\delta$ and $s\star w$ are disjoint. Hence
		\[
		\|(Z_s)_i\|_{2,a}^2=\|f_{i,\delta}\|_{2,a}^2+
		\|w_i\|_{2,a}^2=\tau_i^2,\qquad i=1,2,
		\]
		and
		\begin{equation}\label{eq:mass-padding-integrals}
			\begin{aligned}
				A(Z_s)&=A(z_\delta)+e^{2s}A(w),\\
				B(Z_s)&=B(z_\delta)+e^{q\delta_qs}B(w),\\
				C(Z_s)&=C(z_\delta)+e^{ps}C(w).
			\end{aligned}
		\end{equation}
		In particular,
		\[
		I_\nu(Z_s)=I_\nu(z_\delta)+I_\nu(s\star w),\qquad
		I_\nu(s\star w)\to0,\quad e^sA(w)^{1/2}\to0
		\quad(s\to-\infty).
		\]
		We choose $s<0$ so that
		$|I_\nu(s\star w)|<\varepsilon/4$ and
		$e^sA(w)^{1/2}<\eta_1/2$. Then
		\[
		A(Z_s)^{1/2}\leq A(z_\delta)^{1/2}+e^sA(w)^{1/2}
		<\widehat r_\nu,\qquad
		Z_s\in\mathcal A_{\widehat r_\nu}(\tau_1,\tau_2),
		\]
		and
		\[
		m_\nu(\tau_1,\tau_2)\leq I_\nu(Z_s)
		\leq I_\nu(f)+\frac\varepsilon2
		\leq m_\nu(\sigma_1,\sigma_2)+\varepsilon.
		\]
		Letting $\varepsilon\to 0^+$ proves the mass monotonicity.
	\end{proof}
	
	\begin{lemma}\label{lem:scalar-sub}
		We have $-\infty<e_i(\rho)<0$, and $e_i$ is strictly decreasing for $\rho>0$. Moreover,
		\begin{equation*}
			m_\nu(\rho_1,\rho_2)<\min\{e_1(\rho_1),e_2(\rho_2)\}<0.
		\end{equation*}
	\end{lemma}
	\begin{proof}
		By \eqref{eq:GN} and $q\delta_q<2$,
		for every $w\in S_a(\rho)$ we have
		\[
		E_i(w)\geq \frac12\|\nabla w\|_{2,a}^2
		-\frac{\mu_i C_{a,b,q}}q\rho^{q(1-\delta_q)}
		\|\nabla w\|_{2,a}^{q\delta_q}.
		\]
		Hence $e_i(\rho)>-\infty$. For every $w\in S_a(\rho)$ and $t\ll0$,
		\[
		E_i(t\star w)=\frac12e^{2t}\left\|\nabla w\right\|_{2,a}^2
		-\frac{\mu_i}qe^{q\delta_qt}\left\|w\right\|_{q,b}^q<0,
		\]
		so $e_i(\rho)<0$.
		
		If $0<\rho<\tau$, set $c=\tau/\rho>1$ and let $\{w_n\}\subset S_a(\rho)$ be a minimizing sequence
		for $e_i(\rho)$. Then $cw_n\in S_a(\tau)$, and
		\[
		E_i(cw_n)=c^2E_i(w_n)
		-\frac{\mu_i}q(c^q-c^2)\left\|w_n\right\|_{q,b}^q\leq c^2E_i(w_n).
		\]
		Letting $n\to\infty$, we obtain
		$e_i(\tau)\leq c^2e_i(\rho)<e_i(\rho).
		$
		
		For every $w\in S_a(\rho_1)$, the scalar fiber satisfies
		\[
		\frac{d}{dt}E_1(t\star w)
		=e^{q\delta_qt}\left[e^{(2-q\delta_q)t}\left\|\nabla w\right\|_{2,a}^2
		-\mu_1\delta_q\left\|w\right\|_{q,b}^q\right].
		\]
		The bracket is strictly increasing. Its unique zero satisfies
		$e^{(2-q\delta_q)t}=\mu_1\delta_q\|w\|_{q,b}^q/\|\nabla w\|_{2,a}^2$
		and gives the global minimum. We project a minimizing sequence for
		$e_1(\rho_1)$ onto this scalar Pohozaev constraint. Denoting it again by $w_n$, we have
		\[
		\left\|\nabla w_n\right\|_{2,a}^2=\mu_1\delta_q\left\|w_n\right\|_{q,b}^q,\qquad
		\left\|\nabla w_n\right\|_{2,a}^{2-q\delta_q}
		\leq\mu_1\delta_q C_{a,b,q}\rho_1^{q(1-\delta_q)}.
		\]
		Since $h_\nu(R_0)=0$,
		\[
		\frac12R_0^{2-q\delta_q}
		>\frac{C_{a,b,q}}q
		(\mu_1\rho_1^{q(1-\delta_q)}+\mu_2\rho_2^{q(1-\delta_q)}),
		\]
		and hence
		\[
		\mu_1\delta_q C_{a,b,q}\rho_1^{q(1-\delta_q)}
		<\frac{q\delta_q}{2}R_0^{2-q\delta_q}<R_0^{2-q\delta_q}.
		\]
		Consequently,
		\[
		\left\|\nabla w_n\right\|_{2,a}
		\leq \left(\frac{q\delta_q}{2}\right)^{\frac{1}{2-q\delta_q}}
		R_0 < R_0.
		\]
		We fix $z\in S_a(\rho_2)$. By the uniform gradient bound, we can choose
		one $t_0<0$ such that $E_2(t_0\star z)<0$ and
		$(w_n,t_0\star z)\in\mathcal A_{R_0}(\rho_1,\rho_2)$ for every $n$.
		Since the coupling term is nonpositive in the energy,
		$
		m_\nu(\rho_1,\rho_2)\leq E_1(w_n)+E_2(t_0\star z).
		$
		Letting $n\to\infty$ gives $m_\nu<e_1(\rho_1)$. Interchanging the two components proves the other inequality.
	\end{proof}
	
	\begin{proof}[Proof of Theorem~\ref{thm:subcritical}: the first solution]
		By Lemma~\ref{lem:local-level},
		\[
		m_\nu(\rho_1,\rho_2)
		=\inf_{\mathcal A_{R_0}(\rho_1,\rho_2)}I_\nu.
		\]
		Taking componentwise absolute values preserves the masses and energy.
		The approximation in Lemma~\ref{lem:local-level} gives a nonnegative minimizing sequence
		$\{(\widetilde u_n,\widetilde v_n)\}
		\subset\mathcal A_{R_0}(\rho_1,\rho_2)$ such that
		$
		\int_{\mathbb R^N}|x|^{-bp}
		|\widetilde u_n|^\alpha|\widetilde v_n|^\gamma\,dx>0$.
		Lemma \ref{lem:fiber-sub}\textnormal{(b)} then gives
		\[
		I_\nu\bigl(
		t^+(\widetilde u_n,\widetilde v_n)
		\star(\widetilde u_n,\widetilde v_n)
		\bigr)
		\leq I_\nu(\widetilde u_n,\widetilde v_n).
		\]
		After this projection, we have
		$
		(\widetilde u_n,\widetilde v_n)
		\in\mathcal P^+(\rho_1,\rho_2).
		$
		In particular, $P_\nu(\widetilde u_n,\widetilde v_n)=0$.
		
		By \eqref{eq:boundary-gap}, for some $\eta>0$ and all large $n$, we have
		$
		\bigl(\|\nabla\widetilde u_n\|_{2,a}^2
		+\|\nabla\widetilde v_n\|_{2,a}^2\bigr)^{1/2}<R_0-\eta.
		$
		Applying Ekeland's variational principle to $I_\nu$ on the
		complete set
		\[
		\left\{(u,v)\in\mathcal T_r(\rho_1,\rho_2):
		\bigl(\|\nabla u\|_{2,a}^2+\|\nabla v\|_{2,a}^2\bigr)^{1/2}
		\leq R_0-\frac{\eta}{2}\right\},
		\]
		where the infimum remains $m_\nu$, yields a sequence satisfying
		\[
		\|(u_n,v_n)-(\widetilde u_n,\widetilde v_n)\|_
		{X_{a,r}\times X_{a,r}}\to0.
		\]
		For large $n$, these points lie in the relative interior of the complete set.
		The constrained derivative therefore tends to zero. Hence there are
		$\lambda_{1,n},\lambda_{2,n}\in\mathbb R$ such that
		\[
		\begin{gathered}
			I_\nu'(u_n,v_n)
			-\lambda_{1,n}(|x|^{-2a}u_n,0)
			-\lambda_{2,n}(0,|x|^{-2a}v_n)
			\longrightarrow0
			\quad\text{in }(X_{a,r}\times X_{a,r})^*,\\
			I_\nu(u_n,v_n)\longrightarrow m_\nu(\rho_1,\rho_2),\\
			P_\nu(u_n,v_n)
			=P_\nu(\widetilde u_n,\widetilde v_n)+o(1)
			\longrightarrow0.
		\end{gathered}
		\]
		Since $\widetilde u_n,\widetilde v_n\geq0$, we also have
		$\left\|u_n^-\right\|_{2,a}+\left\|v_n^-\right\|_{2,a}\to0$.
		Therefore, up to a subsequence,
		\[
		u_n^-,v_n^-\longrightarrow0
		\qquad\text{almost everywhere in }\mathbb R^N.
		\]
		
		Lemmas~\ref{lem:local-level} and~\ref{lem:scalar-sub} verify the
		hypotheses of Proposition~\ref{prop:compactness}(i) at
		$c=m_\nu(\rho_1,\rho_2)$. We obtain a strong limit $(u_+,v_+)$
		and negative multipliers.
		Since \(I_\nu(u_+,v_+)=m_\nu<0\), we have
		\((u_+,v_+)\in\mathcal P^+\subset\mathcal A_{R_0}\).
		By Lemma~\ref{lem:local-level},
		\(m_\nu=\inf_{\mathcal A_{R_0}}I_\nu\),
		hence \((u_+,v_+)\) is a local minimizer under
		the radial mass constraints.
		Moreover, every radial normalized solution belongs to
		$\mathcal P$ by Lemma~\ref{lem:regularity-pohozaev}.
		Since $m_\nu=\inf_{\mathcal P}I_\nu$,
		the solution $(u_+,v_+)$ is also a radial normalized
		ground state.
	\end{proof}
	
	\section{The second normalized solution in the mass-subcritical case}\label{sec:second}
	Throughout this section, $2<q<q_c$ and $0<\nu<\nu_*$. We fix the first solution
	$(u_+,v_+)$ from Section~\ref{sec:first}. All parameters, including
	$\nu$, remain fixed as $\varepsilon\to0$. Constants in the
	truncation and interaction estimates may depend on these parameters.
	Set $I_\nu^c=\{(u,v)\in\mathcal T_r(\rho_1,\rho_2):I_\nu(u,v)\leq c\}$ and define
	\[
	\mathcal J(s,u,v)=I_\nu(s\star(u,v)),
	\]
	\[
	\Gamma_1=\left\{\gamma\in C([0,1],\mathbb R\times\mathcal T_r(\rho_1,\rho_2)):
	\begin{array}{l}
		\gamma(0)\in\{0\}\times\mathcal P^+(\rho_1,\rho_2),\\
		\gamma(1)\in\{0\}\times I_\nu^{2m_\nu(\rho_1,\rho_2)}
	\end{array}\right\}.
	\]
	\begin{lemma}\label{lem:minimax}
		Set
		\[
		\sigma_\nu
		=\inf_{\gamma\in\Gamma_1}
		\max_{\tau\in[0,1]}\mathcal J(\gamma(\tau)).
		\]
		Then $\Gamma_1\ne\varnothing$, and
		\begin{equation}\label{eq:minimax}
			0<l_\nu(\rho_1,\rho_2)=\sigma_\nu.
		\end{equation}
	\end{lemma}
	
	\begin{proof}
		We take a pair $(u,v)\in\mathcal T_r(\rho_1,\rho_2)$ with
		$\int_{\mathbb R^N}|x|^{-bp}|u|^\alpha|v|^\gamma\,dx>0$
		and apply Lemma~\ref{lem:fiber-sub}. Thus
		$\mathcal P^-(\rho_1,\rho_2)\ne\varnothing$.
		Let $(u,v)\in\mathcal P^-(\rho_1,\rho_2)$.
		As shown in the proof of Corollary~\ref{cor:subcritical-branches}, the coupling integral is positive.
		We choose $t_0>0$ so large that
		$I_\nu(t_0\star(u,v))\leq 2m_\nu(\rho_1,\rho_2)$, and set
		\[
		\gamma(\tau)
		=\left(0,\bigl[(1-\tau)t^+(u,v)+\tau t_0\bigr]
		\star(u,v)\right),
		\qquad \tau\in[0,1].
		\]
		Then $\gamma\in\Gamma_1$. Hence $\Gamma_1\ne\varnothing$, and
		\[
		\sigma_\nu
		\leq\max_{\tau\in[0,1]}\mathcal J(\gamma(\tau))
		\leq\max_{t\in\mathbb R}\Phi_{(u,v)}(t)
		=I_\nu(u,v).
		\]
		Taking the infimum over $(u,v)\in\mathcal P^-(\rho_1,\rho_2)$ yields
		$\sigma_\nu\leq l_\nu(\rho_1,\rho_2)$.
		
		Conversely, let $\gamma=(\gamma_1,\gamma_2)\in\Gamma_1$.
		Replacing it by
		$\tau\mapsto(0,\gamma_1(\tau)\star\gamma_2(\tau))$
		preserves the endpoints and the energy. We may therefore assume
		that $\gamma_1\equiv0$.
		Let $t^-(u,v)$ denote the larger critical point of
		$\Phi_{(u,v)}$ when the coupling integral is positive,
		and set $t^-(u,v)=+\infty$ when it vanishes.
		We show that the extended map
		\[
		t^-:\gamma_2([0,1])\longrightarrow\mathbb R\cup\{+\infty\}
		\]
		is continuous on the compact set
		$\gamma_2([0,1])\subset\mathcal T_r(\rho_1,\rho_2)$. Write
		\[
		A(u,v)=\left\|\nabla u\right\|_{2,a}^2+\left\|\nabla v\right\|_{2,a}^2,\quad
		B(u,v)=\mu_1\left\|u\right\|_{q,b}^q+\mu_2\left\|v\right\|_{q,b}^q,\quad
		C(u,v)=\int_{\mathbb R^N}\frac{|u|^\alpha |v|^\gamma}{|x|^{bp}}\,dx.
		\]
		Both $A$ and $B$ are continuous and strictly positive on the mass constraint.
		They therefore have positive lower bounds and finite upper bounds on
		$\gamma_2([0,1])$. On $C>0$, the implicit function theorem gives
		continuity of $t^-$.
		If \(C_n\to0^+\), the function
		\[
		t\mapsto A_ne^{(2-q\delta_q)t}
		-\nu C_ne^{(p-q\delta_q)t}
		\]
		attains its maximum at
		\[
		\tau_n=\frac1{p-2}
		\log\frac{(2-q\delta_q)A_n}
		{\nu(p-q\delta_q)C_n}\to+\infty,
		\]
		since $A_n$ has a positive lower bound. Lemma~\ref{lem:fiber-sub} gives
		$t_n^->\tau_n$. Hence $t_n^-\to+\infty$.
		This proves continuity at points where $C=0$.
		
		Since $\gamma_2(0)\in\mathcal P^+$, we have
		$t^-(\gamma_2(0))>0$, with the value $+\infty$ allowed.
		If the terminal endpoint had zero coupling, its fiber would have
		a unique critical point, which is its global minimum and belongs
		to $\mathcal P^+$.
		Projection onto this minimum would give
		\[
		m_\nu(\rho_1,\rho_2)
		\leq\min_{t\in\mathbb R}I_\nu(t\star\gamma_2(1))
		\leq I_\nu(\gamma_2(1))
		\leq2m_\nu(\rho_1,\rho_2)<m_\nu(\rho_1,\rho_2),
		\]
		a contradiction. Moreover, $t^-(\gamma_2(1))<0$. Indeed, if
		$t^-(\gamma_2(1))\geq0$, then
		\[
		\Phi_{\gamma_2(1)}(0)
		=I_\nu(\gamma_2(1))\leq2m_\nu<0
		\]
		and the fiber geometry in Lemma~\ref{lem:fiber-sub} imply
		$0<c(\gamma_2(1))$, where $c(\gamma_2(1))$ is the smaller
		zero of $\Phi_{\gamma_2(1)}$. Projection onto
		the fiber minimum would again give an element of $\mathcal P^+$ with energy at most
		$I_\nu(\gamma_2(1))\leq2m_\nu<m_\nu$, a contradiction.
		We apply the intermediate value theorem to the extended map $t^-$.
		There exists $\tau_\gamma\in(0,1)$ such that
		$t^-(\gamma_2(\tau_\gamma))=0$.
		The coupling is therefore positive, and
		\[
		\gamma_2(\tau_\gamma)\in\mathcal P^-(\rho_1,\rho_2).
		\]
		Therefore
		\[
		l_\nu(\rho_1,\rho_2)
		\leq I_\nu(\gamma_2(\tau_\gamma))
		\leq\max_{\tau\in[0,1]}\mathcal J(\gamma(\tau)).
		\]
		Taking the infimum over $\gamma\in\Gamma_1$, we obtain
		$l_\nu(\rho_1,\rho_2)\leq\sigma_\nu$, and hence
		$l_\nu(\rho_1,\rho_2)=\sigma_\nu$.
		For any $(u,v)\in\mathcal P^-(\rho_1,\rho_2)$, mass-preserving scaling
		allows us to choose $t_b\in\mathbb R$ such that
		\[
		e^{t_b}\bigl(\|\nabla u\|_{2,a}^2+\|\nabla v\|_{2,a}^2\bigr)^{1/2}
		=\widehat r_\nu,
		\]
		where $\widehat r_\nu$ is defined by \eqref{eq:rhat} and satisfies $h_\nu(\widehat r_\nu)>0$.
		Thus
		$
		I_\nu(u,v)
		=\max_t I_\nu(t\star(u,v))
		\geq I_\nu(t_b\star(u,v))
		\geq h_\nu(\widehat r_\nu)>0.
		$
		Taking the infimum over $\mathcal P^-(\rho_1,\rho_2)$, we obtain
		$l_\nu(\rho_1,\rho_2)\geq h_\nu(\widehat r_\nu)>0$.
	\end{proof}
	
	\begin{lemma}\label{lem:PS-second}
		There exists a radial sequence satisfying \eqref{eq:PS} at level $c=l_\nu(\rho_1,\rho_2)$.
	\end{lemma}
	\begin{proof}
		Set
		$
		X=\mathbb R\times\mathcal T_r(\rho_1,\rho_2),
		\mathcal F=\{A=\gamma([0,1]):\gamma\in\Gamma_1\},
		$
		and take
		\[
		B=\bigl(\{0\}\times\mathcal P^+(\rho_1,\rho_2)\bigr)
		\cup\bigl(\{0\}\times I_\nu^{2m_\nu(\rho_1,\rho_2)}\bigr).
		\]
		Since $\mathcal P^0=\varnothing$, the set $\mathcal P^+$
		is closed in the mass constraint. Hence $B$ is closed.
		Each mass map is smooth and has nonzero derivative on
		$S_a(\rho_i)$. Thus $X$ is a smooth Hilbert manifold.
		Equip it with the induced product Riemannian metric.
		Its intrinsic distance dominates the ambient distance.
		An intrinsic Cauchy sequence therefore has an ambient
		limit in $X$, since the mass constraints are closed.
		A local chart at that limit gives convergence for the
		intrinsic distance. Hence $X$ is complete.
		Each mass sphere is path connected: normalize the line
		segment between two nonopposite points, and use an
		intermediate independent point for opposite points.
		Therefore $X$ is connected.
		The family $\mathcal F$ is homotopy-stable, consists of compact
		sets, and has extended boundary $B$. Indeed, let
		$\eta\in C([0,1]\times X,X)$ satisfy $\eta(0,x)=x$ for every
		$x\in X$ and fix $B$ pointwise at each time. For any
		$\gamma\in\Gamma_1$, the path
		\[
		\widetilde\gamma(\tau)=\eta(1,\gamma(\tau)),
		\qquad \tau\in[0,1],
		\]
		has the same endpoints as $\gamma$ and therefore belongs to
		$\Gamma_1$. Hence
		$\eta(1,\gamma([0,1]))\in\mathcal F$.
		
		Lemma~\ref{lem:minimax} gives
		\[
		\sup_B\mathcal J\leq0<\sigma_\nu=l_\nu(\rho_1,\rho_2).
		\]
		Taking absolute values is continuous in $X_{a,r}$.
		For real functions it preserves the gradient norm and every nonlinear
		integral. After projecting an augmented path as in
		Lemma~\ref{lem:minimax}, we may therefore choose minimizing paths
		whose two function components are nonnegative and which satisfy
		\[
		\begin{gathered}
			\widehat\gamma_n=(0,\gamma_{2,n})\in\Gamma_1,\\
			\max_{\tau\in[0,1]}I_\nu(\gamma_{2,n}(\tau))
			\longrightarrow\sigma_\nu.
		\end{gathered}
		\]
		Set $A_n=\widehat\gamma_n([0,1])$. Applying Lemma~\ref{lem:shadowing-minimax}
		to $\mathfrak J=\mathcal J$, $\mathcal G=\mathcal F$, and these near-optimal sets yields
		$(s_n,w_n,z_n)\in X$ such that
		\[
		\begin{gathered}
			\mathcal J(s_n,w_n,z_n)\longrightarrow\sigma_\nu,\\
			\partial_s\mathcal J(s_n,w_n,z_n)\longrightarrow0,
			\qquad
			\|\partial_{(u,v)}\mathcal J(s_n,w_n,z_n)\|
			\longrightarrow0.
		\end{gathered}
		\]
		Since the intrinsic distance dominates the ambient distance and
		$A_n=\{0\}\times\gamma_{2,n}([0,1])$, the shadowing estimate gives
		\begin{equation}\label{eq:distance}
			|s_n|+\operatorname{dist}_{X_a\times X_a}
			\bigl((w_n,z_n),\gamma_{2,n}([0,1])\bigr)\longrightarrow0.
		\end{equation}
		Here the derivatives with respect to $(u,v)$ are restricted to the corresponding tangent spaces of the mass constraint.
		
		Set $(u_n,v_n)=s_n\star(w_n,z_n)$. Then
		\[
		I_\nu(u_n,v_n)\to l_\nu(\rho_1,\rho_2),\qquad
		P_\nu(u_n,v_n)=\partial_s\mathcal J(s_n,w_n,z_n)\to0.
		\]
		For $(\phi,\psi)\in T_{(u_n,v_n)}\mathcal T_r$, the vector
		$(-s_n)\star(\phi,\psi)$ belongs to $T_{(w_n,z_n)}\mathcal T_r$.
		Differentiation at fixed $s_n$ gives
		\[
		d(I_\nu|_{\mathcal T_r})(u_n,v_n)[\phi,\psi]
		=\partial_{(u,v)}\mathcal J(s_n,w_n,z_n)
		[(-s_n)\star(\phi,\psi)].
		\]
		By \eqref{eq:scaling-norms},
		$\|(-s_n)\star h\|_{X_a}\leq\max\{1,e^{-s_n}\}\|h\|_{X_a}$.
		Hence
		\begin{equation}\label{eq:PS-return-estimate}
			\|d(I_\nu|_{\mathcal T_r})(u_n,v_n)\|
			\leq\max\{1,e^{-s_n}\}
			\|\partial_{(u,v)}\mathcal J(s_n,w_n,z_n)\|\to0.
		\end{equation}
		Equation \eqref{eq:bounded-sub} and the GN inequality give
		boundedness of $(u_n,v_n)$, since $q\delta_q<2$.
		
		Write $w_{1,n}=u_n$, $w_{2,n}=v_n$, and define
		\[
		\Pi_{i,n}\phi=\phi-
		\frac{\int|x|^{-2a}w_{i,n}\phi\,dx}{\rho_i^2}w_{i,n},
		\qquad i=1,2.
		\]
		These maps have uniformly bounded operator norms on $X_{a,r}$,
		and $(\Pi_{1,n}\phi,\Pi_{2,n}\psi)\in T_{(u_n,v_n)}\mathcal T_r$.
		Put
		\[
		\lambda_{1,n}=\rho_1^{-2}I_\nu'(u_n,v_n)[u_n,0],
		\qquad
		\lambda_{2,n}=\rho_2^{-2}I_\nu'(u_n,v_n)[0,v_n].
		\]
		Testing $I_\nu'$ on the projected vector yields
		\begin{equation}\label{eq:PS-multiplier-recovery}
			\begin{aligned}
				&\|I_\nu'(u_n,v_n)
				-\lambda_{1,n}(|x|^{-2a}u_n,0)
				-\lambda_{2,n}(0,|x|^{-2a}v_n)\|_{(X_{a,r}\times X_{a,r})^*}\\
				&\hspace{25mm}\leq C\|d(I_\nu|_{\mathcal T_r})(u_n,v_n)\|
				\longrightarrow0.
			\end{aligned}
		\end{equation}
		Scaling preserves the weighted mass of the negative part.
		Since the path components are nonnegative, \eqref{eq:distance} gives
		\begin{equation}\label{eq:PS-negative-parts}
			\begin{aligned}
				\|u_n^-\|_{2,a}+\|v_n^-\|_{2,a}
				&=\|w_n^-\|_{2,a}+\|z_n^-\|_{2,a}\\
				&\leq C\operatorname{dist}_{X_a\times X_a}
				((w_n,z_n),\gamma_{2,n}([0,1]))\to0.
			\end{aligned}
		\end{equation}
		A subsequence has negative parts converging to zero almost everywhere.
		This proves \eqref{eq:PS}.
	\end{proof}
	Set
	\[
	\eta_\varepsilon(x)=\phi U_\varepsilon,
	\]
	where $U_\varepsilon$ is defined by \eqref{eq:extremal-family} and
	$\phi\in C_0^\infty(\mathbb R^N)$ is a radial cut-off function satisfying
	\[
	0\leq \phi\leq 1;\qquad
	\phi(x)=1\ \text{for }|x|\leq 1;\qquad
	\phi(x)=0\ \text{for }|x|\geq 2.
	\]
	\begin{lemma}\label{lem:bubble}
		Put $k=N-2-2a\in(0,2]$.  As $\varepsilon\to 0^+$,
		\begin{equation}\label{eq:bubble-estimates}
			\begin{gathered}
				\left\|\nabla \eta_\varepsilon\right\|_{2,a}^2=S(a,b)^{N/(2d)}+O(\varepsilon^{k}),\\
				\left\|\eta_\varepsilon\right\|_{p,b}^{p}
				=S(a,b)^{N/(2d)}+O(\varepsilon^{kp/2}),\\
				\left\|\eta_\varepsilon\right\|_{2,a}^2\asymp
				\begin{cases}
					\varepsilon^k,&0<k<2,\\
					\varepsilon^2|\log\varepsilon|,&k=2.
				\end{cases}
			\end{gathered}
		\end{equation}
		For every $2<q<p$,
		\begin{equation}\label{eq:bubble-low}
			\left\|\eta_\varepsilon\right\|_{q,b}^q\asymp
			\begin{cases}
				\varepsilon^{kq/2},&q<\frac{N}{b+k},\\
				\varepsilon^{kq/2}|\log\varepsilon|,&q=\frac{N}{b+k},\\
				\varepsilon^{q(1-\delta_q)},&q>\frac{N}{b+k}.
			\end{cases}
		\end{equation}
		In particular,
		\[
		\eta_\varepsilon\rightharpoonup 0\quad\text{in }X_a,
		\qquad
		\eta_\varepsilon\to0\quad\text{in }L^q(\mathbb R^N;|x|^{-bq}\,dx).
		\]
	\end{lemma}
	
	\begin{proof}
		The explicit formula \eqref{eq:extremal-family} gives
		\[
		U(r)\asymp(1+r)^{-k},\qquad
		|U'(r)|\leq Cr^{-k-1}\quad(r\geq1).
		\]
		Since $U_\varepsilon(r)=\varepsilon^{-k/2}U(r/\varepsilon)$,
		for $r\geq1$ and $0<\varepsilon<1$ we have
		\[
		U_\varepsilon(r)\leq C\varepsilon^{k/2}r^{-k},
		\qquad
		|U_\varepsilon'(r)|\leq
		C\varepsilon^{k/2}r^{-k-1}.
		\]
		Thus
		\[
		\int_{|x|>1}|x|^{-2a}|\nabla U_\varepsilon|^2\,dx
		\leq C\varepsilon^k\int_1^\infty r^{-k-1}\,dr
		\leq C\varepsilon^k.
		\]
		Expanding $\nabla(\phi U_\varepsilon)$, the two additional
		cutoff terms satisfy
		\[
		\int_{1<|x|<2}|x|^{-2a}
		\left(U_\varepsilon^2|\nabla\phi|^2
		+2|\phi U_\varepsilon\nabla\phi\cdot
		\nabla U_\varepsilon|\right)dx
		\leq C\varepsilon^k.
		\]
		Since $\|\nabla U_\varepsilon\|_{2,a}^2=S(a,b)^{N/(2d)}$,
		these estimates prove the first assertion.
		The identity $N-bp=kp/2$ also gives
		\[
		0\leq\|U_\varepsilon\|_{p,b}^p
		-\|\eta_\varepsilon\|_{p,b}^p
		\leq C\varepsilon^{kp/2}
		\int_1^\infty r^{N-1-bp-kp}\,dr
		=C\varepsilon^{kp/2}\int_1^\infty r^{-1-kp/2}\,dr.
		\]
		This proves the second assertion.
		Since $U(r)\asymp1$ for $0<r\leq1$ and
		$U(r)\asymp r^{-k}$ for $r\geq1$, the cut-off properties give
		\[
		\begin{aligned}
			\|\eta_\varepsilon\|_{2,a}^2
			&\asymp \varepsilon^2
			\left(1+\int_1^{1/\varepsilon}r^{1-k}\,dr\right),\\
			\|\eta_\varepsilon\|_{q,b}^q
			&\asymp \varepsilon^{q(1-\delta_q)}
			\left(1+\int_1^{1/\varepsilon}
			r^{N-1-q(b+k)}\,dr\right).
		\end{aligned}
		\]
		For $L>1$,
		\[
		\int_1^L r^\sigma\,dr=
		\begin{cases}
			(L^{\sigma+1}-1)/(\sigma+1),&\sigma\ne-1,\\
			\log L,&\sigma=-1.
		\end{cases}
		\]
		Taking $\sigma=1-k$ and $\sigma=N-1-q(b+k)$ yields
		\eqref{eq:bubble-estimates} and \eqref{eq:bubble-low}.
		In the latter calculation,
		$q(1-\delta_q)-N+q(b+k)=kq/2$.
		Boundedness in $X_a$ and
		$\|\eta_\varepsilon\|_{2,a}\to0$ imply
		$\eta_\varepsilon\rightharpoonup0$ in $X_a$,
		while \eqref{eq:GN} gives strong convergence in
		$L^q(\mathbb R^N;|x|^{-bq})$.
	\end{proof}
	
	Following the separate normalization in
	\cite{GuoHeShuaiZhong2026}, we set, for $t\geq0$,
	\[
	u_{\varepsilon,t}=u_++t\sqrt\alpha\,\eta_\varepsilon,
	\qquad v_{\varepsilon,t}=v_++t\sqrt\gamma\,\eta_\varepsilon,
	\]
	\begin{equation*}
		\gamma_\varepsilon(t)=
		\left(\frac{\rho_1u_{\varepsilon,t}}{\left\|u_{\varepsilon,t}\right\|_{2,a}},
		\frac{\rho_2v_{\varepsilon,t}}{\left\|v_{\varepsilon,t}\right\|_{2,a}}\right),
		\qquad H_\varepsilon(t)=I_\nu(\gamma_\varepsilon(t)).
	\end{equation*}
	
	\begin{lemma}\label{lem:path-estimates}
		For every fixed $T>0$, the following estimates hold as $\varepsilon\to0^+$,
		uniformly for $t\in[0,T]$:
		\begin{enumerate}
			\item[\textnormal{(i)}] The weighted masses satisfy
			\[
			\|u_{\varepsilon,t}\|_{2,a}^2=\rho_1^2+o(1),
			\qquad
			\|v_{\varepsilon,t}\|_{2,a}^2=\rho_2^2+o(1).
			\]
			
			\item[\textnormal{(ii)}] The lower-order terms satisfy
			\[
			\|u_{\varepsilon,t}\|_{q,b}^q=\|u_+\|_{q,b}^q+o(1),
			\qquad
			\|v_{\varepsilon,t}\|_{q,b}^q=\|v_+\|_{q,b}^q+o(1).
			\]
			
			\item[\textnormal{(iii)}] The critical mixed term satisfies
			\begin{equation*}
				\begin{aligned}
					\int_{\mathbb R^N}|x|^{-bp}
					u_{\varepsilon,t}^{\alpha}v_{\varepsilon,t}^{\gamma}\,dx=\int_{\mathbb R^N}|x|^{-bp}
					u_+^{\alpha}v_+^{\gamma}\,dx
					+\alpha^{\alpha/2}\gamma^{\gamma/2}
					S(a,b)^{N/(2d)}t^{p}+o(1).
				\end{aligned}
			\end{equation*}
			
			\item[\textnormal{(iv)}] The gradient terms satisfy
			\[
			\begin{aligned}
				\|\nabla u_{\varepsilon,t}\|_{2,a}^2
				&=\|\nabla u_+\|_{2,a}^2
				+\alpha S(a,b)^{N/(2d)}t^2+o(1),\\
				\|\nabla v_{\varepsilon,t}\|_{2,a}^2
				&=\|\nabla v_+\|_{2,a}^2
				+\gamma S(a,b)^{N/(2d)}t^2+o(1).
			\end{aligned}
			\]
			
			\item[\textnormal{(v)}] For every fixed $\eta\in\mathbb R$, the normalization factors satisfy
			\[
			\begin{gathered}
				\left(\frac{\rho_1}{\|u_{\varepsilon,t}\|_{2,a}}\right)^\eta
				=1+o(1),
				\qquad
				\left(\frac{\rho_2}{\|v_{\varepsilon,t}\|_{2,a}}\right)^\eta
				=1+o(1),\\
				\frac{d}{dt}
				\left(\frac{\rho_1}{\|u_{\varepsilon,t}\|_{2,a}}\right)^\eta
				=o(1),
				\qquad
				\frac{d}{dt}
				\left(\frac{\rho_2}{\|v_{\varepsilon,t}\|_{2,a}}\right)^\eta
				=o(1).
			\end{gathered}
			\]
		\end{enumerate}
		Moreover, there exist $T>0$ and $\varepsilon_T>0$ such that
		\[
		H_\varepsilon(T)<2m_\nu(\rho_1,\rho_2)<0,
		\quad \text{for }0<\varepsilon<\varepsilon_T.
		\]
	\end{lemma}
	
	\begin{proof}
		By the definition of the path,
		\begin{equation}\label{eq:path-masses}
			\begin{aligned}
				\|u_{\varepsilon,t}\|_{2,a}^2
				&=\rho_1^2+2t\sqrt\alpha
				\int_{\mathbb R^N}|x|^{-2a}u_+\eta_\varepsilon\,dx
				+\alpha t^2\|\eta_\varepsilon\|_{2,a}^2,\\
				\|v_{\varepsilon,t}\|_{2,a}^2
				&=\rho_2^2+2t\sqrt\gamma
				\int_{\mathbb R^N}|x|^{-2a}v_+\eta_\varepsilon\,dx
				+\gamma t^2\|\eta_\varepsilon\|_{2,a}^2.
			\end{aligned}
		\end{equation}
		Combining this with the H\"older inequality and Lemma \ref{lem:bubble}
		proves \textnormal{(i)}.
		Assertion \textnormal{(ii)} follows from $\|\eta_\varepsilon\|_{q,b}\to0$;
		assertion \textnormal{(iv)} follows by expanding the squared gradient norms and using
		$\eta_\varepsilon\rightharpoonup0$
		together with \eqref{eq:bubble-estimates}.
		For each fixed $t$, Lemma~\ref{lem:vector-BL} gives
		\[
		\begin{aligned}
			\int_{\mathbb R^N}|x|^{-bp}
			u_{\varepsilon,t}^{\alpha}v_{\varepsilon,t}^{\gamma}\,dx
			&=\int_{\mathbb R^N}|x|^{-bp}
			u_+^{\alpha}v_+^{\gamma}\,dx
			+\int_{\mathbb R^N}|x|^{-bp}
			(u_{\varepsilon,t}-u_+)^{\alpha}(v_{\varepsilon,t}-v_+)^{\gamma}\,dx+o(1)\\
			&=\int_{\mathbb R^N}|x|^{-bp}
			u_+^{\alpha}v_+^{\gamma}\,dx
			+\alpha^{\alpha/2}\gamma^{\gamma/2}t^{p}
			\|\eta_\varepsilon\|_{p,b}^{p}+o(1),
		\end{aligned}
		\]
		which proves \textnormal{(iii)}.
		For $r>1$ and $A,B\geq0$, the mean value theorem gives
		\[
		|A^r-B^r|
		\leq r(A^{r-1}+B^{r-1})|A-B|.
		\]
		We apply this estimate to each factor and use the H\"older inequality.
		The quantities in \textnormal{(i)--(iv)} are uniformly Lipschitz
		in $t\in[0,T]$, since $\eta_\varepsilon$ is bounded in $X_a$.
		The pointwise convergences are therefore uniform on $[0,T]$.
		
		For \textnormal{(v)}, set
		$(w_{1,+},w_{2,+})=(u_+,v_+)$,
		$(w_{1,\varepsilon,t},w_{2,\varepsilon,t})
		=(u_{\varepsilon,t},v_{\varepsilon,t})$, and
		$(\sigma_1,\sigma_2)=(\sqrt\alpha,\sqrt\gamma)$.
		By \eqref{eq:path-masses}, for $i=1,2$,
		\[
		\begin{aligned}
			\frac{d}{dt}
			\left(\frac{\rho_i}{\|w_{i,\varepsilon,t}\|_{2,a}}\right)^\eta
			={}&-\eta
			\left(\frac{\rho_i}{\|w_{i,\varepsilon,t}\|_{2,a}}\right)^\eta
			\frac{\sigma_i\displaystyle\int_{\mathbb R^N}
				|x|^{-2a}w_{i,+}\eta_\varepsilon\,dx
				+\sigma_i^2t\|\eta_\varepsilon\|_{2,a}^2}
			{\|w_{i,\varepsilon,t}\|_{2,a}^2}
			=o(1).
		\end{aligned}
		\]
		The denominators converge uniformly to $\rho_i^2>0$.
		The numerators tend uniformly to zero by
		$\|\eta_\varepsilon\|_{2,a}\to0$.
		The same mass identities give convergence of both
		normalization factors to one. This proves \textnormal{(v)}.
		
		Substituting \textnormal{(i)--(v)} into the energy functional and using
		$I_\nu(u_+,v_+)=m_\nu(\rho_1,\rho_2)$ and
		$\alpha+\gamma=p$, we obtain
		\begin{equation}\label{eq:path-limit}
			\begin{aligned}
				H_\varepsilon(t)
				={}&m_\nu(\rho_1,\rho_2)+S(a,b)^{N/(2d)}
				\left[\frac{p}2t^2
				-\frac{\nu\alpha^{\alpha/2}\gamma^{\gamma/2}}{p}t^{p}\right]+o(1).
			\end{aligned}
		\end{equation}
		Since $p>2$, this gives $H_\varepsilon(T)<2m_\nu(\rho_1,\rho_2)$
		for large $T$ and sufficiently small $\varepsilon$.
	\end{proof}
	
	\begin{lemma}\label{lem:path-limit}
		Take $T$ as in Lemma \ref{lem:path-estimates}, decreasing $\varepsilon_T>0$ if necessary.
		For every $0<\varepsilon<\varepsilon_T$,
		any maximum point $t_\varepsilon$ of $H_\varepsilon$ on $[0,T]$
		satisfies
		\[
		H_\varepsilon(t_\varepsilon)
		=\max_{t\in[0,T]}H_\varepsilon(t)
		\geq l_\nu(\rho_1,\rho_2)>0,
		\]
		\[
		0<\inf_{0<\varepsilon<\varepsilon_T}t_\varepsilon
		\leq\sup_{0<\varepsilon<\varepsilon_T}t_\varepsilon<T,
		\]
		and
		\begin{equation}\label{eq:t-star}
			t_\varepsilon\longrightarrow t_*
			=\left(
			\frac{p}{\nu\alpha^{\alpha/2}\gamma^{\gamma/2}}
			\right)^{1/(p-2)}
			\in(0,T).
		\end{equation}
		Moreover, for every $A,B>0$,
		\[
		\max_{t>0}\bigl(At^2-Bt^{p}\bigr)
		=\frac{2d}{N}
		\left(\frac{N-2d}{N}\right)^{(N-2d)/(2d)}
		A^{N/(2d)}B^{-(N-2d)/(2d)},
		\]
		and the maximum is attained only at
		$t = \left( \frac{(N-2d)A}{NB} \right)^{\frac{N-2d}{4d}}.$
		In particular,
		\begin{equation}\label{eq:pure-bubble-max}
			\begin{aligned}
				&\max_{t\geq0}\left\{
				\frac{p}2t^2\|\nabla\eta_\varepsilon\|_{2,a}^2
				-\frac{\nu\alpha^{\alpha/2}\gamma^{\gamma/2}}{p}
				t^{p}\|\eta_\varepsilon\|_{p,b}^{p}
				\right\}\\
				&\quad=\frac dN\nu^{-(N-2d)/(2d)}
				\left[
				p\alpha^{-\alpha/p}\gamma^{-\gamma/p}
				\frac{\|\nabla\eta_\varepsilon\|_{2,a}^2}
				{\|\eta_\varepsilon\|_{p,b}^2}
				\right]^{N/(2d)}\\
				&\quad=\Lambda_\nu+O(\varepsilon^{N-2-2a}).
			\end{aligned}
		\end{equation}
	\end{lemma}
	
	\begin{proof}
		Since
		$\gamma_\varepsilon(0)=(u_+,v_+)\in\mathcal P^+(\rho_1,\rho_2)$,
		and $H_\varepsilon(T)<2m_\nu(\rho_1,\rho_2)$, the path
		$\tau\mapsto(0,\gamma_\varepsilon(T\tau))$ belongs to $\Gamma_1$.
		Thus \eqref{eq:minimax} gives
		\[
		\max_{t\in[0,T]}H_\varepsilon(t)
		\geq l_\nu(\rho_1,\rho_2)>0.
		\]
		The energy is negative at both endpoints. Thus
		$0<t_\varepsilon<T$ and $H_\varepsilon'(t_\varepsilon)=0$.
		By \eqref{eq:path-limit}, $H_\varepsilon$ converges uniformly on $[0,T]$ to
		\[
		m_\nu(\rho_1,\rho_2)+S(a,b)^{N/(2d)}
		\left[\frac{p}2t^2
		-\frac{\nu\alpha^{\alpha/2}\gamma^{\gamma/2}}{p}t^{p}\right].
		\]
		The limiting function has its unique maximum at $t_*$.
		Our choice of $T$ gives $0<t_*<T$.
		Let $\varepsilon_n\to0^+$ be arbitrary. Since $t_{\varepsilon_n}\in[0,T]$,
		we may pass to a subsequence such that
		\[
		t_{\varepsilon_n}\longrightarrow \bar t\in[0,T].
		\]
		By the definition of a maximum point,
		\[
		H_{\varepsilon_n}(t_{\varepsilon_n})
		\geq H_{\varepsilon_n}(t_*).
		\]
		Using the uniform convergence in \eqref{eq:path-limit} and letting $n\to\infty$, we obtain
		\[
		\frac{p}2\bar t^{\,2}
		-\frac{\nu\alpha^{\alpha/2}\gamma^{\gamma/2}}{p}
		\bar t^{\,p}
		\geq
		\frac{p}2t_*^2
		-\frac{\nu\alpha^{\alpha/2}\gamma^{\gamma/2}}{p}
		t_*^{p}.
		\]
		Uniqueness of the maximum point implies that $\bar t=t_*$. Therefore
		\[
		t_\varepsilon\longrightarrow t_*
		\qquad\text{as }\varepsilon\to0^+.
		\]
		Decreasing $\varepsilon_T>0$ if necessary, we obtain
		\[
		0<\frac{t_*}{2}\leq t_\varepsilon
		\leq\frac{t_*+T}{2}<T,
		\qquad 0<\varepsilon<\varepsilon_T.
		\]
		
		For $A,B>0$, the derivative of $At^2-Bt^{p}$ is
		$2At-pBt^{p-1}$, whose unique positive zero is
		\[
		t=\left(\frac{2A}{pB}\right)^{1/(p-2)}
		=\left(\frac{(N-2d)A}{NB}\right)^{(N-2d)/(4d)}.
		\]
		The derivative is positive to the left of this point and negative to its right. Substitution gives the stated maximum.
		Taking
		\[
		A=\frac{p}2\|\nabla\eta_\varepsilon\|_{2,a}^2,
		\qquad
		B=\frac{\nu\alpha^{\alpha/2}\gamma^{\gamma/2}}{p}
		\|\eta_\varepsilon\|_{p,b}^{p},
		\]
		we obtain from \eqref{eq:bubble-estimates}, as $\varepsilon\to0^+$,
		\[
		\begin{aligned}
			\frac{\|\nabla\eta_\varepsilon\|_{2,a}^{2}}
			{\|\eta_\varepsilon\|_{p,b}^{2}}
			&=\frac{S(a,b)^{N/(2d)}
				+O(\varepsilon^{N-2-2a})}
			{S(a,b)^{(N-2d)/(2d)}
				+O\!\left(\varepsilon^{(N-2-2a)p/2}\right)}
			&=S(a,b)+O(\varepsilon^{N-2-2a}).
		\end{aligned}
		\]
		Since $\alpha+\gamma=p$, \eqref{eq:Ssystem} gives
		\[
		\begin{aligned}
			p\alpha^{-\alpha/p}\gamma^{-\gamma/p}S(a,b)
			&=\left[
			\left(\frac\alpha\gamma\right)^{\gamma/p}
			+\left(\frac\gamma\alpha\right)^{\alpha/p}
			\right]S(a,b)
			&=S_{a,b}^{\alpha,\gamma}.
		\end{aligned}
		\]
		Hence
		\[
		\begin{aligned}
			&\frac dN\nu^{-(N-2d)/(2d)}
			\left[
			p\alpha^{-\alpha/p}\gamma^{-\gamma/p}
			\frac{\|\nabla\eta_\varepsilon\|_{2,a}^{2}}
			{\|\eta_\varepsilon\|_{p,b}^{2}}
			\right]^{N/(2d)}\\
			&\quad=\frac dN\nu^{-(N-2d)/(2d)}
			\left[S_{a,b}^{\alpha,\gamma}
			+O(\varepsilon^{N-2-2a})\right]^{N/(2d)}\\
			&\quad=\Lambda_\nu+O(\varepsilon^{N-2-2a}),
		\end{aligned}
		\]
		which proves \eqref{eq:pure-bubble-max}.
	\end{proof}
	
	\begin{lemma}\label{lem:interaction}
		For any fixed $0<t_-<t_*<t_+<\infty$, there exists $c>0$ such that, for all sufficiently small $\varepsilon$,
		\begin{equation}\label{eq:interaction}
			\begin{aligned}
				\int_{\mathbb R^N}|x|^{-bp}\Big[&u_{\varepsilon,t}^{\alpha}v_{\varepsilon,t}^{\gamma}
				-u_+^\alpha v_+^\gamma
				-\alpha t\sqrt\alpha\,u_+^{\alpha-1}v_+^\gamma\eta_\varepsilon\\
				&-\gamma t\sqrt\gamma\,u_+^\alpha v_+^{\gamma-1}\eta_\varepsilon
				-\alpha^{\alpha/2}\gamma^{\gamma/2}t^{p}\eta_\varepsilon^{p}
				\Big]\,dx
				\geq c\varepsilon^{(N-2-2a)/2}
			\end{aligned}
		\end{equation}
		uniformly for $t\in[t_-,t_+]$.
	\end{lemma}
	\begin{proof}
		For $r,s>0$, $r+s\geq1$, and $x_i,y_i\geq0$, we have
		\begin{equation}\label{eq:monomial-superadditivity}
			(x_1+x_2)^r(y_1+y_2)^s
			\geq x_1^ry_1^s+x_2^ry_2^s.
		\end{equation}
		Indeed, with $R=r+s$ and $\vartheta=r/R$, the function
		$(x,y)\mapsto x^\vartheta y^{1-\vartheta}$ is concave and positively
		homogeneous of degree one, hence superadditive. Raising the resulting
		inequality to the power $R\geq1$ and using
		$(A+B)^R\geq A^R+B^R$ proves \eqref{eq:monomial-superadditivity}.
		
		For nonnegative $t_1,t_2,s_1,s_2$, set
		$f(\tau)=(t_1+\tau s_1)^\alpha(t_2+\tau s_2)^\gamma$.
		Applying \eqref{eq:monomial-superadditivity} with
		$(r,s)=(\alpha-1,\gamma)$ and $(r,s)=(\alpha,\gamma-1)$, whose sums both
		equal $p-1>1$, gives
		\[
		f'(\tau)\geq f'(0)+p\tau^{p-1}s_1^\alpha s_2^\gamma,
		\qquad 0\leq\tau\leq1.
		\]
		Integration over $[0,1]$ proves
		\[
		(t_1+s_1)^\alpha(t_2+s_2)^\gamma-t_1^\alpha t_2^\gamma
		-\alpha t_1^{\alpha-1}t_2^\gamma s_1
		-\gamma t_1^\alpha t_2^{\gamma-1}s_2-s_1^\alpha s_2^\gamma\geq0.
		\]
		Consequently, the integrand in \eqref{eq:interaction}
		is nonnegative throughout $\mathbb R^N$.
		
		We fix $R>0$ and choose
		\[
		M\geq\frac{\max\{-\lambda_{1,+},-\lambda_{2,+}\}}{2(N-2a)}.
		\]
		The function
		\[
		u_+(R)e^{M(|x|^2-R^2)}
		\]
		satisfies
		\begin{equation}\label{eq:fz-bds}
			\begin{aligned}
				&-\operatorname{div}\left(
				|x|^{-2a}\nabla\bigl[u_+(R)e^{M(|x|^2-R^2)}\bigr]
				\right)
				-\lambda_{1,+}|x|^{-2a}u_+(R)e^{M(|x|^2-R^2)}\\
				&\quad=|x|^{-2a}u_+(R)e^{M(|x|^2-R^2)}
				\Bigl[-\lambda_{1,+}-2M(N-2a)-4M^2|x|^2\Bigr]\\
				&\quad\leq-4M^2|x|^{2-2a}u_+(R)e^{M(|x|^2-R^2)}
				\leq0.
			\end{aligned}
		\end{equation}
		The equation for $u_+$ gives
		\begin{equation*}
			\begin{aligned}
				-\operatorname{div}(|x|^{-2a}\nabla u_+)
				-\lambda_{1,+}|x|^{-2a}u_+
				={}&\mu_1|x|^{-bq}u_+^{q-1}\\
				&+\frac{\alpha\nu}{p}|x|^{-bp}
				u_+^{\alpha-1}v_+^\gamma\geq0
				\quad\text{in }B_R\setminus\{0\}.
			\end{aligned}
		\end{equation*}
		Since $u_+$ is radial, on $\partial B_R$ we have
		\[
		u_+(R)e^{M(|x|^2-R^2)}=u_+(R)=u_+(x).
		\]
		We extend
		\[
		\zeta(x)=\bigl[u_+(R)e^{M(|x|^2-R^2)}-u_+(x)\bigr]^+
		\]
		by zero outside $B_R$. Its trace on $\partial B_R$ vanishes, and
		\[
		0\leq\zeta\leq u_+(R),\qquad
		\int_{B_R}|x|^{-2a}|\nabla\zeta|^2\,dx<\infty.
		\]
		Put $k=N-2-2a>0$.
		For $0<\delta<R/4$, choose a smooth radial function $\chi_\delta$ such that
		\[
		0\leq\chi_\delta\leq1,\qquad
		\chi_\delta=0\ \text{on }B_\delta,\qquad
		\chi_\delta=1\ \text{outside }B_{2\delta},\qquad
		|\nabla\chi_\delta|\leq C\delta^{-1}.
		\]
		On the annulus $B_R\setminus\overline B_\delta$, the weight is
		bounded above and below by positive constants.
		Smooth approximation of the zero-trace function
		$\chi_\delta\zeta$ therefore gives $\chi_\delta\zeta\in X_{a,r}$.
		Then
		\[
		\|\zeta-\chi_\delta\zeta\|_{X_a}^2
		\leq 2\int_{B_{2\delta}}|x|^{-2a}|\nabla\zeta|^2\,dx
		+C\delta^k+C\delta^{k+2}\longrightarrow0.
		\]
		Thus $\zeta\in X_{a,r}$. We test \eqref{eq:fz-bds} and the global
		weak equation for $u_+$ with $\chi_\delta\zeta$.
		If $h_\delta=(\chi_\delta-1)\zeta$, the weighted embeddings give
		$\|h_\delta\|_{q,b}+\|h_\delta\|_{p,b}\to0$. In particular,
		\[
		\begin{aligned}
			\left|\int |x|^{-bq}u_+^{q-1}h_\delta\,dx\right|
			&\leq\|u_+\|_{q,b}^{q-1}\|h_\delta\|_{q,b}\to0,\\
			\left|\int |x|^{-bp}u_+^{\alpha-1}v_+^\gamma h_\delta\,dx\right|
			&\leq\|u_+\|_{p,b}^{\alpha-1}
			\|v_+\|_{p,b}^{\gamma}\|h_\delta\|_{p,b}\to0.
		\end{aligned}
		\]
		Letting $\delta\to0$ and subtracting, we obtain
		\[
		\begin{aligned}
			0\leq{}&\int_{B_R}|x|^{-2a}
			\nabla\bigl[u_+(R)e^{M(|x|^2-R^2)}-u_+\bigr]
			\cdot\nabla\bigl[u_+(R)e^{M(|x|^2-R^2)}-u_+\bigr]^+
			\,dx\\
			&-\lambda_{1,+}\int_{B_R}|x|^{-2a}
			\bigl[u_+(R)e^{M(|x|^2-R^2)}-u_+\bigr]
			\bigl[u_+(R)e^{M(|x|^2-R^2)}-u_+\bigr]^+
			\,dx\\
			\leq{}&-\mu_1\int_{B_R}|x|^{-bq}u_+^{q-1}
			\bigl[u_+(R)e^{M(|x|^2-R^2)}-u_+\bigr]^+
			\,dx\\
			&-\frac{\alpha\nu}{p}
			\int_{B_R}|x|^{-bp}u_+^{\alpha-1}v_+^\gamma
			\bigl[u_+(R)e^{M(|x|^2-R^2)}-u_+\bigr]^+
			\,dx
			\leq0.
		\end{aligned}
		\]
		Since $\lambda_{1,+}<0$, it follows that
		\[
		\bigl[u_+(R)e^{M(|x|^2-R^2)}-u_+(x)\bigr]^+=0
		\quad\text{a.e. in }B_R.
		\]
		Therefore,
		\[
		u_+(x)\geq u_+(R)e^{M(|x|^2-R^2)}
		\geq u_+(R)e^{-MR^2}>0
		\quad\text{a.e. in }B_R.
		\]
		The same comparison for $v_+$ gives
		\[
		v_+(x)\geq v_+(R)e^{M(|x|^2-R^2)}
		\geq v_+(R)e^{-MR^2}>0
		\quad\text{a.e. in }B_R.
		\]
		The finite radial gradient energy also implies
		\[
		r^{(N-2-2a)/2}u_+(r)\to0,\qquad
		r^{(N-2-2a)/2}v_+(r)\to0\quad(r\to0^+).
		\]
		Indeed, for $0<r<R$, absolute continuity of the radial profile and the H\"older inequality give
		\[
		\begin{aligned}
			r^{(N-2-2a)/2}|u_+(r)|
			\leq{}&r^{(N-2-2a)/2}|u_+(R)|+\frac{1}{\sqrt{N-2-2a}}
			\left(\int_0^R s^{N-1-2a}|u_+'(s)|^2\,ds\right)^{1/2}.
		\end{aligned}
		\]
		Letting $r\to0^+$ and then $R\to0^+$ proves this limit.
		The argument for $v_+$ is identical.
		On $\varepsilon\leq|x|\leq2\varepsilon$, we have
		$\eta_\varepsilon\asymp\varepsilon^{-(N-2-2a)/2}$.
		The ratios $u_+/\eta_\varepsilon$ and $v_+/\eta_\varepsilon$
		therefore tend uniformly to zero on this annulus.
		In particular, for any fixed $\omega\in(0,1)$ and all sufficiently small $\varepsilon$, we have
		\[
		0\leq\frac{u_+}{t\sqrt\alpha\eta_\varepsilon}\leq\omega,\qquad
		0\leq\frac{v_+}{t\sqrt\gamma\eta_\varepsilon}\leq\omega
		\quad\text{on }\{\varepsilon\leq|x|\leq2\varepsilon\},\quad t\in[t_-,t_+].
		\]
		Applying the convexity inequality to each factor on this annulus, we obtain
		\[
		\begin{aligned}
			u_{\varepsilon,t}^{\alpha}v_{\varepsilon,t}^{\gamma}
			-\alpha^{\alpha/2}\gamma^{\gamma/2}t^{p}\eta_\varepsilon^{p}
			\geq{}&
			\alpha(t\sqrt\alpha\,\eta_\varepsilon)^{\alpha-1}
			(t\sqrt\gamma\,\eta_\varepsilon)^\gamma u_++\gamma(t\sqrt\alpha\,\eta_\varepsilon)^\alpha
			(t\sqrt\gamma\,\eta_\varepsilon)^{\gamma-1}v_+\\
			\geq{}&c_0\eta_\varepsilon^{p-1}(u_++v_+),
		\end{aligned}
		\]
		where $c_0>0$ is independent of $t,\varepsilon,\omega$.
		For the three remaining terms to be subtracted in \eqref{eq:interaction}, the above bounds on the ratios yield
		\[u_+^\alpha v_+^\gamma
		\leq C\omega^{p-1}\eta_\varepsilon^{p-1}(u_+)\leq C\omega^{p-1}\eta_\varepsilon^{p-1}(u_++v_+),
		\]
		\[
		\alpha t\sqrt\alpha\,u_+^{\alpha-1}v_+^\gamma\eta_\varepsilon
		\leq C\omega^{p-2}\eta_\varepsilon^{p-1}v_+,\quad
		\gamma t\sqrt\gamma\,u_+^\alpha v_+^{\gamma-1}\eta_\varepsilon
		\leq C\omega^{p-2}\eta_\varepsilon^{p-1}u_+.
		\]
		Choose $\omega$ sufficiently small that the sum of these upper bounds is at most
		$(c_0/2)\eta_\varepsilon^{p-1}(u_++v_+)$, and then choose
		$\varepsilon$ so that the bounds on the ratios hold. Thus
		\[
		\begin{aligned}
			&u_{\varepsilon,t}^{\alpha}v_{\varepsilon,t}^{\gamma}
			-u_+^\alpha v_+^\gamma
			-\alpha t\sqrt\alpha\,u_+^{\alpha-1}v_+^\gamma\eta_\varepsilon
			-\gamma t\sqrt\gamma\,u_+^\alpha v_+^{\gamma-1}\eta_\varepsilon
			-\alpha^{\alpha/2}\gamma^{\gamma/2}t^{p}\eta_\varepsilon^{p}\geq(c_0/2)\eta_\varepsilon^{p-1}(u_++v_+).
		\end{aligned}
		\]
		Combining the positive lower bound for the first solution with nonnegativity of the integrand outside the annulus, we obtain
		\[
		\begin{aligned}
			\text{the left-hand side of \eqref{eq:interaction}}
			&\geq c\int_{\varepsilon\leq|x|\leq2\varepsilon}
			|x|^{-bp}\eta_\varepsilon^{p-1}\,dx\\
			&=c\varepsilon^{N-bp-(N-2-2a)(p-1)/2}
			\int_{1\leq|y|\leq2}|y|^{-bp}U(y)^{p-1}\,dy\\
			&\geq c\varepsilon^{(N-2-2a)/2}.
		\end{aligned}
		\]
	\end{proof}
	
	\begin{lemma}\label{lem:normalization-cancellation}
		Let $t_\varepsilon$ be the maximizer from Lemma~\ref{lem:path-limit}, and put
		$k=N-2-2a\in(0,2]$.  Then
		\begin{equation}\label{eq:normalization-core}
			\begin{aligned}
				H_\varepsilon(t_\varepsilon)\leq{}&m_\nu(\rho_1,\rho_2)
				+\frac p2t_\varepsilon^2\left\|\nabla \eta_\varepsilon\right\|_{2,a}^2
				-\frac{\nu\alpha^{\alpha/2}\gamma^{\gamma/2}}p
				t_\varepsilon^p\left\|\eta_\varepsilon\right\|_{p,b}^p\\
				&-\frac\nu p\int_{\mathbb R^N}|x|^{-bp}\Bigl[
				u_{\varepsilon,t_\varepsilon}^{\alpha}v_{\varepsilon,t_\varepsilon}^{\gamma}
				-u_+^\alpha v_+^\gamma
				-\alpha t_\varepsilon\sqrt\alpha\,u_+^{\alpha-1}v_+^\gamma\eta_\varepsilon\\
				&\hspace{20mm}-\gamma t_\varepsilon\sqrt\gamma\,u_+^\alpha v_+^{\gamma-1}\eta_\varepsilon
				-\alpha^{\alpha/2}\gamma^{\gamma/2}t_\varepsilon^p\eta_\varepsilon^p
				\Bigr]\,dx+o(\varepsilon^{k/2}).
			\end{aligned}
		\end{equation}
	\end{lemma}
	\begin{proof}
		All $O$ and $o$ estimates are uniform for $t\in[0,T]$.
		Put $k=N-2-2a$. If $k<2$, the H\"older inequality and
		Lemma~\ref{lem:bubble} give
		\[
		\int_{\mathbb R^N}|x|^{-2a}u_+\eta_\varepsilon\,dx
		+\int_{\mathbb R^N}|x|^{-2a}v_+\eta_\varepsilon\,dx=O(\varepsilon^{k/2}).
		\]
		If $k=2$, the radial estimate in Lemma~\ref{lem:interaction} gives
		$r u_+(r),r v_+(r)\to0$ as $r\to 0^+$.  In this case
		$N-1-2a=3$, $\eta_\varepsilon(r)\leq C\varepsilon^{-1}$ for $r\leq\varepsilon$, and
		$\eta_\varepsilon(r)\leq C\varepsilon r^{-2}$ for $\varepsilon\leq r\leq2$.  Hence, for
		$w=u_+$ or $v_+$,
		\[
		\int_0^\varepsilon r^3w(r)\eta_\varepsilon(r)\,dr=O(\varepsilon^2),
		\qquad
		\int_\varepsilon^2r^3w(r)\eta_\varepsilon(r)\,dr
		\leq C\varepsilon\int_\varepsilon^2r|w(r)|\,dr=O(\varepsilon).
		\]
		The last integral is bounded because $rw(r)$ is bounded near zero and $w$ is regular away from zero.
		Thus
		\begin{equation*}
			\int_{\mathbb R^N}|x|^{-2a}u_+\eta_\varepsilon\,dx
			+\int_{\mathbb R^N}|x|^{-2a}v_+\eta_\varepsilon\,dx=O(\varepsilon).
		\end{equation*}
		We set $\vartheta_\varepsilon=\varepsilon^{k/2}$.
		Both overlap integrals are $O(\vartheta_\varepsilon)$.
		Lemma~\ref{lem:bubble} also gives
		\[
		\|\eta_\varepsilon\|_{2,a}^2
		=\begin{cases}
			O(\varepsilon^k),&0<k<2,\\
			O(\varepsilon^2|\log\varepsilon|),&k=2,
		\end{cases}
		\qquad
		\|\eta_\varepsilon\|_{2,a}^2=o(\vartheta_\varepsilon).
		\]
		Using the exact mass identities \eqref{eq:path-masses} and
		$(1+s)^{-1/2}=1-s/2+O(s^2)$, we obtain
		\begin{equation}\label{eq:normalization-expansion}
			\begin{aligned}
				\frac{\rho_1}{\left\|u_{\varepsilon,t}\right\|_{2,a}}
				&=1-\frac{t\sqrt\alpha}{\rho_1^2}
				\int_{\mathbb R^N}|x|^{-2a}u_+\eta_\varepsilon\,dx+o(\vartheta_\varepsilon),\\
				\frac{\rho_2}{\left\|v_{\varepsilon,t}\right\|_{2,a}}
				&=1-\frac{t\sqrt\gamma}{\rho_2^2}
				\int_{\mathbb R^N}|x|^{-2a}v_+\eta_\varepsilon\,dx+o(\vartheta_\varepsilon).
			\end{aligned}
		\end{equation}
		Testing the equations for $(u_+,v_+)$ with $\eta_\varepsilon$ gives
		\begin{equation}\label{eq:first-solution-tests}
			\begin{aligned}
				\int_{\mathbb R^N}|x|^{-2a}\nabla u_+\cdot\nabla\eta_\varepsilon\,dx
				={}&\lambda_{1,+}\int_{\mathbb R^N}|x|^{-2a}u_+\eta_\varepsilon\,dx
				+\mu_1\int_{\mathbb R^N}|x|^{-bq}u_+^{q-1}\eta_\varepsilon\,dx\\
				&+\frac{\alpha\nu}{p}
				\int_{\mathbb R^N}|x|^{-bp}u_+^{\alpha-1}v_+^\gamma\eta_\varepsilon\,dx,\\
				\int_{\mathbb R^N}|x|^{-2a}\nabla v_+\cdot\nabla\eta_\varepsilon\,dx
				={}&\lambda_{2,+}\int_{\mathbb R^N}|x|^{-2a}v_+\eta_\varepsilon\,dx
				+\mu_2\int_{\mathbb R^N}|x|^{-bq}v_+^{q-1}\eta_\varepsilon\,dx\\
				&+\frac{\gamma\nu}{p}
				\int_{\mathbb R^N}|x|^{-bp}u_+^\alpha v_+^{\gamma-1}\eta_\varepsilon\,dx.
			\end{aligned}
		\end{equation}
		Since $u_{\varepsilon,t}=u_++t\sqrt\alpha\,\eta_\varepsilon$ and
		$v_{\varepsilon,t}=v_++t\sqrt\gamma\,\eta_\varepsilon$, we have
		\[
		\begin{aligned}
			\|\nabla u_{\varepsilon,t}\|_{2,a}^2
			={}&\|\nabla u_+\|_{2,a}^2
			+2t\sqrt\alpha\int_{\mathbb R^N}|x|^{-2a}
			\nabla u_+\cdot\nabla\eta_\varepsilon\,dx
			+\alpha t^2\|\nabla\eta_\varepsilon\|_{2,a}^2,\\
			\|\nabla v_{\varepsilon,t}\|_{2,a}^2
			={}&\|\nabla v_+\|_{2,a}^2
			+2t\sqrt\gamma\int_{\mathbb R^N}|x|^{-2a}
			\nabla v_+\cdot\nabla\eta_\varepsilon\,dx
			+\gamma t^2\|\nabla\eta_\varepsilon\|_{2,a}^2.
		\end{aligned}
		\]
		By \eqref{eq:first-solution-tests},
		\[
		\begin{aligned}
			&t\sqrt\alpha\int_{\mathbb R^N}|x|^{-2a}
			\nabla u_+\cdot\nabla\eta_\varepsilon\,dx
			+t\sqrt\gamma\int_{\mathbb R^N}|x|^{-2a}
			\nabla v_+\cdot\nabla\eta_\varepsilon\,dx\\
			&\quad-\mu_1t\sqrt\alpha\int_{\mathbb R^N}|x|^{-bq}
			u_+^{q-1}\eta_\varepsilon\,dx
			-\mu_2t\sqrt\gamma\int_{\mathbb R^N}|x|^{-bq}
			v_+^{q-1}\eta_\varepsilon\,dx\\
			&\quad-\frac{\nu t}{p}\int_{\mathbb R^N}|x|^{-bp}
			\bigl(\alpha\sqrt\alpha\,u_+^{\alpha-1}v_+^\gamma
			+\gamma\sqrt\gamma\,u_+^\alpha v_+^{\gamma-1}\bigr)
			\eta_\varepsilon\,dx\\
			&=\lambda_{1,+}t\sqrt\alpha
			\int_{\mathbb R^N}|x|^{-2a}u_+\eta_\varepsilon\,dx
			+\lambda_{2,+}t\sqrt\gamma
			\int_{\mathbb R^N}|x|^{-2a}v_+\eta_\varepsilon\,dx.
		\end{aligned}
		\]
		Substituting these identities into $I_\nu(u_{\varepsilon,t},v_{\varepsilon,t})$ and using
		\[
		I_\nu(u_+,v_+)=m_\nu(\rho_1,\rho_2),
		\qquad
		\frac{\alpha+\gamma}{2}t^2\|\nabla\eta_\varepsilon\|_{2,a}^2
		=\frac{p}2t^2\|\nabla\eta_\varepsilon\|_{2,a}^2,
		\]
		we obtain the exact identity
		\begin{equation}\label{eq:unnormalized-energy}
			\begin{aligned}
				I_\nu(u_{\varepsilon,t},v_{\varepsilon,t})
				={}&m_\nu(\rho_1,\rho_2)
				+\frac{p}{2}t^2\left\|\nabla \eta_\varepsilon\right\|_{2,a}^2
				-\frac{\nu\alpha^{\alpha/2}\gamma^{\gamma/2}}{p}
				t^{p}\left\|\eta_\varepsilon\right\|_{p,b}^{p}\\
				&+\lambda_{1,+}t\sqrt\alpha\int_{\mathbb R^N}|x|^{-2a}u_+\eta_\varepsilon\,dx
				+\lambda_{2,+}t\sqrt\gamma\int_{\mathbb R^N}|x|^{-2a}v_+\eta_\varepsilon\,dx\\
				&-\frac{\mu_1}{q}\int_{\mathbb R^N}|x|^{-bq}
				\left[u_{\varepsilon,t}^q-u_+^q-qt\sqrt\alpha\,u_+^{q-1}\eta_\varepsilon\right]\,dx\\
				&-\frac{\mu_2}{q}\int_{\mathbb R^N}|x|^{-bq}
				\left[v_{\varepsilon,t}^q-v_+^q-qt\sqrt\gamma\,v_+^{q-1}\eta_\varepsilon\right]\,dx\\
				&-\frac{\nu}{p}\int_{\mathbb R^N}|x|^{-bp}
				\Big[u_{\varepsilon,t}^\alpha v_{\varepsilon,t}^\gamma-u_+^\alpha v_+^\gamma\\
				&\hspace{24mm}-\alpha t\sqrt\alpha\,u_+^{\alpha-1}v_+^\gamma\eta_\varepsilon
				-\gamma t\sqrt\gamma\,u_+^\alpha v_+^{\gamma-1}\eta_\varepsilon\\
				&\hspace{24mm}-\alpha^{\alpha/2}\gamma^{\gamma/2}t^{p}
				\eta_\varepsilon^{p}\Big]\,dx.
			\end{aligned}
		\end{equation}
		Both multiplier terms are $O(\vartheta_\varepsilon)$.
		
		By definition,
		\[
		\begin{aligned}
			H_\varepsilon(t)
			={}&\frac12\left(\frac{\rho_1}{\left\|u_{\varepsilon,t}\right\|_{2,a}}\right)^2
			\left\|\nabla u_{\varepsilon,t}\right\|_{2,a}^2
			+\frac12\left(\frac{\rho_2}{\left\|v_{\varepsilon,t}\right\|_{2,a}}\right)^2
			\left\|\nabla v_{\varepsilon,t}\right\|_{2,a}^2\\
			&-\frac{\mu_1}{q}\left(\frac{\rho_1}{\left\|u_{\varepsilon,t}\right\|_{2,a}}\right)^q
			\left\|u_{\varepsilon,t}\right\|_{q,b}^q
			-\frac{\mu_2}{q}\left(\frac{\rho_2}{\left\|v_{\varepsilon,t}\right\|_{2,a}}\right)^q
			\left\|v_{\varepsilon,t}\right\|_{q,b}^q\\
			&-\frac\nu{p}
			\left(\frac{\rho_1}{\left\|u_{\varepsilon,t}\right\|_{2,a}}\right)^\alpha
			\left(\frac{\rho_2}{\left\|v_{\varepsilon,t}\right\|_{2,a}}\right)^\gamma
			\int_{\mathbb R^N}|x|^{-bp}u_{\varepsilon,t}^\alpha v_{\varepsilon,t}^\gamma\,dx.
		\end{aligned}
		\]
		All energy integrals are uniformly bounded.
		Substitution of \eqref{eq:normalization-expansion} and expansion
		of the two amplitude factors at $(1,1)$ give
		\begin{equation}\label{eq:amplitude-correction}
			\begin{aligned}
				H_\varepsilon(t)-I_\nu(u_{\varepsilon,t},v_{\varepsilon,t})
				={}&-\frac{t\sqrt\alpha}{\rho_1^2}
				\left(\int_{\mathbb R^N}|x|^{-2a}u_+\eta_\varepsilon\,dx\right)\\
				&\quad\times\left[\left\|\nabla u_{\varepsilon,t}\right\|_{2,a}^2-\mu_1\left\|u_{\varepsilon,t}\right\|_{q,b}^q
				-\frac{\alpha\nu}{p}\int_{\mathbb R^N}|x|^{-bp}
				u_{\varepsilon,t}^\alpha v_{\varepsilon,t}^\gamma\,dx\right]\\
				&-\frac{t\sqrt\gamma}{\rho_2^2}
				\left(\int_{\mathbb R^N}|x|^{-2a}v_+\eta_\varepsilon\,dx\right)\\
				&\quad\times\left[\left\|\nabla v_{\varepsilon,t}\right\|_{2,a}^2-\mu_2\left\|v_{\varepsilon,t}\right\|_{q,b}^q
				-\frac{\gamma\nu}{p}\int_{\mathbb R^N}|x|^{-bp}
				u_{\varepsilon,t}^\alpha v_{\varepsilon,t}^\gamma\,dx\right]\\
				&+o(\vartheta_\varepsilon).
			\end{aligned}
		\end{equation}
		Test the equations for the first solution with $u_+$ and $v_+$, respectively.
		Together with Lemma~\ref{lem:path-estimates}, this gives
		\[
		\begin{aligned}
			&\left\|\nabla u_{\varepsilon,t}\right\|_{2,a}^2-\mu_1\left\|u_{\varepsilon,t}\right\|_{q,b}^q
			-\frac{\alpha\nu}{p}
			\int_{\mathbb R^N}|x|^{-bp}u_{\varepsilon,t}^\alpha v_{\varepsilon,t}^\gamma\,dx\\
			&\quad=\lambda_{1,+}\rho_1^2
			+\alpha\left[t^2\left\|\nabla \eta_\varepsilon\right\|_{2,a}^2
			-\frac{\nu\alpha^{\alpha/2}\gamma^{\gamma/2}}{p}
			t^{p}\left\|\eta_\varepsilon\right\|_{p,b}^{p}\right]+o(1).
		\end{aligned}
		\]
		\[
		\begin{aligned}
			&\left\|\nabla v_{\varepsilon,t}\right\|_{2,a}^2-\mu_2\left\|v_{\varepsilon,t}\right\|_{q,b}^q
			-\frac{\gamma\nu}{p}
			\int_{\mathbb R^N}|x|^{-bp}u_{\varepsilon,t}^\alpha v_{\varepsilon,t}^\gamma\,dx\\
			&\quad=\lambda_{2,+}\rho_2^2
			+\gamma\left[t^2\left\|\nabla \eta_\varepsilon\right\|_{2,a}^2
			-\frac{\nu\alpha^{\alpha/2}\gamma^{\gamma/2}}{p}
			t^{p}\left\|\eta_\varepsilon\right\|_{p,b}^{p}\right]+o(1).
		\end{aligned}
		\]
		Substituting these two identities into \eqref{eq:amplitude-correction} gives
		\begin{equation}\label{eq:normalization-cancellation}
			\begin{aligned}
				H_\varepsilon(t)-I_\nu(u_{\varepsilon,t},v_{\varepsilon,t})
				={}&-\lambda_{1,+}t\sqrt\alpha\int_{\mathbb R^N}|x|^{-2a}u_+\eta_\varepsilon\,dx
				-\lambda_{2,+}t\sqrt\gamma\int_{\mathbb R^N}|x|^{-2a}v_+\eta_\varepsilon\,dx\\
				&-\left[\frac{\alpha^{3/2}t}{\rho_1^2}
				\int_{\mathbb R^N}|x|^{-2a}u_+\eta_\varepsilon\,dx
				+\frac{\gamma^{3/2}t}{\rho_2^2}
				\int_{\mathbb R^N}|x|^{-2a}v_+\eta_\varepsilon\,dx\right]\\
				&\quad\times\left[t^2\left\|\nabla \eta_\varepsilon\right\|_{2,a}^2
				-\frac{\nu\alpha^{\alpha/2}\gamma^{\gamma/2}}{p}
				t^{p}\left\|\eta_\varepsilon\right\|_{p,b}^{p}\right]
				+o(\vartheta_\varepsilon).
			\end{aligned}
		\end{equation}
		Here the quadratic Taylor remainder, the pure bubble mass, and their products are
		$o(\vartheta_\varepsilon)$.
		
		At $t=t_\varepsilon$, \eqref{eq:t-star} gives
		\[
		t_\varepsilon^2\left\|\nabla \eta_\varepsilon\right\|_{2,a}^2
		-\frac{\nu\alpha^{\alpha/2}\gamma^{\gamma/2}}{p}
		t_\varepsilon^{p}\left\|\eta_\varepsilon\right\|_{p,b}^{p}=o(1).
		\]
		Indeed, its limit is
		\[
		S(a,b)^{N/(2d)}t_*^2
		\left[1-\frac{\nu\alpha^{\alpha/2}\gamma^{\gamma/2}}{p}
		t_*^{p-2}\right]=0.
		\]
		The product of the two brackets in \eqref{eq:normalization-cancellation}
		is therefore $o(\vartheta_\varepsilon)$.
		We add this identity to \eqref{eq:unnormalized-energy}.
		The two multiplier terms cancel separately.
		By convexity of $s\mapsto s^q$, the two lower-order remainders in
		\eqref{eq:unnormalized-energy} are nonnegative.
		Dropping their nonpositive energy contributions gives
		\eqref{eq:normalization-core}.
	\end{proof}
	
	\begin{lemma}
		We have
		\begin{equation}\label{eq:upper-second}
			0<l_\nu(\rho_1,\rho_2)<m_\nu(\rho_1,\rho_2)+\Lambda_\nu.
		\end{equation}
	\end{lemma}
	\begin{proof}
		Fix $0<t_-<t_*<t_+<T$ and put $k=N-2-2a$.
		Lemma~\ref{lem:path-limit} gives
		$t_\varepsilon\in[t_-,t_+]$ for small $\varepsilon$.
		By Lemma~\ref{lem:normalization-cancellation},
		\eqref{eq:interaction}, and \eqref{eq:pure-bubble-max},
		there are constants $C_\nu,c_\nu>0$, independent of
		$\varepsilon$, such that
		\[
		\begin{aligned}
			l_\nu(\rho_1,\rho_2)
			&\leq H_\varepsilon(t_\varepsilon)\\
			&\leq m_\nu(\rho_1,\rho_2)+\Lambda_\nu
			+C_\nu\varepsilon^k-c_\nu\varepsilon^{k/2}
			+r_\nu(\varepsilon),
			\qquad
			\frac{r_\nu(\varepsilon)}{\varepsilon^{k/2}}\longrightarrow0.
		\end{aligned}
		\]
		Here $c_\nu=\nu c/p$, with $c$ from
		\eqref{eq:interaction}. Since $k>0$, we can choose
		$\varepsilon>0$ so that
		\[
		C_\nu\varepsilon^{k/2}\leq c_\nu/4,
		\qquad
		|r_\nu(\varepsilon)|\leq(c_\nu/4)\varepsilon^{k/2}.
		\]
		Consequently,
		\[
		0<l_\nu(\rho_1,\rho_2)
		\leq m_\nu(\rho_1,\rho_2)+\Lambda_\nu
		-\frac{c_\nu}{2}\varepsilon^{k/2}
		<m_\nu(\rho_1,\rho_2)+\Lambda_\nu.
		\]
		The first inequality follows from Lemma~\ref{lem:minimax}.
	\end{proof}
	
	\begin{proof}[Proof of Theorem~\ref{thm:subcritical}, second solution]
		
		Take the sequence from Lemma~\ref{lem:PS-second}.
		By \eqref{eq:upper-second},
		\[
		0<l_\nu(\rho_1,\rho_2)
		<m_\nu(\rho_1,\rho_2)+\Lambda_\nu.
		\]
		The mass monotonicity and scalar energy comparison in
		Section~\ref{sec:first} give the remaining hypotheses of
		Proposition~\ref{prop:compactness}(i).
		We apply that proposition to obtain a positive radial normalized
		solution $(u_-,v_-)$ with energy $l_\nu$.
		Both Lagrange multipliers are negative.
		By \eqref{eq:minimax}, $(u_-,v_-)$ is a radial critical point
		of mountain-pass type.
		Since $I_\nu(u_-,v_-)=l_\nu>0>m_\nu=I_\nu(u_+,v_+)$,
		the two solutions are distinct.
	\end{proof}
	
	\section{The mass-critical and mass-supercritical cases}\label{sec:high}
	We assume $q_c\leq q<p$. If $q=q_c$, we also impose
	\eqref{eq:critical-mass}.
	
	\begin{lemma}\label{lem:high-P-manifold}
		We have $\mathcal P^0(\rho_1,\rho_2)=\varnothing$.
		Moreover, $\mathcal P(\rho_1,\rho_2)$ is a
		$C^1$ submanifold of $X_{a,r}\times X_{a,r}$ of codimension $3$.
	\end{lemma}
	
	\begin{proof}
		For any $(u,v)\in\mathcal P(\rho_1,\rho_2)$, the identity
		$P_\nu(u,v)=0$ yields
		\[
		\begin{aligned}
			\Phi_{(u,v)}''(0)
			={}&-(q\delta_q-2)\delta_q
			\bigl(\mu_1\|u\|_{q,b}^q+\mu_2\|v\|_{q,b}^q\bigr)-(p-2)\nu
			\int_{\mathbb R^N}|x|^{-bp}
			|u|^\alpha|v|^\gamma\,dx.
		\end{aligned}
		\]
		If $q>q_c$, then $q\delta_q>2$, and hence
		$\Phi_{(u,v)}''(0)<0$.
		If $q=q_c$, then $q\delta_q=2$, and
		\eqref{eq:GN} and \eqref{eq:critical-mass} give
		\[
		\begin{aligned}
			\nu\int_{\mathbb R^N}|x|^{-bp}
			|u|^\alpha|v|^\gamma\,dx
			&=\|\nabla u\|_{2,a}^2+\|\nabla v\|_{2,a}^2
			-\frac2q\bigl(\mu_1\|u\|_{q,b}^q+\mu_2\|v\|_{q,b}^q\bigr)\\
			&\geq\left(1-\max_{i=1,2}
			\left\{\frac{2\mu_i}{q}C_{a,b,q}\rho_i^{q-2}\right\}\right)
			\bigl(\|\nabla u\|_{2,a}^2+\|\nabla v\|_{2,a}^2\bigr)>0.
		\end{aligned}
		\]
		Thus $\Phi_{(u,v)}''(0)<0$ in both cases, so
		$\mathcal P^0(\rho_1,\rho_2)=\varnothing$.
		We apply the surjectivity argument in Lemma~\ref{lem:P-manifold}
		to obtain the manifold assertion.
	\end{proof}
	
	\begin{lemma}\label{lem:high-fiber}
		If $(u,v)\in\mathcal T_r(\rho_1,\rho_2)$ satisfies
		\[
		\int_{\mathbb R^N}|x|^{-bp}|u|^\alpha|v|^\gamma\,dx>0,
		\]
		then $\Phi_{(u,v)}$ has exactly one critical point $t^-(u,v)$. Moreover, the following properties hold.
		\begin{enumerate}
			\item[(a)] $\mathcal P(\rho_1,\rho_2)=\mathcal P^-(\rho_1,\rho_2)$.
			
			\item[(b)] $t\star(u,v)\in\mathcal P(\rho_1,\rho_2)$
			if and only if $t=t^-(u,v)$.
			
			\item[(c)] $\Phi_{(u,v)}$ is strictly decreasing and strictly concave on $(t^-(u,v),+\infty)$, and
			\[
			\Phi_{(u,v)}\bigl(t^-(u,v)\bigr)
			=\max_{t\in\mathbb R}\Phi_{(u,v)}(t)>0.
			\]
			
			\item[(d)] The map $(u,v)\mapsto t^-(u,v)$ is
			$C^1$ on the open subset of $\mathcal T_r(\rho_1,\rho_2)$ defined by this positivity condition.
		\end{enumerate}
		We also have
		\begin{equation}\label{eq:high-fiber-level}
			0<M_\nu(\rho_1,\rho_2)
			=\inf_{\substack{(u,v)\in\mathcal T_r(\rho_1,\rho_2)\\
					\int_{\mathbb R^N}|x|^{-bp}|u|^\alpha|v|^\gamma\,dx>0}}
			\max_{t\in\mathbb R}I_\nu\bigl(t\star(u,v)\bigr)<\infty.
		\end{equation}
	\end{lemma}
	
	\begin{proof}
		Lemma~\ref{lem:high-P-manifold} gives
		$\Phi_{(u,v)}''(0)<0$ on $\mathcal P(\rho_1,\rho_2)$ and proves \textnormal{(a)}.
		Fix $(u,v)\in\mathcal T_r(\rho_1,\rho_2)$ as in the statement.
		By \eqref{eq:fiber},
		\[
		\begin{aligned}
			e^{-2t}\Phi_{(u,v)}'(t)
			={}&\|\nabla u\|_{2,a}^2+\|\nabla v\|_{2,a}^2-\delta_q e^{(q\delta_q-2)t}
			\bigl(\mu_1\|u\|_{q,b}^q+\mu_2\|v\|_{q,b}^q\bigr)\\
			&-\nu e^{(p-2)t}
			\int_{\mathbb R^N}|x|^{-bp}
			|u|^\alpha|v|^\gamma\,dx,
		\end{aligned}
		\]
		and
		\[
		\begin{aligned}
			\frac{d}{dt}
			\bigl(e^{-2t}\Phi_{(u,v)}'(t)\bigr)
			={}&-(q\delta_q-2)\delta_q e^{(q\delta_q-2)t}
			\bigl(\mu_1\|u\|_{q,b}^q+\mu_2\|v\|_{q,b}^q\bigr)\\
			&-(p-2)\nu e^{(p-2)t}
			\int_{\mathbb R^N}|x|^{-bp}
			|u|^\alpha|v|^\gamma\,dx<0.
		\end{aligned}
		\]
		By \eqref{eq:GN} and, when $q=q_c$, \eqref{eq:critical-mass},
		\[
		\lim_{t\to-\infty}e^{-2t}\Phi_{(u,v)}'(t)
		=\begin{cases}
			\|\nabla u\|_{2,a}^2+\|\nabla v\|_{2,a}^2>0,
			&q>q_c,\\[1mm]
			\|\nabla u\|_{2,a}^2+\|\nabla v\|_{2,a}^2
			-\frac2q\bigl(\mu_1\|u\|_{q,b}^q+\mu_2\|v\|_{q,b}^q\bigr)>0,
			&q=q_c,
		\end{cases}
		\]
		whereas
		\[
		\lim_{t\to+\infty}e^{-2t}\Phi_{(u,v)}'(t)=-\infty.
		\]
		Hence $\Phi_{(u,v)}'$ has exactly one zero $t^-(u,v)$.
		The identity $P_\nu(t\star(u,v))=\Phi_{(u,v)}'(t)$ proves
		\textnormal{(b)}. We also have
		\[
		\lim_{t\to-\infty}\Phi_{(u,v)}(t)=0,
		\qquad
		\lim_{t\to+\infty}\Phi_{(u,v)}(t)=-\infty,
		\]
		so $t^-(u,v)$ is the strict global maximizer and its energy is positive.
		For $t\geq t^-(u,v)$,
		\[
		\begin{aligned}
			\Phi_{(u,v)}''(t)
			={}&2\Phi_{(u,v)}'(t)
			-(q\delta_q-2)\delta_q e^{q\delta_qt}
			\bigl(\mu_1\|u\|_{q,b}^q+\mu_2\|v\|_{q,b}^q\bigr)\\
			&-(p-2)\nu e^{pt}
			\int_{\mathbb R^N}|x|^{-bp}
			|u|^\alpha|v|^\gamma\,dx<0,
		\end{aligned}
		\]
		which proves \textnormal{(c)}.
		Since $(t,u,v)\mapsto\Phi_{(u,v)}'(t)$ is $C^1$ and
		\[
		\Phi_{(u,v)}'\bigl(t^-(u,v)\bigr)=0,
		\qquad
		\Phi_{(u,v)}''\bigl(t^-(u,v)\bigr)<0,
		\]
		the implicit function theorem yields \textnormal{(d)}.
		
		For $(u,v)\in\mathcal T_r(\rho_1,\rho_2)$ with positive coupling integral,
		\textnormal{(b)} and \textnormal{(c)} give
		\[
		\max_{t\in\mathbb R}I_\nu\bigl(t\star(u,v)\bigr)
		=I_\nu\bigl(t^-(u,v)\star(u,v)\bigr)
		\geq M_\nu(\rho_1,\rho_2).
		\]
		Conversely, fix a nonzero, nonnegative, smooth radial function
		$\varphi\in C_c^\infty(\mathbb R^N)$. For any
		$(u,v)\in\mathcal P(\rho_1,\rho_2)$, define
		\[
		u_n=\frac{\rho_1(|u|+n^{-1}\varphi)}
		{\||u|+n^{-1}\varphi\|_{2,a}},
		\qquad
		v_n=\frac{\rho_2(|v|+n^{-1}\varphi)}
		{\||v|+n^{-1}\varphi\|_{2,a}}.
		\]
		Then $(u_n,v_n)\in\mathcal T_r(\rho_1,\rho_2)$ has
		positive coupling integral, and
		\[
		(u_n,v_n)\longrightarrow (|u|,|v|)
		\quad\text{in }X_{a,r}\times X_{a,r}.
		\]
		The fiber derivatives converge uniformly on bounded intervals.
		Since $\Phi'_{(|u|,|v|)}(0)=0$ and
		$\Phi''_{(|u|,|v|)}(0)<0$, we have
		$t^-(u_n,v_n)\to0$. Consequently,
		\[
		\max_{t\in\mathbb R} I_\nu(t\star(u_n,v_n))
		\longrightarrow I_\nu(u,v).
		\]
		We take the infimum over $\mathcal P(\rho_1,\rho_2)$
		to obtain the reverse inequality.
		
		On $\mathcal P(\rho_1,\rho_2)$, equations
		\eqref{eq:GN} and \eqref{eq:bestC} give
		\[
		\begin{aligned}
			1\leq{}&\delta_q C_{a,b,q}
			\max_{i=1,2}\bigl\{\mu_i\rho_i^{q(1-\delta_q)}\bigr\}
			\bigl(\|\nabla u\|_{2,a}^2+\|\nabla v\|_{2,a}^2\bigr)^{(q\delta_q-2)/2}\\
			&+\nu\bigl(S_{a,b}^{\alpha,\gamma}\bigr)^{-p/2}
			\bigl(\|\nabla u\|_{2,a}^2+\|\nabla v\|_{2,a}^2\bigr)^{(p-2)/2}.
		\end{aligned}
		\]
		If $q>q_c$, both exponents on the right are positive.
		If $q=q_c$, the first term is less than $1$ by \eqref{eq:critical-mass}.
		Therefore,
		\[
		\inf_{(u,v)\in\mathcal P(\rho_1,\rho_2)}
		\bigl(\|\nabla u\|_{2,a}^2+\|\nabla v\|_{2,a}^2\bigr)>0.
		\]
		If $q>q_c$, then on $\mathcal P(\rho_1,\rho_2)$,
		\[
		I_\nu(u,v)=I_\nu(u,v)-\frac1{q\delta_q}P_\nu(u,v)\geq\frac{q\delta_q-2}{2q\delta_q}
		\bigl(\|\nabla u\|_{2,a}^2+\|\nabla v\|_{2,a}^2\bigr).
		\]
		If $q=q_c$, then
		\[
		\begin{aligned}
			I_\nu(u,v)
			&=I_\nu(u,v)-\frac1{p}P_\nu(u,v)\\
			&\geq\frac dN
			\left(1-\max_{i=1,2}
			\left\{\frac{2\mu_i}{q}C_{a,b,q}\rho_i^{q-2}\right\}\right)
			\bigl(\|\nabla u\|_{2,a}^2+\|\nabla v\|_{2,a}^2\bigr).
		\end{aligned}
		\]
		Thus $M_\nu(\rho_1,\rho_2)>0$.
		Applying \textnormal{(c)} to a pair with positive coupling integral gives
		$M_\nu(\rho_1,\rho_2)<\infty$.
	\end{proof}
	
	\begin{lemma}\label{lem:high-PS}
		There exists a radial sequence satisfying \eqref{eq:PS} at the level $c=M_\nu(\rho_1,\rho_2)$.
		Moreover, for $0<\sigma_i\leq\rho_i$, we have
		$M_\nu(\rho_1,\rho_2)\leq M_\nu(\sigma_1,\sigma_2)$.
	\end{lemma}
	\begin{proof}
		By \eqref{eq:GN}, \eqref{eq:bestC}, and, in the mass-critical case,
		\eqref{eq:critical-mass}, we may choose $\ell>0$ sufficiently small that
		\[
		P_\nu(u,v)>0,
		\qquad I_\nu(u,v)<\frac12M_\nu(\rho_1,\rho_2)
		\]
		whenever
		$\|\nabla u\|_{2,a}^2+\|\nabla v\|_{2,a}^2\leq\ell$
		and $(u,v)\in\mathcal T_r(\rho_1,\rho_2)$. In the augmented space
		$X=\mathbb R\times\mathcal T_r(\rho_1,\rho_2)$ set
		\[
		\begin{aligned}
			\mathcal B_0&=\left\{(u,v)\in\mathcal T_r(\rho_1,\rho_2):
			\|\nabla u\|_{2,a}^2+\|\nabla v\|_{2,a}^2\leq\ell\right\},\\
			\mathcal B_1&=I_\nu^0,\\
			\Gamma_2&=\left\{\gamma\in C([0,1],X):
			\gamma(0)\in\{0\}\times\mathcal B_0,
			\ \gamma(1)\in\{0\}\times\mathcal B_1\right\}.
		\end{aligned}
		\]
		For a nonnegative pair with positive coupling integral,
		the gradient norms tend to zero along its fiber as $t\to-\infty$,
		and the energy tends to $-\infty$ as $t\to+\infty$.
		A finite fiber segment therefore joins $\mathcal B_0$ to
		$\mathcal B_1$, so $\Gamma_2\neq\emptyset$.
		
		Let $(u,v)\in\mathcal T_r(\rho_1,\rho_2)$ satisfy $I_\nu(u,v)\leq0$.
		If $q>q_c$, then $2<q\delta_q<p$, and hence
		\[
		\begin{aligned}
			I_\nu(u,v)-\frac{1}{q\delta_q}P_\nu(u,v)
			={}&\frac{q\delta_q-2}{2q\delta_q}
			\bigl(\|\nabla u\|_{2,a}^2+\|\nabla v\|_{2,a}^2\bigr)+\nu\left(\frac{1}{q\delta_q}-\frac{1}{p}\right)
			\int_{\mathbb R^N}|x|^{-bp}
			|u|^\alpha|v|^\gamma\,dx\\
			\geq{}&\frac{q\delta_q-2}{2q\delta_q}
			\bigl(\|\nabla u\|_{2,a}^2+\|\nabla v\|_{2,a}^2\bigr)>0.
		\end{aligned}
		\]
		Therefore,
		$
		P_\nu(u,v)<q\delta_q I_\nu(u,v)\leq0.
		$
		
		If $q=q_c$, then $q\delta_q=2$.
		By \eqref{eq:GN} and \eqref{eq:critical-mass}, we have
		\[
		\begin{aligned}
			I_\nu(u,v)-\frac{1}{p}P_\nu(u,v)
			={}&\frac dN
			\left[
			\|\nabla u\|_{2,a}^2+\|\nabla v\|_{2,a}^2
			-\frac2q\bigl(\mu_1\|u\|_{q,b}^q+\mu_2\|v\|_{q,b}^q\bigr)
			\right]\\
			\geq{}&\frac dN
			\left(
			1-\max_{i=1,2}
			\left\{\frac{2\mu_i}{q}C_{a,b,q}\rho_i^{q-2}\right\}
			\right)
			\bigl(\|\nabla u\|_{2,a}^2+\|\nabla v\|_{2,a}^2\bigr)>0.
		\end{aligned}
		\]
		It follows that
		$
		P_\nu(u,v)<pI_\nu(u,v)\leq0.
		$
		
		Thus, for any $\gamma=(\gamma_1,\gamma_2)\in\Gamma_2$,
		\[
		P_\nu\bigl(\gamma_1(0)\star\gamma_2(0)\bigr)>0,
		\qquad
		P_\nu\bigl(\gamma_1(1)\star\gamma_2(1)\bigr)<0.
		\]
		The projected path therefore meets $\mathcal P(\rho_1,\rho_2)$, and
		\[
		\max_{\tau\in[0,1]}\mathcal J(\gamma(\tau))
		\geq M_\nu(\rho_1,\rho_2).
		\]
		Conversely, by the approximation argument in Lemma~\ref{lem:high-fiber},
		we may choose a minimizing sequence on
		$\mathcal P(\rho_1,\rho_2)$ consisting of nonnegative pairs with positive coupling integral.
		We choose a finite segment of each fiber with endpoints in
		$\mathcal B_0$ and $\mathcal B_1$. Its maximum is the energy
		of the corresponding pair on $\mathcal P$. Hence
		\begin{equation}\label{eq:high-minimax}
			M_\nu(\rho_1,\rho_2)
			=\inf_{\gamma\in\Gamma_2}
			\max_{\tau\in[0,1]}\mathcal J(\gamma(\tau)).
		\end{equation}
		
		Let
		\[
		\mathcal F=\{\gamma([0,1]):\gamma\in\Gamma_2\},
		\qquad
		B=\bigl(\{0\}\times\mathcal B_0\bigr)
		\cup\bigl(\{0\}\times\mathcal B_1\bigr).
		\]
		The set $B$ is closed. The manifold $X$ is complete and connected
		by the proof of Lemma~\ref{lem:PS-second}.
		Homotopies fixing $B$ preserve the endpoints of every path in
		$\Gamma_2$. Thus $\mathcal F$ is homotopy-stable with extended
		boundary $B$. The choice of $\ell$ gives
		\[
		\sup_B\mathcal J\leq\tfrac12M_\nu(\rho_1,\rho_2)
		<M_\nu(\rho_1,\rho_2).
		\]
		We choose nonnegative pairs $(\xi_n,\zeta_n)$ with positive coupling integral.
		We also choose continuous functions $\theta_n:[0,1]\to\mathbb R$,
		with sufficiently negative initial values and sufficiently positive final values,
		such that
		\[
		\widehat\gamma_n(\tau)
		=\bigl(0,\gamma_{2,n}(\tau)\bigr)
		:=\bigl(0,\theta_n(\tau)\star(\xi_n,\zeta_n)\bigr)
		\in\Gamma_2
		\]
		and
		$\max_{\tau\in[0,1]}\mathcal J(\widehat\gamma_n(\tau))
		\to M_\nu(\rho_1,\rho_2)$. The compact sets
		$A_n=\widehat\gamma_n([0,1])$ have zero scaling coordinate and nonnegative
		function components. Lemma~\ref{lem:shadowing-minimax}, applied with
		the product metric, gives $(s_n,w_n,z_n)\in X$ such that
		\[
		\begin{gathered}
			\mathcal J(s_n,w_n,z_n)\to M_\nu(\rho_1,\rho_2),\qquad
			\partial_s\mathcal J(s_n,w_n,z_n)\to0,\\
			\|\partial_{(u,v)}\mathcal J(s_n,w_n,z_n)\|\to0,\qquad
			|s_n|+\operatorname{dist}_{X_a\times X_a}
			\bigl((w_n,z_n),\gamma_{2,n}([0,1])\bigr)\to0.
		\end{gathered}
		\]
		Set $(u_n,v_n)=s_n\star(w_n,z_n)$. Then
		\[
		I_\nu(u_n,v_n)\to M_\nu(\rho_1,\rho_2),\qquad
		P_\nu(u_n,v_n)=\partial_s\mathcal J(s_n,w_n,z_n)\to0.
		\]
		The energy estimates at the beginning of
		Proposition~\ref{prop:compactness} give boundedness.
		Equations \eqref{eq:PS-return-estimate} and
		\eqref{eq:PS-negative-parts} apply to these sequences and give
		\[
		\|d(I_\nu|_{\mathcal T_r})(u_n,v_n)\|\to0,
		\qquad \|u_n^-\|_{2,a}+\|v_n^-\|_{2,a}\to0.
		\]
		We recover the two multipliers by the projections in
		\eqref{eq:PS-multiplier-recovery}. Passing to a subsequence,
		the negative parts tend to zero almost everywhere.
		Thus \eqref{eq:PS} holds.
		
		Fix $0<\sigma_i\leq\rho_i$, $i=1,2$.
		By \eqref{eq:high-fiber-level}, for any $\varepsilon>0$, we may choose
		$(u,v)\in\mathcal P(\sigma_1,\sigma_2)$ such that
		\[
		\int_{\mathbb R^N}|x|^{-bp}|u|^\alpha|v|^\gamma\,dx>0,
		\qquad
		I_\nu(u,v)\leq M_\nu(\sigma_1,\sigma_2)+\frac{\varepsilon}{2}.
		\]
		The cutoff construction in the proof of Lemma~\ref{lem:local-level}
		gives a pair satisfying
		\[
		(u_\delta,v_\delta)\longrightarrow(u,v)
		\quad\text{in }X_{a,r}\times X_{a,r},\qquad
		\|u_\delta\|_{2,a}\leq\sigma_1,\quad
		\|v_\delta\|_{2,a}\leq\sigma_2.
		\]
		The fiber equation and the implicit function theorem give
		$t^-(u_\delta,v_\delta)\to0$.
		We fix $\delta>0$ small enough that
		\[
		\int_{\mathbb R^N}|x|^{-bp}
		|u_\delta|^\alpha|v_\delta|^\gamma\,dx>0,
		\qquad
		I_\nu\bigl(t^-(u_\delta,v_\delta)\star(u_\delta,v_\delta)\bigr)
		\leq I_\nu(u,v)+\frac{\varepsilon}{4}.
		\]
		For target masses $(\rho_1,\rho_2)$, the same construction gives
		distant radial functions $\psi_1,\psi_2$ with
		\[
		\|\psi_1\|_{2,a}^2=\rho_1^2-\|u_\delta\|_{2,a}^2,
		\qquad
		\|\psi_2\|_{2,a}^2=\rho_2^2-\|v_\delta\|_{2,a}^2.
		\]
		For $\tau\leq0$, their dilates remain disjoint from the truncated pair.
		Thus
		\[
		(\widetilde u_\tau,\widetilde v_\tau)
		:=(u_\delta+\tau\star\psi_1,\,
		v_\delta+\tau\star\psi_2)
		\in\mathcal T_r(\rho_1,\rho_2),
		\]
		and \eqref{eq:mass-padding-integrals} applies with
		$z_\delta=(u_\delta,v_\delta)$, $w=(\psi_1,\psi_2)$, and $s=\tau$.
		Let $t_\tau=t^-(\widetilde u_\tau,\widetilde v_\tau)$.
		From $P_\nu(t_\tau\star(\widetilde u_\tau,\widetilde v_\tau))=0$
		and \eqref{eq:mass-padding-integrals}, we obtain
		\[
		\begin{aligned}
			\nu e^{(p-2)t_\tau}
			\int_{\mathbb R^N}|x|^{-bp}
			|u_\delta|^\alpha|v_\delta|^\gamma\,dx
			&\leq
			\|\nabla\widetilde u_\tau\|_{2,a}^2
			+\|\nabla\widetilde v_\tau\|_{2,a}^2\\
			&=
			\|\nabla u_\delta\|_{2,a}^2+\|\nabla v_\delta\|_{2,a}^2
			+e^{2\tau}\bigl(\|\nabla\psi_1\|_{2,a}^2
			+\|\nabla\psi_2\|_{2,a}^2\bigr).
		\end{aligned}
		\]
		The core integral is positive and $p>2$. Hence
		\[
		\sup_{\tau\leq0}t_\tau<+\infty,\qquad
		t_\tau+\tau\longrightarrow-\infty
		\quad\text{as }\tau\to-\infty.
		\]
		We may therefore choose $\tau<0$ sufficiently negative that
		\[
		I_\nu\bigl((t_\tau+\tau)\star(\psi_1,\psi_2)\bigr)
		\leq\frac{\varepsilon}{4}.
		\]
		By \eqref{eq:mass-padding-integrals} and the fiber maximum property,
		\[
		\begin{aligned}
			M_\nu(\rho_1,\rho_2)
			&\leq I_\nu\bigl(t_\tau\star
			(\widetilde u_\tau,\widetilde v_\tau)\bigr)\\
			&=I_\nu\bigl(t_\tau\star(u_\delta,v_\delta)\bigr)
			+I_\nu\bigl((t_\tau+\tau)\star(\psi_1,\psi_2)\bigr)\\
			&\leq I_\nu\bigl(t^-(u_\delta,v_\delta)\star
			(u_\delta,v_\delta)\bigr)+\frac{\varepsilon}{4}\\
			&\leq I_\nu(u,v)+\frac{\varepsilon}{2}\\
			&\leq M_\nu(\sigma_1,\sigma_2)+\varepsilon.
		\end{aligned}
		\]
		Letting $\varepsilon\to0^+$ yields
		$M_\nu(\rho_1,\rho_2)\leq M_\nu(\sigma_1,\sigma_2)$.
	\end{proof}
	
	For related truncation estimates in the weighted scalar problem,
	see \cite{GoelRai2026}.
	
	\begin{lemma}\label{lem:high-upper}
		If $q=q_c$ and \eqref{eq:critical-mass} and
		\eqref{eq:bubble-critical-condition} hold, or if
		$q_c<q<p$ and \eqref{eq:bubble-super-condition} holds, then
		\begin{equation*}
			0<M_\nu(\rho_1,\rho_2)<\Lambda_\nu.
		\end{equation*}
	\end{lemma}
	
	\begin{proof}
		We fix all parameters, including $\nu>0$.
		All constants below are independent of $\varepsilon$.
		By Lemma~\ref{lem:high-fiber}, $M_\nu(\rho_1,\rho_2)>0$.
		We choose $c>0$ with
		$\sqrt\alpha c\leq\rho_1$ and $\sqrt\gamma c\leq\rho_2$, and put
		\[
		u_\varepsilon
		=\frac{\sqrt\alpha c\eta_\varepsilon}{\|\eta_\varepsilon\|_{2,a}},
		\qquad
		v_\varepsilon
		=\frac{\sqrt\gamma c\eta_\varepsilon}{\|\eta_\varepsilon\|_{2,a}},
		\qquad
		t_\varepsilon=t^-(u_\varepsilon,v_\varepsilon).
		\]
		Then $(u_\varepsilon,v_\varepsilon)
		\in\mathcal T_r(\sqrt\alpha c,\sqrt\gamma c)$, and
		\[
		\int_{\mathbb R^N}|x|^{-bp}
		u_\varepsilon^\alpha v_\varepsilon^\gamma\,dx
		=\frac{\alpha^{\alpha/2}\gamma^{\gamma/2}c^{p}}
		{\|\eta_\varepsilon\|_{2,a}^{p}}
		\|\eta_\varepsilon\|_{p,b}^{p}>0.
		\]
		The mass monotonicity in Lemma~\ref{lem:high-PS}, together with
		\eqref{eq:high-fiber-level}, yields
		\[
		\begin{aligned}
			M_\nu(\rho_1,\rho_2)
			&\leq M_\nu(\sqrt\alpha c,\sqrt\gamma c)
			\leq I_\nu\bigl(t_\varepsilon\star(u_\varepsilon,v_\varepsilon)\bigr)\\
			&\leq\max_{s>0}\left\{
			\frac{p}2s^2\|\nabla\eta_\varepsilon\|_{2,a}^2
			-\frac{\nu\alpha^{\alpha/2}\gamma^{\gamma/2}}{p}
			s^{p}\|\eta_\varepsilon\|_{p,b}^{p}
			\right\}-\frac{(\mu_1\alpha^{q/2}+\mu_2\gamma^{q/2})c^q}{q}
			\frac{e^{q\delta_qt_\varepsilon}\|\eta_\varepsilon\|_{q,b}^q}
			{\|\eta_\varepsilon\|_{2,a}^q}\\
			&=\Lambda_\nu+O(\varepsilon^{N-2-2a})
			-\frac{(\mu_1\alpha^{q/2}+\mu_2\gamma^{q/2})c^q}{q}
			\frac{e^{q\delta_qt_\varepsilon}\|\eta_\varepsilon\|_{q,b}^q}
			{\|\eta_\varepsilon\|_{2,a}^q},
		\end{aligned}
		\]
		where the last step uses \eqref{eq:pure-bubble-max}.
		
		We claim that
		$e^{t_\varepsilon}\geq C_0\|\eta_\varepsilon\|_{2,a}$,
		where $C_0>0$ is independent of $\varepsilon$.
		If $q=q_c$, then
		$P_\nu(t_\varepsilon\star(u_\varepsilon,v_\varepsilon))=0$,
		\eqref{eq:GN}, and \eqref{eq:critical-mass} give
		\[
		\begin{aligned}
			e^{(p-2)t_\varepsilon}
			&=\frac{\|\nabla u_\varepsilon\|_{2,a}^2
				+\|\nabla v_\varepsilon\|_{2,a}^2
				-\frac2q(\mu_1\|u_\varepsilon\|_{q,b}^q
				+\mu_2\|v_\varepsilon\|_{q,b}^q)}
			{\nu\displaystyle\int_{\mathbb R^N}|x|^{-bp}
				u_\varepsilon^\alpha v_\varepsilon^\gamma\,dx}\\
			&\geq\left(1-\max_{i=1,2}
			\left\{\frac{2\mu_i}{q}C_{a,b,q}\rho_i^{q-2}\right\}\right)
			\frac{p\|\nabla\eta_\varepsilon\|_{2,a}^2
				\|\eta_\varepsilon\|_{2,a}^{p-2}}
			{\nu\alpha^{\alpha/2}\gamma^{\gamma/2}c^{p-2}
				\|\eta_\varepsilon\|_{p,b}^{p}}.
		\end{aligned}
		\]
		We obtain the lower bound from \eqref{eq:bubble-estimates}.
		
		If $q>q_c$, then $q\delta_q>2$.
		The definitions of $u_\varepsilon$ and $v_\varepsilon$,
		the scaling formulas \eqref{eq:scaling-norms}, and
		$P_\nu\bigl(t_\varepsilon\star
		(u_\varepsilon,v_\varepsilon)\bigr)=0$ yield
		\[
		\begin{aligned}
			\frac{pc^2e^{2t_\varepsilon}}
			{\|\eta_\varepsilon\|_{2,a}^2}
			\|\nabla\eta_\varepsilon\|_{2,a}^2
			={}\delta_q(\mu_1\alpha^{q/2}+\mu_2\gamma^{q/2})
			\frac{c^qe^{q\delta_qt_\varepsilon}}
			{\|\eta_\varepsilon\|_{2,a}^q}
			\|\eta_\varepsilon\|_{q,b}^q+\nu\alpha^{\alpha/2}\gamma^{\gamma/2}
			\frac{c^{p}e^{pt_\varepsilon}}
			{\|\eta_\varepsilon\|_{2,a}^{p}}
			\|\eta_\varepsilon\|_{p,b}^{p}.
		\end{aligned}
		\]
		Since the first term on the right-hand side is nonnegative,
		\[
		\left(\frac{ce^{t_\varepsilon}}
		{\|\eta_\varepsilon\|_{2,a}}\right)^{p-2}
		\leq
		\frac{p\|\nabla\eta_\varepsilon\|_{2,a}^2}
		{\nu\alpha^{\alpha/2}\gamma^{\gamma/2}
			\|\eta_\varepsilon\|_{p,b}^{p}}.
		\]
		By \eqref{eq:bubble-estimates},
		\[
		\|\nabla\eta_\varepsilon\|_{2,a}^2
		\longrightarrow S(a,b)^{N/(2d)},
		\qquad
		\|\eta_\varepsilon\|_{p,b}^{p}
		\longrightarrow S(a,b)^{N/(2d)}>0.
		\]
		Since $p>2$, we obtain
		\[
		0<\frac{ce^{t_\varepsilon}}{\|\eta_\varepsilon\|_{2,a}}\leq C
		\]
		for all sufficiently small $\varepsilon>0$.
		
		We divide the Pohozaev identity by
		$c^2e^{2t_\varepsilon}/\|\eta_\varepsilon\|_{2,a}^2$ and write it as
		\[
		\begin{aligned}
			p\|\nabla\eta_\varepsilon\|_{2,a}^2
			={}&\delta_q(\mu_1\alpha^{q/2}+\mu_2\gamma^{q/2})
			c^{q(1-\delta_q)}
			\frac{\|\eta_\varepsilon\|_{q,b}^q}
			{\|\eta_\varepsilon\|_{2,a}^{q(1-\delta_q)}}
			\left(\frac{ce^{t_\varepsilon}}{\|\eta_\varepsilon\|_{2,a}}
			\right)^{q\delta_q-2}\\
			&+\nu\alpha^{\alpha/2}\gamma^{\gamma/2}
			\|\eta_\varepsilon\|_{p,b}^{p}
			\left(\frac{ce^{t_\varepsilon}}{\|\eta_\varepsilon\|_{2,a}}
			\right)^{p-2}.
		\end{aligned}
		\]
		By \eqref{eq:bubble-estimates}, \eqref{eq:bubble-low},
		$q\delta_q>2$, and $0<\delta_q<1$, we have
		\[
		\frac{\|\eta_\varepsilon\|_{q,b}^q}
		{\|\eta_\varepsilon\|_{2,a}^{q(1-\delta_q)}}\longrightarrow0.
		\]
		Indeed, when $k<2$ the quotient contains either the positive power
		$\varepsilon^{kq\delta_q/2}$ (up to one logarithm) or the positive power
		$\varepsilon^{q(1-\delta_q)(2-k)/2}$; when $k=2$, necessarily
		$q> N/(b+2)$ and the quotient is
		$|\log\varepsilon|^{-q(1-\delta_q)/2}$.
		Thus the first term on the right-hand side tends to zero, whereas the left-hand side tends to
		$pS(a,b)^{N/(2d)}>0$.
		Together with the preceding upper bound, this implies
		\[
		0<C_1\leq
		\frac{ce^{t_\varepsilon}}{\|\eta_\varepsilon\|_{2,a}}
		\leq C_2.
		\]
		Therefore, in both the mass-critical and mass-supercritical cases,
		\[
		M_\nu(\rho_1,\rho_2)
		\leq\Lambda_\nu+O(\varepsilon^{N-2-2a})
		-C\frac{\|\eta_\varepsilon\|_{q,b}^q}
		{\|\eta_\varepsilon\|_{2,a}^{q(1-\delta_q)}},
		\qquad C>0.
		\]
		
		Put $k=N-2-2a\in(0,2]$.
		If $q=q_c$, condition \eqref{eq:bubble-critical-condition}
		is equivalent to $q\geq N/(b+k)$. If $q>q_c$, condition
		\eqref{eq:bubble-super-condition} reads
		\[
		\frac{q(1-\delta_q)(2-k)}2<k.
		\]
		The identity
		\begin{equation}\label{eq:exponent-identity}
			\frac{q(1-\delta_q)(2-k)}2-\frac{kq\delta_q}{2}
			=N-q(b+k)
		\end{equation}
		shows, in the supercritical case, that $q>N/(b+k)$.
		
		By \eqref{eq:bubble-estimates} and \eqref{eq:bubble-low},
		\begin{equation*}
			\frac{\|\eta_\varepsilon\|_{q,b}^q}
			{\|\eta_\varepsilon\|_{2,a}^{q(1-\delta_q)}}
			\asymp
			\begin{cases}
				\varepsilon^k|\log\varepsilon|,
				&0<k<2,\ q=q_c=N/(b+k),\\
				\varepsilon^{q(1-\delta_q)(2-k)/2},
				&0<k<2,\ q>N/(b+k),\\
				|\log\varepsilon|^{-q(1-\delta_q)/2},
				&k=2.
			\end{cases}
		\end{equation*}
		In the second line the exponent is strictly smaller than $k$: for $q=q_c$ this follows from
		\eqref{eq:exponent-identity} and $q>N/(b+k)$, while for $q>q_c$ it is exactly
		\eqref{eq:bubble-super-condition}. For the first and third lines,
		respectively, the ratios of $\varepsilon^k$ to the displayed
		terms are $|\log\varepsilon|^{-1}$ and
		$\varepsilon^2|\log\varepsilon|^{q(1-\delta_q)/2}$,
		which tend to zero. Hence
		\[
		\varepsilon^k
		=o\left(
		\frac{\|\eta_\varepsilon\|_{q,b}^q}
		{\|\eta_\varepsilon\|_{2,a}^{q(1-\delta_q)}}
		\right).
		\]
		The energy bound therefore gives
		$M_\nu(\rho_1,\rho_2)<\Lambda_\nu$.
	\end{proof}
	
	For related scalar-level comparisons in critical mixed systems,
	see \cite{LiLiuZou2024}.
	
	\begin{lemma}\label{lem:high-scalar}
		Let $q_c<q<p$. For $i=1,2$ and every $\rho>0$,
		\begin{equation}\label{eq:scalar-lower}
			\mathfrak e_i(\rho)=L_i(\rho)>0.
		\end{equation}
		The infimum is attained by a positive radial scalar solution.
		Consequently, under \eqref{eq:scalar-comparison-condition} and the
		assumptions of Lemma~\ref{lem:high-upper},
		\[
		M_\nu(\rho_1,\rho_2)
		<\min\{\mathfrak e_1(\rho_1),\mathfrak e_2(\rho_2)\}.
		\]
	\end{lemma}
	\begin{proof}
		We fix $i\in\{1,2\}$ and $\rho>0$, and put $Q=q\delta_q>2$.
		For any $w\in S_a(\rho)$, its scalar fiber has a unique maximum at
		\[
		t=\frac1{Q-2}\log
		\frac{\|\nabla w\|_{2,a}^2}{\mu_i\delta_q\|w\|_{q,b}^q}.
		\]
		We replace $w$ by its maximizing dilation. Then
		\[
		\|\nabla w\|_{2,a}^2=\mu_i\delta_q\|w\|_{q,b}^q
		\leq\mu_i\delta_q C_{a,b,q}
		\|\nabla w\|_{2,a}^{Q}\rho^{q-Q}.
		\]
		Since its gradient norm is nonzero,
		\[
		\|\nabla w\|_{2,a}^2
		\geq(\mu_i\delta_q C_{a,b,q})^{-2/(Q-2)}
		\rho^{-2(q-Q)/(Q-2)}.
		\]
		On the same scalar constraint,
		\[
		E_i(w)=\frac{Q-2}{2Q}\|\nabla w\|_{2,a}^2.
		\]
		We take the infimum over all scalar fiber maxima to obtain
		$\mathfrak e_i(\rho)\geq L_i(\rho)$.
		
		Let $W$ be the optimizer in Lemma~\ref{lem:GN-attainment}. Set
		\[
		t_i=\frac1{Q-2}\log
		\frac{\rho^{2-q}}{\mu_i\delta_q C_{a,b,q}},
		\qquad w_i=t_i\star(\rho W).
		\]
		Then $w_i\in S_a(\rho)$ and
		\[
		\begin{aligned}
			\|\nabla w_i\|_{2,a}^2
			&=\mu_i\delta_q\|w_i\|_{q,b}^q\\
			&=(\mu_i\delta_q C_{a,b,q})^{-2/(Q-2)}
			\rho^{-2(q-Q)/(Q-2)}.
		\end{aligned}
		\]
		The equality case of \eqref{eq:GN} is preserved by multiplication
		and mass-preserving dilation. Thus
		\[
		\max_tE_i(t\star w_i)=E_i(w_i)=L_i(\rho),
		\]
		which proves \eqref{eq:scalar-lower} and attainment.
		
		We differentiate the GN quotient at $w_i$.
		Put $A_i=\|\nabla w_i\|_{2,a}^2$ and
		$B_i=\|w_i\|_{q,b}^q$. For every $\varphi\in X_a$,
		\[
		\frac{q}{B_i}\int |x|^{-bq}w_i^{q-1}\varphi\,dx
		-\frac{Q}{A_i}\int |x|^{-2a}\nabla w_i\cdot\nabla\varphi\,dx
		-\frac{q-Q}{\rho^2}\int |x|^{-2a}w_i\varphi\,dx=0.
		\]
		Since $A_i=\mu_i\delta_q B_i$, this is the weak equation
		\[
		-\operatorname{div}(|x|^{-2a}\nabla w_i)
		=\lambda_i^{\rm sc}|x|^{-2a}w_i
		+\mu_i|x|^{-bq}w_i^{q-1},
		\qquad
		\lambda_i^{\rm sc}=-\frac{(1-\delta_q)A_i}{\delta_q\rho^2}<0.
		\]
		The function $w_i$ is nonnegative and nonzero. On every annulus,
		its radial $H^1$ profile is bounded. The equation gives local elliptic
		regularity there. The strong maximum principle applied to
		$-\operatorname{div}(|x|^{-2a}\nabla\cdot)
		-\lambda_i^{\rm sc}|x|^{-2a}$ yields $w_i>0$ away from zero.
		
		Finally, Lemma~\ref{lem:high-upper} and
		\eqref{eq:scalar-comparison-condition} give
		\[
		M_\nu(\rho_1,\rho_2)<\Lambda_\nu
		\leq\min_{i=1,2}L_i(\rho_i)
		=\min_{i=1,2}\mathfrak e_i(\rho_i).
		\]
	\end{proof}
	
	\begin{proof}[Proof of Theorems~\ref{thm:critical} and \ref{thm:supercritical}]
		
		We take the sequence
		$\{(u_n,v_n)\}\subset\mathcal T_r(\rho_1,\rho_2)$
		from Lemma~\ref{lem:high-PS}. It satisfies
		\eqref{eq:PS} at the level $c=M_\nu(\rho_1,\rho_2)$.
		Lemma~\ref{lem:high-upper} yields $0<c<\Lambda_\nu$.
		If $q=q_c$, Proposition~\ref{prop:compactness}(ii) applies.
		If $q_c<q<p$, Lemma~\ref{lem:high-scalar} further gives
		$c<\min\{\mathfrak e_1(\rho_1),\mathfrak e_2(\rho_2)\}$,
		so Proposition~\ref{prop:compactness}(iii) applies.
		After passing to a subsequence, we obtain strong convergence of
		$(u_n,v_n)$
		in $X_{a,r}\times X_{a,r}$ to a positive radial normalized
		solution $(u,v)$ of \eqref{eq:main}, with
		\[
		\lambda_1,\lambda_2<0,
		\qquad I_\nu(u,v)=M_\nu(\rho_1,\rho_2).
		\]
		
		By \eqref{eq:high-minimax}, $(u,v)$ is a mountain-pass critical point under the radial mass
		constraints. By the Pohozaev identity, every radial normalized
		solution with these masses belongs to $\mathcal P(\rho_1,\rho_2)$.
		Its energy is at least
		$M_\nu(\rho_1,\rho_2)=I_\nu(u,v)$.
		Thus $(u,v)$ is a radial normalized ground state.
	\end{proof}
	
	\appendix
	
	\section{A minimax principle}\label{sec:minimax-appendix}
	
	For the general minimax principle, see Ghoussoub~\cite{Ghoussoub1993}.
	
	\begin{lemma}\label{lem:shadowing-minimax}
		Let $\mathfrak X$ be a complete, connected $C^2$ Riemannian
		Hilbert manifold, and let
		$\mathfrak J\in C^1(\mathfrak X,\mathbb R)$.
		Let $\mathcal G$ be a homotopy-stable family of compact
		subsets of $\mathfrak X$ with closed extended boundary $B$,
		and set
		\[
		c:=\inf_{A\in\mathcal G}\max_{x\in A}\mathfrak J(x)
		\in\mathbb R.
		\]
		Assume $\sup_B\mathfrak J<c$.
		Then, for every sequence $\{A_n\}\subset\mathcal G$ with
		$\max_{A_n}\mathfrak J\to c$, there exists a sequence
		$\{x_n\}\subset\mathfrak X$ such that
		\[
		\mathfrak J(x_n)\to c,
		\qquad
		\|d\mathfrak J(x_n)\|\to0,
		\qquad
		\operatorname{dist}_{\mathfrak X}(x_n,A_n)\to0.
		\]
	\end{lemma}
	
	\begin{proof}
		We put $a_n=\max_{A_n}\mathfrak J$ and choose
		$\varepsilon_n=(a_n-c+1/n)^{1/2}$. Then
		$\varepsilon_n\to0$ and $a_n\leq c+\varepsilon_n^2$.
		We claim that, for all sufficiently large $n$, there is
		$x_n\in\mathfrak X$ such that
		\[
		\operatorname{dist}(x_n,A_n)\leq8\varepsilon_n,
		\quad |\mathfrak J(x_n)-c|\leq2\varepsilon_n^2,
		\quad \|d\mathfrak J(x_n)\|\leq\varepsilon_n.
		\]
		Suppose otherwise. For such an $n$, put $\varepsilon=\varepsilon_n$.
		On the set
		\[
		K=\{x:\operatorname{dist}(x,A_n)\leq8\varepsilon,
		\ |\mathfrak J(x)-c|\leq2\varepsilon^2\}
		\]
		we then have $\|d\mathfrak J(x)\|>\varepsilon$.
		There is a locally Lipschitz vector field $V$ near $K$ such that
		\[
		\|V(x)\|\leq1,\qquad
		d\mathfrak J(x)[V(x)]\geq\varepsilon/2.
		\]
		At each point of $K$, we choose a unit direction on which
		$d\mathfrak J$ exceeds $3\varepsilon/4$.
		We extend it in a coordinate chart and divide by its Riemannian norm.
		By continuity, $d\mathfrak J[V]\geq\varepsilon/2$ in a smaller
		neighborhood. We combine these fields with a locally finite
		partition of unity. Convex combinations preserve both bounds.
		
		We choose a locally Lipschitz function $0\leq\chi\leq1$ which
		equals one when
		\[
		\operatorname{dist}(x,A_n)\leq4\varepsilon,
		\qquad |\mathfrak J(x)-c|\leq\varepsilon^2,
		\]
		and vanishes when either
		$\operatorname{dist}(x,A_n)\geq8\varepsilon$ or
		$|\mathfrak J(x)-c|\geq2\varepsilon^2$.
		Since $\operatorname{supp}\chi\subset K$ and $V$ is defined near $K$,
		we extend $\chi V$ by zero outside that neighborhood.
		The extension is locally Lipschitz. Let $\eta(t,x)$ solve
		\[
		\partial_t\eta(t,x)=-\chi(\eta(t,x))V(\eta(t,x)),
		\qquad \eta(0,x)=x.
		\]
		The speed is at most one. If the maximal forward time were finite,
		the trajectory would be Cauchy at that time. Completeness would give
		a limit from which the local flow could continue.
		Thus $\eta(t,x)$ exists for $0\leq t\leq4\varepsilon$.
		Along the flow,
		\[
		\frac{d}{dt}\mathfrak J(\eta(t,x))
		=-\chi(\eta(t,x))
		d\mathfrak J(\eta(t,x))[V(\eta(t,x))]\leq0.
		\]
		We fix $x\in A_n$. For $0\leq t\leq4\varepsilon$, the trajectory
		stays within distance $4\varepsilon$ of $A_n$.
		While its energy is at least $c-\varepsilon^2$, the energy lies in
		$[c-\varepsilon^2,c+\varepsilon^2]$. Hence $\chi=1$ and
		$\frac{d}{dt}\mathfrak J(\eta(t,x))\leq-\varepsilon/2$.
		Therefore
		\[
		\mathfrak J(\eta(4\varepsilon,x))\leq c-\varepsilon^2
		\qquad(x\in A_n).
		\]
		For large $n$, $\sup_B\mathfrak J<c-2\varepsilon_n^2$.
		Thus the flow fixes $B$. Homotopy stability gives
		$\eta(4\varepsilon,A_n)\in\mathcal G$, contradicting
		\[
		c\leq\max_{\eta(4\varepsilon,A_n)}\mathfrak J
		\leq c-\varepsilon^2.
		\]
		This contradiction proves the claim. The three bounds give the conclusion
		as $n\to\infty$.
	\end{proof}
	
	\medskip
	
	\noindent{\bf Acknowledgements}
	
	This work has been supported by the Fundamental Research Funds for
	the Central Universities under Grant No. SWU-KF26002.
	
	\noindent{\bf Data availability statement}
	
	No datasets were generated or analysed during the present study.
	
	\noindent{\bf Conflict of interest}
	
	The authors declare that they have no conflicts of interest.


\begin{thebibliography}{99}
		
		\bibitem{AbdellaouiFelliPeral2005}
		B. Abdellaoui, V. Felli and I. Peral,
		A remark on perturbed elliptic equations of
		Caffarelli--Kohn--Nirenberg type,
		\emph{Revista Matem\'atica Complutense}
		\textbf{18} (2005),   339--351.
		
		\bibitem{BartschJeanjean2018}
		T. Bartsch and L. Jeanjean,
		Normalized solutions for nonlinear Schr\"odinger systems,
		\emph{Proceedings of the Royal Society of Edinburgh:
			Section A Mathematics}
		\textbf{148} (2018), 225--242.
		
		\bibitem{BartschJeanjeanSoave2016}
		T. Bartsch, L. Jeanjean and N. Soave,
		Normalized solutions for a system of coupled cubic
		Schr\"odinger equations on $\mathbb R^3$,
		\emph{Journal de Math\'ematiques Pures et Appliqu\'ees}
		\textbf{106} (2016), 583--614.
		
		\bibitem{BartschLiZou2023}
		T. Bartsch, H. Li and W. Zou,
		Existence and asymptotic behavior of normalized ground states
		for Sobolev critical Schr\"odinger systems,
		\emph{Calculus of Variations and Partial Differential Equations}
		\textbf{62} (2023), 9.
		
		
		\bibitem{BartschSoave2017}
		T. Bartsch and N. Soave,
		A natural constraint approach to normalized solutions of
		nonlinear Schr\"odinger equations and systems,
		\emph{Journal of Functional Analysis}
		\textbf{272} (2017), 4998--5037.
		
		\bibitem{BelmonteBeitiaPerezGarciaTorres2009}
		J. Belmonte-Beitia, V. M. P\'erez-Garc\'ia and P. J. Torres,
		Solitary waves for linearly coupled nonlinear
		Schr\"odinger equations with inhomogeneous coefficients,
		\emph{Journal of Nonlinear Science}
		\textbf{19} (2009), 437--451.
		
		\bibitem{CKN1984}
		L. Caffarelli, R. Kohn and L. Nirenberg,
		First order interpolation inequalities with weights,
		\emph{Compositio Mathematica}
		\textbf{53} (1984), 259--275.
		
		\bibitem{CarreteroGonzalez2008}
		R. Carretero-Gonz\'alez, D. J. Frantzeskakis and P. G. Kevrekidis,
		Nonlinear waves in Bose--Einstein condensates:
		physical relevance and mathematical techniques,
		\emph{Nonlinearity}
		\textbf{21} (2008), R139--R202.
		
		\bibitem{CatrinaWang2001}
		F. Catrina and Z.-Q. Wang,
		On the Caffarelli--Kohn--Nirenberg inequalities:
		sharp constants, existence (and nonexistence),
		and symmetry of extremal functions,
		\emph{Communications on Pure and Applied Mathematics}
		\textbf{54} (2001), 229--258.
		
		\bibitem{CatrinaWang2001BoundStates}
		F. Catrina and Z.-Q. Wang,
		Positive bound states having prescribed symmetry for a class
		of nonlinear elliptic equations in $\mathbb R^N$,
		\emph{Annales de l'Institut Henri Poincar\'e C,
			Analyse non lin\'eaire}
		\textbf{18} (2001), 157--178.
		
		
		\bibitem{CazenaveLions1982}
		T. Cazenave and P.-L. Lions,
		Orbital stability of standing waves for some
		nonlinear Schr\"odinger equations,
		\emph{Communications in Mathematical Physics}
		\textbf{85} (1982), 549--561.
		
		
		\bibitem{ChouChu1993}
		K. S. Chou and C. W. Chu,
		On the best constant for a weighted Sobolev--Hardy inequality,
		\emph{Journal of the London Mathematical Society} (2)
		\textbf{48} (1993), 137--151.
		
		\bibitem{DengZhaoSynchronized}
		S. Deng and Y. Zhao,
		Synchronized normalized solutions for a critical
		Caffarelli--Kohn--Nirenberg system,
		Preprint, arXiv:2611.22319v1 (2026).
		
		\bibitem{FelliSchneider2003}
		V. Felli and M. Schneider,
		Perturbation results of critical elliptic equations of
		Caffarelli--Kohn--Nirenberg type,
		\emph{Journal of Differential Equations}
		\textbf{191} (2003), 121--142.
		
		\bibitem{FelliSchneider2005}
		V. Felli and M. Schneider,
		Compactness and existence results for degenerate
		critical elliptic equations,
		\emph{Communications in Contemporary Mathematics}
		\textbf{7} (2005), 37--73.
		
		\bibitem{Ghoussoub1993}
		N. Ghoussoub,
		\emph{Duality and Perturbation Methods in Critical Point Theory},
		Cambridge Tracts in Mathematics, vol.~107,
		Cambridge University Press, Cambridge, 1993.
		
		\bibitem{GouJeanjean2018}
		T. Gou and L. Jeanjean,
		Multiple positive normalized solutions for
		nonlinear Schr\"odinger systems,
		\emph{Nonlinearity}
		\textbf{31} (2018), 2319--2345.
		
		
		\bibitem{GuoHeShuaiZhong2026}
		Q. Guo, Q. He, W. Shuai and X. Zhong,
		Multiple positive solutions with prescribed masses for a coupled
		Schr\"odinger system: mass mixed and Sobolev critical coupled case,
		\emph{Selecta Mathematica (New Series)}
		\textbf{32} (2026), 75.
		
		
		\bibitem{Horiuchi1997}
		T. Horiuchi,
		Best constant in weighted Sobolev inequality with weights
		being powers of distance from the origin,
		\emph{Journal of Inequalities and Applications}
		\textbf{1} (1997), 275--292.
		
		\bibitem{Ikoma2014}
		N. Ikoma,
		Compactness of minimizing sequences in nonlinear
		Schr\"odinger systems under multiconstraint conditions,
		\emph{Advanced Nonlinear Studies}
		\textbf{14} (2014), 115--136.
		
		\bibitem{Jeanjean1997}
		L. Jeanjean,
		Existence of solutions with prescribed norm
		for semilinear elliptic equations,
		\emph{Nonlinear Analysis: Theory, Methods \& Applications}
		\textbf{28} (1997), 1633--1659.
		
		\bibitem{JeanjeanLe2022}
		L. Jeanjean and T. T. Le,
		Multiple normalized solutions for a Sobolev critical
		Schr\"odinger equation,
		\emph{Mathematische Annalen}
		\textbf{384} (2022), 101--134.
		
		\bibitem{JeanjeanZhangZhong2024}
		L. Jeanjean, J. Zhang and X. Zhong,
		Normalized ground states for a coupled
		Schr\"odinger system: mass super-critical case,
		\emph{Nonlinear Differential Equations and Applications NoDEA}
		\textbf{31} (2024), 85.
		
		\bibitem{LiLiuZou2024}
		H. Li, T. Liu and W. Zou,
		Normalized solutions for a class of Sobolev critical
		Schr\"odinger systems,
		\emph{Journal of Differential Equations}
		\textbf{450} (2026), 113719.
		
		\bibitem{LiZou2021}
		H. Li and W. Zou,
		Normalized ground states for semilinear elliptic systems
		with critical and subcritical nonlinearities,
		\emph{Journal of Fixed Point Theory and Applications}
		\textbf{23} (2021), 43.
		
		\bibitem{Lions1985}
		P.-L. Lions,
		The concentration-compactness principle in the calculus
		of variations. The limit case, Part~2,
		\emph{Revista Matem\'atica Iberoamericana}
		\textbf{1} (1985), 45--121.
		
		\bibitem{MederskiSchino2022}
		J. Mederski and J. Schino,
		Least energy solutions to a cooperative system of
		Schr\"odinger equations with prescribed $L^2$-bounds:
		at least $L^2$-critical growth,
		\emph{Calculus of Variations and Partial Differential Equations}
		\textbf{61} (2022), 10.
		
		\bibitem{MengHeWinkert2025}
		Y. Meng, X. He and P. Winkert,
		Normalized solutions to Schr\"odinger systems
		with critical nonlinearities,
		\emph{Nonlinear Analysis}
		\textbf{260} (2025), 113845.
		
		\bibitem{Palais1979}
		R. S. Palais,
		The principle of symmetric criticality,
		\emph{Communications in Mathematical Physics}
		\textbf{69} (1979), 19--30.
		
		\bibitem{PerezGarciaPardo2009}
		V. M. P\'erez-Garc\'ia and R. Pardo,
		Localization phenomena in nonlinear Schr\"odinger equations
		with spatially inhomogeneous nonlinearities:
		theory and applications to Bose--Einstein condensates,
		\emph{Physica D: Nonlinear Phenomena}
		\textbf{238} (2009), 1352--1361.
		
		\bibitem{RaiGoel2026System}
		A. Rai and D. Goel,
		Existence and asymptotic behavior of normalized ground states
		for a weighted elliptic system with
		Caffarelli--Kohn--Nirenberg critical exponent,
		Preprint, arXiv:2609.11494v1 (2026).
		
		\bibitem{GoelRai2026}
		A. Rai and D. Goel,
		Normalized solutions for a critical Caffarelli--Kohn--Nirenberg equation:
		the effect of the weights on the coupling range,
		Preprint, arXiv:2601.20513v2 (2026).
		
		\bibitem{Schino2022}
		J. Schino,
		Normalized ground states to a cooperative system of
		Schr\"odinger equations with generic $L^2$-subcritical
		or $L^2$-critical nonlinearity,
		\emph{Advances in Differential Equations}
		\textbf{27} (2022), 467--496.
		
		\bibitem{Soave2020JFA}
		N. Soave,
		Normalized ground states for the NLS equation with
		combined nonlinearities: the Sobolev critical case,
		\emph{Journal of Functional Analysis}
		\textbf{279} (2020), 108610.
		
		\bibitem{WeiWu2022}
		J. Wei and Y. Wu,
		Normalized solutions for Schr\"odinger equations with
		critical Sobolev exponent and mixed nonlinearities,
		\emph{Journal of Functional Analysis}
		\textbf{283} (2022), 109574.
		
		\bibitem{Xuan2005}
		B. Xuan,
		The solvability of quasilinear Br\'ezis--Nirenberg-type
		problems with singular weights,
		\emph{Nonlinear Analysis: Theory, Methods \& Applications}
		\textbf{62} (2005), 703--725.
		
		\bibitem{ZhangZhongZhou2025}
		J. Zhang, X. Zhong and J. Zhou,
		Normalized solutions of coupled Sobolev critical
		Schr\"odinger equations with mass subcritical couplings,
		\emph{Bulletin of Mathematical Sciences}
		(2025), 2550027.
		
	\end{thebibliography}
\end{document}